\documentclass[12pt]{amsart}
\usepackage{amsmath}
\usepackage{yhmath}
\usepackage{amsxtra}
\usepackage{amscd}
\usepackage{amsthm}
\usepackage{amsfonts}
\usepackage{amssymb}
\usepackage{mathrsfs}
\usepackage{mathbbol}

\usepackage {pstricks}
\usepackage {tikz}
\usepackage{tikz-cd}
\usepackage{pstricks,pst-node}
\usepackage[all]{xy}
\usepackage{mathbbol}

\usepackage{verbatim}

\usepackage{dashundergaps}
\usepackage{tikz-cd}
\usepackage{enumerate}
\usepackage{graphicx}

\usepackage{epigraph}
\usepackage{physics}

\usepackage{lmodern}

\usepackage{booktabs}

\usepackage{titletoc}

\newtheorem{theorem}{Theorem}[section]

\newtheorem{lemma}[theorem]{Lemma}

\newtheorem{corollary}[theorem]{Corollary}
\newtheorem{proposition}[theorem]{Proposition}

\theoremstyle{definition}
\newtheorem{definition}[theorem]{Definition}
\newtheorem{example}[theorem]{Example}

\theoremstyle{remark}
\newtheorem{remark}[theorem]{Remark}

\numberwithin{equation}{section}
\numberwithin{figure}{section}

\newcommand{\mc}{\mathcal}

\newcommand{\be}{\begin{equation}}
\newcommand{\ee}{\end{equation}}

\newcommand{\C}{{\mathbb C}}

\newcommand{\Z}{{\mathbb Z}}

\newcommand{\CA}{{\mathcal A}}
\newcommand{\CB}{{\mathcal B}}
\newcommand{\CC}{{\mathcal C}}

\newcommand{\CH}{{\mathcal H}}

\newcommand{\CO}{{\mathcal O}}

\newcommand{\CJ}{\mc J}

\newcommand{\SP}{{\mathscr P}}

\newcommand{\mf}{\mathfrak}

\newcommand{\fa}{{\mathfrak a}}
\newcommand{\fg}{{\mf g}}
\newcommand{\fh}{{\mf h}}
\newcommand{\fb}{{\mf b}}
\newcommand{\fn}{{\mf n}}
\newcommand{\fk}{{\mathfrak k}}

\newcommand{\fm}{{\mathfrak m}}

\newcommand{\fs}{{\mathfrak s}}
\newcommand{\ft}{{\mathfrak t}}

\newcommand{\fsl}{{\mathfrak {sl}}}

\newcommand{\osp}{{\mathfrak {osp}}}

\newcommand{\id}{{\rm{id}}}

\newcommand{\U}{{\rm{U}}}
\newcommand{\End}{{\rm{End}}}
\newcommand{\Hom}{{\rm{Hom}}}

\newcommand{\ol}{\overline}

\newcommand{\ot}{\otimes}

\newcommand{\beq}{\begin{eqnarray}}
\newcommand{\eeq}{\end{eqnarray}}

\newcommand{\baln}{\begin{aligned}}
\newcommand{\ealn}{\end{aligned}}

\newcommand{\lra}{\longrightarrow}

\newcommand{\wh}{\widehat}

\newcommand{\Spec}{\operatorname{Spec}}

\begin{document}

\normalfont

\title[Colour representations]
{Highest weight theory and graded category
$\mathcal O$ \\ for Lie colour algebras}

\author{R.B. Zhang}
\address{School of Mathematics and Statistics,
The University of Sydney, Sydney, N.S.W. 2006, Australia}
\email{ruibin.zhang@sydney.edu.au}
\date{\today}

\begin{abstract}
Prompted by growing applications of Lie colour algebras 
in higher graded supersymmetry, 
integrable models, generalised quantum statistics and noncommutative geometry, 
we develop a graded analogue of the
Bernstein--Gelfand--Gelfand (BGG) category
$\mathcal O$ for Lie colour algebras admitting
graded triangular decompositions whose Cartan
components are maximal graded commutative
subalgebras.
The simple graded Cartan modules, which provide
the inducing data for colour analogues of
Verma modules and may be multi-dimensional, 
are parametrised via the affine scheme
associated with the invariant subalgebra of
the Cartan enveloping algebra under the action
of the grading character group.

We show that this intrinsic colour category
$\mathcal O$ is a highest weight category with
colour Verma modules as standard objects, 
establishing standard--costandard orthogonality,
standard filtrations of projective objects,
and BGG reciprocity.
These results are obtained by developing a colour
correspondence that identifies the intrinsic
colour category $\mathcal O$ with the
equivariant BGG category of the semisimple
decolouration under the grading character group.
The colour correspondence also admits a
symmetric monoidal refinement through an
explicit Drinfeld twist.
We further examine the effect of restricted duality
on BGG reciprocity.

We classify the finite dimensional simple graded modules, 
derive character and dimension formulae, 
and establish a necessary linkage condition in terms of 
an extended Weyl group. 
For Lie colour algebras satisfying the Cartan--Weyl paradigm, 
we determine completely the block decomposition 
of the intrinsic colour category $\mathcal O$ 
and obtain an explicit linkage criterion.

We illustrate the theory on Scheunert's ${\mathbb Z}_3^2$-graded simple Lie colour algebra, 
whose decolouration is $\mathfrak{sl}_2^{\oplus3}$. 
We classify the finite dimensional simple graded modules and determine 
completely the graded submodule lattices of colour Verma modules; 
in contrast to ordinary Verma modules of the decolouration, 
some colour Verma modules possess 
families of graded submodules parametrised by a projective line. 
We also show that BGG reciprocity retains its usual untwisted form 
despite the nontrivial action of restricted duality 
on equivariant highest weight labels.

We connect intrinsic colour representation theory with algebraic geometry 
and algebraic combinatorics. 
We interpret the highest weight parametrisations via quotient stacks, 
whose stabiliser stratification governs the dimensions and multiplicities 
of simple graded Cartan modules. 
Using orbit polytopes, we establish an Ehrhart quasi polynomial counting finite 
dimensional simple graded modules and interpret it in terms of orbifold Euler 
characteristics. 
Lastly, we identify the proper graded submodule lattice of certain colour Verma 
modules for Scheunert's algebra with the subrepresentation lattice of the highest 
root indecomposable representation of a Dynkin quiver of type $D_4$.
\end{abstract}


\maketitle

\newpage

\tableofcontents

\newpage

\section{Introduction}
\noindent{1.1.} 
The origins of Lie colour algebras lie in investigations 
of symmetries and particle statistics in theoretical physics 
(see \cite{RW, RW-2, Sch79, Sch83} and references therein). 
Their subsequent mathematical development attests 
to von Neumann's observation that ``some of the best inspirations 
in mathematics---in those parts of it which are as pure mathematics 
as one can imagine---have come from the natural sciences'' \cite{vN47}. 
This insight becomes even more vital today: 
as automated reasoning lowers the barrier 
to successive abstractions and generalizations, 
the enduring value of mathematical research lies in its ability 
to remain anchored in, and shed light upon, 
concrete structures and natural phenomena.

Lie colour algebras exemplify this balance. 
Categorically, they retain the essential features of 
classical Lie theory within the category of graded vector spaces 
equipped with a symmetric braiding. 
The symmetry of the braiding is indispensable: it allows for the categorical formulation 
of skew symmetry and the Jacobi identity, as well as the construction of 
universal enveloping algebras with their Poincar\'e--Birkhoff--Witt (PBW) 
and Hopf algebraic structures. 
Although various notions of braided Lie algebras have been proposed 
in more general braided monoidal categories, 
they all sacrifice essential parts of this classical Lie theoretic machinery. 

At the same time, the theory of Lie colour algebras 
remains deeply anchored in concrete geometry and combinatorics. 
As we shall see, their representation theory naturally 
takes the form of an equivariant theory governed by the grading character group. 
Moreover, the interplay between the grading and highest weight structures 
gives rise to geometric and combinatorial phenomena not seen 
in the representation theory of ordinary Lie algebras. 
These phenomena admit natural interpretations in terms of 
quotient stacks \cite{DM, LMB, Ol}, lattice polytopes \cite{BR, Ehr}, 
and representations of Dynkin quivers \cite{CR, DW}, 
underscoring the breadth of the subject.

\medskip
\noindent{1.2.}
In recent years, Lie colour algebras have found
extensive applications in several areas of
mathematics and theoretical physics.
Algebraic constructions based on $\Z_2^2$-graded 
Lie colour algebras \cite{RW, SV18, SV23, SV24, SV25a, SV25b} 
generalise classical soliton hierarchies \cite{BBT}, 
yielding $\Z_2^2$-graded extensions of the sine-Gordon \cite{B21}, 
Liouville and sinh-Gordon \cite{AFITT,AIKT}, and KdV/mKdV equations \cite{AFI}. 
Lie colour algebras equipped with nondegenerate invariant bilinear forms 
have been applied to generate universal weight systems 
that capture finite type topological knot invariants \cite{AK}.
Also $\Z_2^n$-graded Lie colour algebras play an important role in
the theory of noncommutative manifolds \cite{BIP, BP, BP-2, CGP-1, CGP-2, CKP, COP, MV, PS}, 
though defining a canonical integration theory on these spaces 
remains an active open problem with competing proposals \cite{AI,P16,PS}. 
The noncommutative manifolds introduced in \cite{Z24} are closely related 
to $\Z_2^n$-graded commutative  algebras. 

In quantum physics, colour generalisations of 
the super-Poincar\'e algebra \cite{B19,T14,WT95,WT01} 
underpin models of extended supersymmetric quantum mechanics \cite{AAD1,AAD2,BFRT,BD} 
and quantum field theory \cite{AIT,AKT1,AKT2,Bruce,DA}, 
as well as novel $S$-matrix symmetries \cite{JYW,LR,IN} 
that extend the Haag--\L{}opusza\'nski--Sohnius theorem \cite{HLS}.
Hidden Lie colour algebra symmetries have been 
uncovered in physical models not originally formulated 
with graded structures, including de Sitter supergravity \cite{V}, 
the L\'evy--Leblond equation \cite{AKTT,AKTT2,Rm25}, 
and the Dirac oscillator \cite{IR}.

Furthermore, the representation theory of Lie colour algebra 
provides a natural framework \cite{AGN1,AGN2,BFRT,SV18,SV24,T,Tf4,Tf5,WH, Z24} 
for parastatistics \cite{BG, G}, predicting quantum observables 
that distinguish paraparticles from ordinary bosons and fermions \cite{Tf1,Tf2,Tf3}. 
Recently, Kuznetsova and Toppan \cite{KT} constructed 
 Heisenberg Lie colour (super)algebras graded by \(\mathbb{Z}_{2}^{3}\) and \(\mathbb{Z}_2^p \times \mathbb{Z}_3^2\) to unify parastatistics and braid group anyonic statistics.

We comment that the physical basis for considering
parastatistics was elucidated in early works,
see, e.g., \cite{H,MG64}.
In particular, Messiah and Greenberg \cite{MG64}
emphasised that the symmetrisation postulate of
quantum mechanics is a stronger requirement than
the indistinguishability of identical particles.
There has also been debate concerning the physical
significance of parastatistics, particularly in view
of the realisation of paraparticle algebras in terms
of ordinary bosonic or fermionic operators through
Green's ansatz \cite{H} and Klein transformations,
and the arguments for physical equivalence developed
in the framework of axiomatic quantum field theory
\cite{DHR70}.
Such arguments rely on specific physical assumptions
and do not preclude the emergence of paraparticle
excitations in quantum many body systems.

Recent experiments with trapped ions and superconducting
qubit lattices have demonstrated the physical realisability
of paraparticle dynamics and provided empirical evidence
for parastatistics \cite{HAGNZRL25,HAGNZLR25,KimEtAl26}.
These developments provide further physical motivation
for the study of Lie colour algebras and their
representations in the context of quantum many-body
systems \cite{Tf3,Tf26}.

\medskip
\noindent{1.3.}
Considerable mathematical literature also exists on 
the representation theory of Lie colour algebras. 
Feldvoss obtained generic representation theoretic results 
for arbitrary Lie colour algebras using graded ring theory \cite{F}, 
while Chen, Silvestrov and Van Oystaeyen studied 
finite dimensional representations through cocycle twists 
and their complete reducibility properties, 
including a detailed investigation on a three dimensional 
colour analogue of $\fsl_2$ \cite{CSO} 
(distinct from the Scheunert algebra studied here). 
Graded homological methods have also been developed: 
building on the cohomology theory of \cite{SchZ}, 
Chen, Petit and Van Oystaeyen related 
the graded Hochschild cohomology of enveloping algebras 
to Lie colour cohomology and constructed a colour Koszul resolution \cite{CSO-2}. 
Gelfand--Zetlin patterns for polynomial representations were constructed in \cite{ISV}
for the general linear Lie colour superalgebra. 
Structure and representations of colour analogues of the Virasoro algebra 
and certain affine Lie algebras have also been studied \cite{AIS, AS}.

More systematic theories have emerged for specific families. 
The representation and invariant theory of the $\Gamma$-graded 
general linear Lie $\varepsilon$-algebras, encompassing both  Lie colour algebras 
and  Lie colour superalgebras, was developed in \cite{Z25}. 
Its results include a classification of finite dimensional simple  graded modules 
and unitarisable representations, Borel--Weil constructions for polynomial representations, 
and generalisations to the colour setting of Schur--Weyl duality \cite{FM}, 
non-commutative Howe duality \cite{DLZ, LZ, LZZ11, Z03}, 
and superalgebraic fundamental theorems of invariant theory \cite{LZZ11, LZZ20, LZ17, LZ21}. 
Recently, Ryan \cite{Rm26} applied a construction of Mazorchuk and Zhao
to Lie colour algebras to obtain finite dimensional
simple graded modules by successively refining gradings.
Work on particular Lie colour algebras has also produced explicit highest and lowest weight representations and Fock space constructions \cite{AA,AD,SV18,SV25b}. 

In a complementary direction, quantum groups associated 
with Lie colour algebras satisfying the Cartan--Weyl paradigm 
have been constructed and their quasitriangular Hopf colour algebra structure developed in \cite{Z26}. 

\medskip
\noindent{1.4.}
Despite these recent advances, a general framework
for the theory of graded representations of Lie colour algebras,
analogous to the Bernstein--Gelfand--Gelfand
category $\mathcal O$, is still lacking.
Here the focus on \emph{graded} representations is essential. 
Ungraded representations lack the natural monoidal structure
available for graded representations.
Moreover, in quantum physics the grading distinguishes statistical sectors 
and thus carries indispensable physical information. 

The development of a systematic theory of graded representations 
was slowed by several factors. 
One is that transferring highest weight methods to 
the graded colour setting entails genuine structural obstacles: 
there is no classification of simple Lie colour algebras 
even over finite grading groups; 
simple Lie colour algebras need not satisfy
the standard Cartan--Weyl paradigm; 
and classical geometric tools such as
flag varieties and localisation do not
readily carry over, since geometric
approaches to the colour setting may
require methods from noncommutative
geometry.

Another concerns the scope of Scheunert's 
cocycle twisting \cite{Sch79, Sch83}. 
Although this construction offers a powerful method 
for passing from Lie colour algebras to their decolourations, 
which are ordinary Lie (super)algebras, 
it does not, by itself, provide a way to lift ordinary representations 
of the decolourations back to graded representations 
of the original Lie colour algebras.
Indeed, the grading affects the block
structure of the representation category,
and the commutative factor enters the
tensor product, braiding, duality and
invariant theoretic constructions.
In particular, a simple graded module
need not remain simple as an ordinary
module for the decoloured Lie (super)algebra.

Another limitation of cocycle twisting is that it does not necessarily 
preserve compatibility with prescribed associative realisations. 
In most mathematical and physical contexts, Lie colour algebras are 
realised inside associative algebras via the colour commutator. 
Twisting the Lie colour algebra alone can disrupt its compatibility 
with the underlying associative multiplication (see \cite[Section~6]{Mo}). 
Maintaining compatibility requires twisting the ambient associative algebra 
as well, which generally produces a non-isomorphic algebra.

In practice, however, the ambient associative algebra is dictated by the 
problem at hand and can not simply be replaced. This constraint is 
particularly acute in quantum physics, where the multiplication and 
defining relations encode the structure of the quantum system. 
Even if the resulting associative algebra is isomorphic to the original, 
the isomorphism need not preserve the distinguished physical operators.

Therefore, the existence of an abstract decolouration does not diminish 
the need for an intrinsic graded representation theory of Lie colour algebras.

\medskip
\noindent{1.5.}
The purpose of the present paper is to develop
a highest weight theory and a graded analogue
of the BGG category $\CO$ for a class of
complex Lie colour algebras which we call
\emph{BGG-admissible}.
Our approach is based on a {\em colour correspondence}
realised inside a common smash product algebra.
 This approach is, in spirit, 
analogous to the quantum correspondence of \cite{XZ, XZ26, Z92, Z97}
(developed
in the context of quantum supergroups \cite{BGZ, Z93, Z93b, Z98, Z04, ZGB})
and Majid's bosonisation \cite{Ma}.

\medskip
\noindent{\bf (0). Colour correspondence}

For a Lie colour algebra $\fg$ graded by
a finite abelian group $\Gamma$ with an
alternating commutative factor, let
$H=\wh\Gamma$ be the character
group of $\Gamma$. We construct a common smash
product algebra
\[
\CA
=\U(\fg)\rtimes\C[H]
=\U(\fg^{\rm dec})\rtimes\C[H],
\]
where $\fg^{\rm dec}$ is a 
$\Gamma$-graded ordinary Lie algebra, called
the decolouration of $\fg$, which is obtained
from modified homogeneous generators
inside $\CA$, with its Lie bracket
given by the ordinary associative
commutator. 
This in particular yields an explicit equivalence
between the categories of graded
$\U(\fg)$-modules and graded
$\U(\fg^{\rm dec})$-modules
by restricting the same $\CA$-module
to the respective enveloping algebras.

The colour correspondence also admits a
Hopf algebraic refinement.
The common smash product algebra carries
two Hopf algebra structures, associated
respectively with the Lie colour algebra and
its decolouration, whose coproducts are
related by an explicit Drinfeld twist.
This yields a symmetric monoidal refinement
of the equivalence between the corresponding
categories of graded modules.

Although closely related to
Scheunert's cocycle twisting
\cite{Sch79} (also see \cite{MB}),
our construction adopts a different
viewpoint.
Rather than replacing an associative
algebra by its cocycle twist, we
realise the original and decoloured
enveloping algebras as subalgebras 
of a common associative algebra, 
thereby avoiding the need to replace
the original associative multiplication,
as in Montgomery's example
\cite[Section~6]{Mo}.
In this way, the original algebraic
structure is retained while the
decolouration provides access to
ordinary Lie algebra representation
theory.

\medskip
\noindent{\bf (i). BGG-admissible Lie colour algebras}

Let $\fg$ be a finite dimensional complex Lie colour algebra,
with finite abelian grading group $\Gamma$ and alternating commutative factor. 
We call $\fg$ \emph{BGG-admissible} 
when its decolouration $\fg^{\rm dec}$ is semisimple and 
it is equipped with a graded triangular decomposition 
whose decolouration is a Cartan--Killing triangular decomposition for $\fg^{\rm dec}$. 
Equivalently, the decolouration
$\fg^{\rm dec}$ must admit a
Cartan--Killing triangular decomposition
preserved by the grading character group
$H=\wh\Gamma$.
We characterise this compatibility in terms of the action of $H$ on $\fg^{\rm dec}$: 
its image in the automorphism group must be conjugate into the stabiliser 
of a Cartan--Borel pair, described by a maximal torus and diagram automorphisms. 

The hypothesis is restrictive, but it admits many interesting examples.
In particular, 
we construct a family of graded-simple
Lie colour algebras $\fg_n(\fa)$
with grading group $\Z_n^2$
from finite dimensional complex simple Lie algebras $\fa$ equipped 
with compatible $\Z_n$-gradings. 
These Lie colour algebras are BGG-admissible. Their decolourations satisfy
\[
\fg_n(\fa)^{\rm dec}\cong\fa^{\oplus n}, 
\]
illustrating the distinction between graded simplicity 
and simplicity of the decolourations.
They generalise Scheunert's $\Z_3^2$-graded 
example with $\fa=\fsl_2$. 
The cocycle twisting mechanism itself goes back to Scheunert \cite{Sch79}; 
the point here is the explicit BGG-compatible family.

\medskip
\noindent{\bf (ii).  Intrinsic colour category \(\mathcal O\)}

Our main representation theoretic object is the intrinsic colour category $\mathcal O^{\rm col}(\fg)$. 
It consists of graded $\U(\fg)$-modules satisfying finite generation, 
graded semisimplicity over the colour Cartan subalgebra, and local finiteness 
over the colour Borel subalgebra. A notable difference from the ordinary theory 
is that a simple graded Cartan module may be multi-dimensional, and hence  
so may be also a simple graded Borel module.
Consequently, colour Verma modules must be induced from simple graded Borel modules 
rather than merely from one dimensional weight spaces.

We classify the simple graded Cartan modules
in terms of the maximal spectrum of the
degree zero subalgebra
\[
R_0=\U(\fh)_0
\]
of the colour Cartan enveloping algebra,
together with degree shifts.
The resulting geometric parameter space
is identified with the affine quotient
$(\fh^{\rm dec})^*/H$.
This provides an intrinsic parametrisation
of the simple objects of the colour
category $\mathcal O$.

We prove that $\mathcal O^{\rm col}(\fg)$ has a highest weight structure in the usual blockwise sense. 
Its standard objects are precisely the colour Verma modules induced from simple graded Cartan modules. 
The category has costandard objects and projective covers, and satisfies standard--costandard 
orthogonality and BGG reciprocity. In particular, indecomposable projective objects 
admit finite filtrations by colour Verma modules. These results extend the fundamental categorical features 
of ordinary BGG theory to graded representations of BGG-admissible Lie colour algebras.

We give explicit realisations of
the colour Verma modules, simple modules,
costandard modules and projective covers
of simple modules in terms of ordinary
highest weight modules for the decolouration.

We classify the finite dimensional simple
graded modules in terms of orbits of dominant
integral highest weights of the decolouration
and irreducible representations of their
stabiliser subgroups.
This classification admits a geometric
formulation in terms of orbit polytopes
in the dominant chamber and stabiliser
characters.
We also derive a character formula involving
the extended Weyl group of the Lie colour
algebra, and a dimension formula which
relates the dimension of a finite dimensional
simple graded module to that of its simple
graded highest weight space.

We also obtain a necessary linkage condition
for colour highest weight modules.
The grading character group $H$ acts on
the Weyl group $W$ of $\fg^{\rm dec}$,
giving rise to the extended Weyl group
\[
\widetilde W=W\rtimes H.
\]
We show that the highest weights of
simple colour modules belonging to the
same indecomposable block lie in a
single orbit of the extended Weyl dot
action. 

Furthermore, we prove that
equivariantisation of an ordinary BGG
block by a finite abelian group $K$
acting through the Cartan torus splits
it into $|K|$ indecomposable blocks.
For Lie colour algebras satisfying the
Cartan--Weyl paradigm, this leads to
a complete determination of the block
decomposition of the intrinsic colour
category $\mathcal O$.
In particular, we establish an explicit
linkage criterion in terms of ordinary
BGG linkage and the grading of the
root lattice.

\medskip
\noindent{\bf (iii). Equivariant category \(\mathcal O\)}

The proofs of the results on $\mathcal O^{\rm col}(\fg)$ proceed through the colour correspondence and the associated equivariant category. The colour correspondence is realised through a common smash product algebra and yields an equivalence
\[
\mathcal O^{\rm col}(\fg)
\simeq
\mathcal O(\fg^{\rm dec})^{\wh\Gamma}.
\]
The category on the right is the equivariantisation of the ordinary BGG category under the grading character action. Thus its objects are ordinary BGG modules equipped with compatible actions of the finite group $\wh\Gamma$. 
The equivariant structure retains precisely the information needed to recover the grading of the original colour modules, which would otherwise be lost under decolouration.

A feature specific to the present highest
weight setting is that the stabiliser
representations are ordinary rather than
projective representations, owing to
the canonical normalisation of stabiliser
actions on highest weight lines.

The simple objects of the equivariant category are parametrised by orbits of ordinary highest weights together with irreducible representations of their stabiliser subgroups. The equivariant Verma modules provide its standard objects, while the corresponding costandard objects and projective covers are obtained through the equivariant highest weight structure. 

To establish the equivariant highest weight
structure, we construct an auxiliary
highest weight order on the ordinary BGG
category which is strongly compatible with
the grading character action and preserves
the ordinary standard objects.
This enables us to apply the quasi-hereditary
skew group algebra theory of \cite{Ra}.

The equivariant Verma modules are explicitly constructed by induction from ordinary Verma modules tensored with irreducible stabiliser representations, and their unique simple heads are determined (see Lemma \ref{lem:equivariant-Verma-heads}). Under the colour correspondence, these become the colour Verma modules induced from simple graded Cartan modules, with their unique simple graded quotients.

An important feature is that the stabiliser representations enter not only the parametrisation of simple objects but also the structure of the standard and costandard modules. Thus equivariantisation is essential to the highest weight theory, rather than merely a device for recovering the grading.

When a compatible restricted duality is available, it induces an involution on the highest weight labels, leading to a modified reciprocity formula expressed in terms of colour Verma composition multiplicities. The familiar untwisted formula therefore requires additional consideration of the interaction between restricted duality and stabiliser representations.

\medskip
\noindent{\bf (iv).  Graded representation theory of Scheunert's algebra}

The second part of the paper examines these constructions 
for Scheunert's $\Z_3^2$-graded simple Lie colour algebra, 
which we denote by $\mathfrak{sch}_3$, 
whose decolouration is $\fsl_2^{\oplus3}$.

We explicitly classify the finite dimensional
simple graded modules of Scheunert's algebra,
expressing their finite dimensionality
criterion and dimensions in terms of the
intrinsic Cartan parameters through the
Fourier transformation.
We do this by analysing the simple graded modules of the colour Cartan subalgebra. 
The degree zero part of the universal
enveloping algebra of the colour Cartan
subalgebra is the $\wh\Gamma$-invariant
ring
\[
R_0\cong\C[x,y,z,w]/(y^3-zw).
\]
Its singular locus separates the one dimensional 
simple graded modules for the colour Cartan  
subalgebra from the three dimensional ones, 
giving a geometric interpretation of the inducing data.

We determine completely the graded submodule
lattices of colour Verma modules.
Of particular interest are two exceptional cases,
referred to as Type A and Type B.
The Type B case has a nine-element lattice,
while the Type A case exhibits a remarkable
geometric structure: its graded submodules
are parametrised by a projective line together
with thirteen additional elements.
Moreover, the projective line contains three
distinguished points arising from the incidence
relations between singular weight spaces.

Finally, we calculate the effect of restricted duality on the stabiliser characters. 
Although duality need not fix individual simple equivariant modules, 
the Verma composition multiplicities enjoy a simultaneous duality invariance in this example. 
As a consequence, the usual untwisted BGG reciprocity formula holds 
for Scheunert's algebra and, through the colour correspondence, 
for its intrinsic graded category.

\medskip
\noindent
{\bf (v). Connections with geometry and combinatorics}

The intrinsic colour representation theory
developed in this paper has natural connections
with algebraic geometry and algebraic
combinatorics, which we briefly explore in the appendices.

The intrinsic and equivariant parametrisations
of simple graded Cartan modules admit a unified
geometric interpretation in terms of the
quotient stack
\[
\mathscr X=[(\fh^{\rm dec})^*/H],
\]
whose coarse moduli space is the affine
Cartan quotient.
We establish an equivalence between the
category of finite dimensional graded Cartan
modules and the category of coherent sheaves
with finite support on $\mathscr X$.
The residual gerbes of the quotient stack
account for the stabiliser representations
entering the highest weight parametrisation,
and the stabiliser stratification governs
the variation of the dimensions and the number
of isomorphism classes of simple graded
Cartan modules.
For Scheunert's algebra, the coarse moduli
space is the product of an affine line and
the Kleinian surface singularity of type $A_2$,
and we give an explicit description of the
associated quotient stack.

The classification of finite dimensional
simple graded modules admits a geometric
formulation in terms of orbit polytopes
in the dominant Weyl chamber of the
decolouration.
We relate the enumeration of these modules
to the Ehrhart theory of rational polytopes,
obtaining an explicit rational generating
function and a counting quasipolynomial.
The leading asymptotic coefficient is
determined by the generic stabiliser of the
quotient stack, while the contributions
from larger stabilisers are encoded by
fixed-point lattice counts.
The counting quasipolynomial also admits
an interpretation in terms of orbifold
Euler characteristics.

Finally, we uncover a connection between
the graded submodule theory of colour Verma
modules and the representation theory of
Dynkin quivers.
For Scheunert's algebra, the lattice of
proper graded submodules of a Type A colour
Verma module is isomorphic to the
subrepresentation lattice of the
highest root indecomposable representation
of an oriented Dynkin quiver of type $D_4$.
The projective family of graded submodules
and its distinguished points are thereby
interpreted in terms of quiver Grassmannians.
We also compute the associated $F$-polynomial,
providing a connection with cluster algebras.

\medskip
\noindent{1.6}.
The results of this paper raise several natural questions for future investigation.

A natural problem is to establish a complete
linkage principle for the intrinsic colour
category $\mathcal O$ beyond the
Cartan--Weyl paradigm, refining the extended
Weyl linkage condition by accounting for
stabiliser representations and the residual
equivariant block structure.

To gain deeper structural insight into the
intrinsic colour category $\mathcal O$,
it is important to develop a theory of
translation functors and, more generally,
projective functors.
Because these functors are constructed
using tensor products with finite dimensional
modules and projections onto blocks, they
depend essentially on both the underlying
Hopf algebra structures and the block
decomposition of the category.
The Hopf algebraic refinement of the colour
correspondence established in this paper
provides a natural starting point for
such a theory.
A related problem is to understand the
interaction between translation functors,
stabiliser representations and the
equivariant block structure.

Another natural direction is to extend the present theory to the case where 
the commutation factor $\omega$ is non-alternating. In this setting, 
decolouration produces a Lie superalgebra whose representation theory is 
considerably more intricate, not least because the blocks of super category 
$\mathcal O$ are infinite in general. Developing an equivariant super category 
$\mathcal O$ and investigating its highest weight structure remain important 
open problems.

The equivariant perspective also points towards extensions to Lie colour algebras 
of Kac--Moody type, which will require a dedicated investigation of the 
appropriate highest weight and homological structures.

Finally, a broader direction for future work
is the development of the theory of algebraic
colour groups associated with Lie colour
algebras.
General linear colour groups and colour flag
varieties were introduced in \cite[\S 6]{Z25},
where a colour analogue of the Borel--Weil
realisation of irreducible polynomial
representations was established.
It would be particularly interesting to
extend these geometric methods to a wider
class of Lie colour algebras and to develop
a geometric realisation of the intrinsic
colour category $\mathcal O$.

\part{The intrinsic colour category $\CO$}

\section{Colour correspondence}
\label{sec:hopf-colour-correspondence}

We construct a common smash product algebra, which gives
a correspondence between the universal enveloping algebras of a Lie colour algebra 
and an ordinary Lie algebra and, 
more importantly, an equivalence of their graded module categories.  
The Hopf theoretic refinement of the colour correspondence is also developed. 
Scheunert's cocycle construction naturally emerges from our framework. 

\subsection{Background material}\label{sect:background}

Fix an additive abelian group $\Gamma$, and
a commutative factor $\omega: \Gamma\times \Gamma\lra \C^*$, with the defining properties \cite{B}
\beq
&&\omega(\alpha, \beta) = \omega(\beta, \alpha)^{-1}, \label{eq:cycle-1} \\
&&\omega(\alpha, \beta+\gamma)= \omega(\alpha, \beta) \omega(\alpha, \gamma), \label{eq:cycle-2}\\
&&\omega(\alpha +\beta, \gamma) = \omega(\alpha, \gamma) \omega(\beta, \gamma), \quad \forall
\alpha, \beta, \gamma.  \label{eq:cycle-3}
\eeq
Note in particular that 
$\omega(\alpha, 0)=\omega(0, \alpha)=1$, and $\omega(\alpha, \alpha)=\pm 1$ for all $\alpha$.

A $\Gamma$-graded vector space $V$ is the direct sum $V=\bigoplus_{\alpha\in \Gamma} V_\alpha$ of
homogeneous subspaces $V_\alpha$. For any homogeneous element $v$, 
we denote by $d(v)$ the degree. 

The category of $\Gamma$-graded vector
spaces is a symmetric monoidal category,
with the monoidal structure given by the
tensor product $\otimes_\C$.
We suppress the canonical associativity
and unit isomorphisms.
The braiding is given by a functorial map
\beq\label{eq:def-tau}
b_{V, W}: V\ot_\C W\lra W\ot_\C V, 
\eeq
which is defined, for any homogeneous $v\in V, w\in W$, by 
\beq\label{eq:tau}
b_{V, W}(v\ot w)= \omega(d(v), d(w)) w\ot v, 
\eeq
and linearly extended to inhomogeneous elements. 
It is evident that 
\beq\label{eq:invol}
b_{W, V} b_{V, W}=\id_{V\ot W}.
\eeq
The bicharacter properties of $\omega$
ensure that $b$ satisfies the hexagon
identities and hence defines a braiding.
In particular, for any $\Gamma$-graded
vector spaces $U,V,W$, we have
the braid relation \cite{Z25}
\beq\label{eq:braid}
 &&(b_{V,W}\ot\id_U)      \circ    (\id_V\ot b_{U, W})\circ (b_{U, V}\ot\id_W) \\
 &&= (\id_W\ot b_{U, V}) \circ (b_{U, W}\ot\id_V)\circ  (\id_U\ot b_{V, W}).  
 \nonumber
\eeq

A Lie $(\Gamma, \omega)$-algebra \cite{RW, Sch79}, commonly called a Lie colour algebra, 
is a Lie algebra over the category of $\Gamma$-graded vector spaces. Explicitly, 
it is a $\Gamma$-graded vector space 
$\fg=\bigoplus_{\alpha\in\Gamma} \fg_\alpha$ endowed with a bilinear map, 
the Lie $\omega$-bracket, 
\[
[\ , \ ]: \fg\times \fg \lra \fg, 
\]
which is homogeneous of degree $0$, and satisfies the conditions 
\beq
&&[X, Y] =- \omega(d(X), d(Y))[Y, X], \label{eq:skew-2}\\
&&[X, [Y, Z]] = [ [X, Y], Z] + \omega(d(X), d(Y)) [Y, [X, Z]],  \label{eq:Jocob-2}
\eeq
for any homogeneous elements $X, Y, Z\in \fg$.  The relations are defined for inhomogeneous 
through the bilinearity of the Lie $\omega$-bracket. 

We denote by $\U(\fg)$ the universal enveloping colour algebra, which can be defined as follows. 
Let $T(\fg)$ be the tensor algebra of $\fg$, and consider the two-sided ideal $\CJ$ generated by 
$X\ot Y - \omega(d(X), d(Y))  Y \ot X - [X, Y]$ for all homogeneous elements. 
Then $\U(\fg)=T(\fg)/\CJ$. It is known that $\U(\fg)$ has a PBW basis \cite{Sch79}. 

If $\fg$ is finite dimensional, then $\U(\fg)$
is left and right Noetherian.
Indeed, by the colour PBW theorem, the associated
graded algebra of $\U(\fg)$ with respect to the
PBW filtration is a quotient of a skew polynomial
algebra in finitely many variables, with the squares
of generators of degrees $\alpha$ satisfying
$\omega(\alpha,\alpha)=-1$ set equal to zero.
It is therefore left and right Noetherian by
the noncommutative Hilbert basis theorem,
and hence so is $\U(\fg)$.

{\bf We will only consider $\Gamma$-graded modules for Lie colour algebras in this paper}. 

For $\gamma\in\Gamma$, the
\emph{degree-shift functor}
$\langle\gamma\rangle$ on the category
of $\Gamma$-graded vector spaces is defined by
\beq\label{eq:deg-shift}
\bigl(V\langle\gamma\rangle\bigr)_\beta
=
V_{\beta-\gamma},
\qquad \beta\in\Gamma.
\eeq
Thus a homogeneous vector of degree
$\beta$ in $V$ has degree $\beta+\gamma$
in $V\langle\gamma\rangle$.
If $V$ is a graded $\fg$-module, the underlying module and its $\fg$-action
are unchanged.

Degree shifts on the category of graded $\fg$-modules are exact autoequivalences,
with
\[
V\langle0\rangle=V,
\qquad
(V\langle\gamma\rangle)
\langle\delta\rangle
=
V\langle\gamma+\delta\rangle.
\]
In particular, they preserve graded simplicity.
Note that simple graded modules which differ by
a degree shift need not be isomorphic
(by a degree-preserving isomorphism).

\subsection{Colour correspondence}\label{subsec:colour-correspondence}
We adapt ideas of quantum correspondences \cite{XZ, XZ26, Z92, Z97} 
for quantum supergroups \cite{BGZ, Z93, Z98, Z04} to the present context to treat Lie colour algebras. 

For simplicity, we only consider Lie colour algebras with the following type of 
grading groups and commutative factors: 

\medskip
\noindent{\bf Standing assumptions on $\Gamma$ and $\omega$}.  
\begin{itemize}

\item The abelian group $\Gamma$ is finite. 

\item The commutative factor $\omega$ is alternating, 
i.e.,  $\omega(\alpha,\alpha)=1$ for all $\alpha\in\Gamma$.
\end{itemize}

Under these assumptions, one can choose a normalised 
bicharacter $\sigma:\Gamma\times\Gamma\to\C^*$
to express $\omega$ as 
\begin{equation}\label{eq:correspondence-cocycle}
\omega(\alpha,\beta)
=\frac{\sigma(\alpha,\beta)}{\sigma(\beta,\alpha)}.
\end{equation}

In fact such a bicharacter exists for every finitely generated abelian group
with an alternating commutative factor.  Indeed, if
$\Gamma=\Z^m\times\Z_{n_1}\times\cdots\times\Z_{n_r}$ and
$e_1,\ldots,e_{m+r}$ are the standard generators, one may take
\[
\sigma(\alpha,\beta)
=\prod_{i<j}\omega(e_i,e_j)^{\alpha_i\beta_j}.
\]
The expression is well defined on the cyclic factors by the
bicharacter property of $\omega$.  We write
$\sigma_\alpha=\sigma(\alpha,-)$, so that
$\sigma_\alpha\sigma_\beta=\sigma_{\alpha+\beta}$.

We denote the multiplicative dual group of $\Gamma$ by
\[
\wh\Gamma:=\Hom(\Gamma, \C^*), 
\]
which will also be referred  to as the character group of $\Gamma$.

\subsubsection{The smash product algebra and colour correspondence}

Let 
$K_\chi$ denote the element of the group algebra $\C[\wh\Gamma]$ corresponding to
$\chi\in\wh\Gamma$.  The character group acts on $\U(\fg)$ by
grading automorphisms.  Form the smash product
\begin{equation}\label{eq:ambient}
\CA:=\wh\U(\fg)
=\U(\fg)\rtimes\C[\wh\Gamma],
\qquad
K_\chi X_\alpha=\chi(\alpha)X_\alpha K_\chi
\quad(X_\alpha\in\fg_\alpha).
\end{equation}
We regard $K_\chi$ as homogeneous of degree $0$.  
We define, inside $\CA$,
\begin{equation}\label{eq:ht-generators}
\wh X_\alpha=X_\alpha K_{\sigma_\alpha}^{-1},
\qquad X_\alpha\in\fg_\alpha.
\end{equation}
The modified generators have the same $\Gamma$-degrees as the
original generators.

Denote by $[A, B]_0=A B - B A$ the usual associative commutator in $\CA$. 

\begin{theorem}\label{thm:correspondence}
The span $\fg^{\rm dec}$ of the modified generators
$\wh X_\alpha$ is an ordinary $\Gamma$-graded Lie algebra under the
associative commutator in $\CA$.  For homogeneous
$X_\alpha,Y_\beta\in\fg$,
\begin{equation}\label{eq:g-dec}
[\wh X_\alpha,\wh Y_\beta]_0
=\sigma(\alpha,\beta)^{-1}
\wh{[X_\alpha,Y_\beta]}.
\end{equation}
It follows that if $\fk\subset \fg$ is a graded subalgebra (respect. graded ideal), 
$\fk^{\rm dec}$  is a subalgebra (respect. ideal) of  $\fg^{\rm dec}$. 
Moreover, the enveloping algebras of $\fg$ and $\fg^{\rm dec}$ 
are embedded in a common associative algebra
\begin{equation}\label{eq:dec-iso}
\CA
=\U(\fg)\rtimes\C[\wh\Gamma]
=\U(\fg^{\rm dec})\rtimes\C[\wh\Gamma],
\end{equation}
where the equality means equality of the two subalgebras generated
inside $\CA$. This gives  the \emph{colour correspondence}
\[
\begin{tikzcd}
				&\CA &  \\
\U(\fg)\arrow[ur, hook]	& 	& \U(\fg^{\rm dec}). \arrow[ul, hook'] 
\end{tikzcd}
\]
Call $\fg^{\rm dec}$ the decoloured Lie algebra of $\fg$,
or simply the decolouration of $\fg$.
\end{theorem}

\begin{proof}
The cross relation and the bicharacter property give
\begin{align*}
\wh X_\alpha\wh Y_\beta
&=\sigma(\alpha,\beta)^{-1}
 X_\alpha Y_\beta K_{\sigma_{\alpha+\beta}}^{-1},\\
\wh Y_\beta\wh X_\alpha
&=\sigma(\beta,\alpha)^{-1}
 Y_\beta X_\alpha K_{\sigma_{\alpha+\beta}}^{-1}.
\end{align*}
Therefore the colour enveloping relation
$X_\alpha Y_\beta-\omega(\alpha,\beta)Y_\beta X_\alpha
=[X_\alpha,Y_\beta]$ yields
\[
[\wh X_\alpha,\wh Y_\beta]_0
=\sigma(\alpha,\beta)^{-1}
[X_\alpha,Y_\beta]K_{\sigma_{\alpha+\beta}}^{-1},
\]
which is \eqref{eq:g-dec}.  Thus the span $\fg^{\rm dec}$ of modified generators 
is closed under the
ordinary commutator, and the ordinary Jacobi identity follows from
associativity of $\CA$.  The colour PBW theorem shows that
the modified homogeneous generators are linearly independent in the
same way as the original generators.

The fact that decolourations of graded subalgebras (respect. graded ideals) of 
$\fg$ are subalgebras (respect. ideals) of $\fg^{\rm dec}$ is clear from \eqref{eq:g-dec}. 

The inclusion of $\fg^{\rm dec}$ into
$\CA$ induces an algebra homomorphism
$\U(\fg^{\rm dec})\to\CA$.
Ordered PBW monomials in the modified
generators, followed by a $K_\chi$,
are nonzero scalar multiples of the
corresponding ordered colour PBW
monomials followed by a group element.
They are therefore linearly independent
and span $\CA$.
In particular, the homomorphism
$\U(\fg^{\rm dec})\to\CA$ is injective.

The cross relations
$K_\chi\wh X_\alpha
=\chi(\alpha)\wh X_\alpha K_\chi$
are unchanged.
Moreover, the subalgebra generated by
$\fg^{\rm dec}$ and all $K_\chi$
contains every original generator, since
$X_\alpha=\wh X_\alpha K_{\sigma_\alpha}$.
Conversely, every modified generator
lies in $\CA$.
This proves the asserted smash product
identification.
\end{proof}

\begin{remark}
The construction is a concrete realisation of Scheunert's
cocycle twisting \cite{Sch79} (also see \cite{MB}). 
The Lie bracket of $\fg^{\rm dec}$ is not imposed separately,
but emerges from the ordinary associative commutator in $\CA$.
The original and decoloured enveloping algebras are in general
\emph{different subalgebras} of $\CA$; they are not asserted
to be isomorphic to one another with their original multiplications.
\end{remark}

\subsubsection{The categorical colour correspondence}

The main advantage of the common ambient algebra is the following
categorical interpretation.  Here $\operatorname{GrMod}_\Gamma$
denotes the category of graded modules with degree preserving morphisms.

\begin{theorem}\label{thm:module-correspondence}
For finite abelian $\Gamma$, the colour correspondence induces
equivalences of categories
\begin{equation}\label{eq:cornerstone}
\operatorname{GrMod}_\Gamma(\U(\fg))
\ \simeq\ \operatorname{Mod}(\CA)
\ \simeq\
\operatorname{GrMod}_\Gamma(\U(\fg^{\rm dec})).
\end{equation}
These equivalences identify graded
submodules and graded quotients with
$\CA$-submodules and quotients, and
preserve simple objects, indecomposable
objects and exact sequences.
\end{theorem}

\begin{proof}
Let $M=\bigoplus_{\gamma\in\Gamma}M_\gamma$ be a graded
$\U(\fg)$-module.  Its grading determines a unique extension to
an $\CA$-module $\wh M$ by
\begin{equation}\label{eq:grading-operator-action}
K_\chi v=\chi(\gamma)v,
\qquad v\in M_\gamma.
\end{equation}

Conversely, since $\wh\Gamma$ is finite
abelian, its complex group algebra is
semisimple. Every $\CA$-module therefore
decomposes into joint character spaces
for $\wh\Gamma$, which are indexed by
$\Gamma$ through the canonical
identification
$\Gamma\cong\widehat{\wh\Gamma}$.
The cross relations imply that $\U(\fg)_\alpha$ sends the $\gamma$-component
to the $(\alpha+\gamma)$-component.  These constructions are inverse
on objects and morphisms.  The same argument applies to the
subalgebra $\U(\fg^{\rm dec})$ inside $\CA$, using
\eqref{eq:dec-iso}.  The stated preservation properties follow
because the underlying $\CA$-module is unchanged.
\end{proof}

In particular, \emph{decolouration of a module is restriction of the
same ambient representation to a different acting subalgebra}.
Explicitly,
\[
M=\operatorname{Res}^{\CA}_{\U(\fg)}\wh M,
\qquad
M^{\rm dec}
=\operatorname{Res}^{\CA}_{\U(\fg^{\rm dec})}\wh M.
\]
No new action on the underlying vector space is independently
introduced: for homogeneous $v\in M_\gamma$, the action of the
modified generator is simply
\begin{equation}\label{eq:dec-res}
\wh X_\alpha v
=X_\alpha K_{\sigma_\alpha}^{-1}v
=\sigma(\alpha,\gamma)^{-1}X_\alpha v.
\end{equation}
The two restrictions have exactly the same graded submodules,
namely the $\CA$-submodules.  This observation will be
fundamental in our analysis of colour Verma modules.

\begin{remark}
For a finitely generated infinite abelian group $\Gamma$, the
algebraic construction of $\CA$ and the colour correspondence
remain valid.  However, the equivalence with the category of
\emph{all} $\CA$-modules in
\eqref{eq:cornerstone} must be replaced by the full
subcategory of modules which decompose as direct sums of joint
$\wh\Gamma$-weight spaces indexed by the evaluation characters
$\gamma\in\Gamma$.  
\end{remark}

\subsubsection{Compatibility with induction}

Let $\fk\subseteq\fg$ be a graded Lie colour subalgebra, and let
$M^0$ be a graded $\U(\fk)$-module.  Write
$\wh\U(\fk)=\U(\fk)\rtimes\C[\wh\Gamma]$ and let
$\wh M^0$ be the corresponding smash product module.  There is a
natural isomorphism of $\CA$-modules
\begin{equation}\label{eq:smash-ind}
\widehat{\operatorname{Ind}_{\fk}^{\fg}(M^0)}
\cong
\CA\ot_{\wh\U(\fk)}\wh M^0.
\end{equation}

Indeed, the map from the right hand side
to the left hand side sends $a\otimes m$
to $a(1\otimes m)$.
It is well defined and $\CA$-linear,
since the canonical map $m\mapsto1\otimes m$
is compatible with the action of
$\wh\U(\fk)$.
Its inverse is induced by
\[
u\otimes m\longmapsto u\otimes m,
\qquad u\in\U(\fg).
\]
The two maps are mutually inverse,
since every element of $\CA$ is a sum
of terms $uK_\chi$ and
\[
uK_\chi\otimes m=u\otimes K_\chi m
\]
in the ambient induced module.

By the colour correspondence for $\fk$,
we have the equality of subalgebras
\[
\wh\U(\fk)
=
\U(\fk^{\rm dec})\rtimes\C[\wh\Gamma]
\]
inside $\CA$. Hence the same ambient
induced module
$
\CA\ot_{\wh\U(\fk)}\wh M^0
$
also realises induction from the
decoloured subalgebra.
Restricting to $\U(\fg^{\rm dec})$ yields
\begin{equation}\label{eq:dec-ind}
\bigl(\operatorname{Ind}_{\fk}^{\fg}M^0\bigr)^{\rm dec}
\cong
\operatorname{Ind}_{\fk^{\rm dec}}^{\fg^{\rm dec}}
\bigl((M^0)^{\rm dec}\bigr)
\end{equation}
as graded $\U(\fg^{\rm dec})$-modules.  This isomorphism is
canonical through the common ambient representation, 
but it need not
be the naive identity on balanced tensors when written using the
two different enveloping algebra multiplications.

In particular, when $\fk=\fb$ is the colour
Borel subalgebra and $M^0$ is a finite
dimensional simple graded $\fb$-module,
the colour Verma module induced from $M^0$
and its decolouration are realised through
the same induced module over the common
smash product algebra.
 This is the framework used in the
proof of Theorem~\ref{thm:fd} below.

\subsection{Hopf algebraic structures}
We describe the Hopf structures associated with the colour
correspondence of Subsection~\ref{subsec:colour-correspondence}.
Throughout, $\Gamma$ is a finite abelian group, $\omega$ is an
alternating commutative factor, and $\sigma$ is the bicharacter fixed
in \eqref{eq:correspondence-cocycle}.  

We retain the notation
$\sigma_\alpha=\sigma(\alpha,-)$ and
$\wh X_\alpha=X_\alpha K_{\sigma_\alpha}^{-1}$.

\subsubsection{The braided enveloping Hopf algebra}

The universal enveloping colour algebra $\U(\fg)$ is naturally a Hopf algebra
in the symmetric monoidal category of $\Gamma$-graded vector spaces,
whose braiding on homogeneous tensors is \eqref{eq:tau}. 
In particular, the multiplication on the braided tensor product is
\begin{equation}\label{eq:appendix-braided-product}
 (a_\alpha\otimes b_\beta)(c_\gamma\otimes d_\delta)
 =\omega(\beta,\gamma)a_\alpha c_\gamma
 \otimes b_\beta d_\delta.
\end{equation}
The Hopf structure is determined on homogeneous $X_\alpha\in\fg_\alpha$
by
\begin{equation}\label{eq:appendix-colour-primitive}
 \Delta_{\rm br}(X_\alpha)=X_\alpha\otimes1+1\otimes X_\alpha,
 \qquad \epsilon(X_\alpha)=0,
 \qquad S_{\rm br}(X_\alpha)=-X_\alpha.
\end{equation}
Thus the generators are primitive in the braided sense.  For example,
\[
\begin{aligned}
 \Delta_{\rm br}(X_\alpha Y_\beta)
 ={}&X_\alpha Y_\beta\otimes1
 +X_\alpha\otimes Y_\beta
 +\omega(\alpha,\beta)Y_\beta\otimes X_\alpha
 +1\otimes X_\alpha Y_\beta.
\end{aligned}
\]

In contrast, $\U(\fg^{\rm dec})$ has its usual cocommutative Hopf
structure, with the modified Lie generators $\wh X_\alpha$ primitive.
Thus $\U(\fg)$ and $\U(\fg^{\rm dec})$ are Hopf algebras 
in different symmetric monoidal categories.

\begin{remark}
The colour correspondence is not an identification of their
coproducts as ordinary algebra maps.
\end{remark}

\subsubsection{Ordinary Hopf algebra structures and the coproduct twist}
\label{subsec:Hopf-decolouring}

Recall from \eqref{eq:dec-iso} the common associative algebra
\[
 \CA
 =\U(\fg)\rtimes\C[\wh\Gamma]
 =\U(\fg^{\rm dec})\rtimes\C[\wh\Gamma].
\]
The two descriptions give $\CA$
ordinary Hopf structures, the coproducts of which will be denoted by $\Delta_{\rm col}$
and $\Delta_{\rm dec}$, respectively.

The bosonization of the braided enveloping algebra has
\begin{equation}\label{eq:appendix-bosonized-coproduct}
\begin{aligned}
 \Delta_{\rm col}(K_\chi)&=K_\chi\otimes K_\chi,\\
 \Delta_{\rm col}(X_\alpha)
 &=X_\alpha\otimes1+K_{\rho_\alpha}\otimes X_\alpha,
\end{aligned}
\end{equation}
where $\rho_\alpha=\omega(\alpha,-)
 =\sigma_\alpha\,\sigma(-,\alpha)^{-1}.$
Its counit is $\epsilon(K_\chi)=1$, $\epsilon(X_\alpha)=0$,
and its antipode satisfies
\[
 S_{\rm col}(K_\chi)=K_\chi^{-1},\qquad
 S_{\rm col}(X_\alpha)=-K_{\rho_\alpha}^{-1}X_\alpha.
\]
On the other hand, the smash product  of the ordinary enveloping algebra of
$\fg^{\rm dec}$ with the group algebra has a standard Hopf algebra structure with
\begin{equation}\label{eq:appendix-dec-coproduct}
 \Delta_{\rm dec}(K_\chi)=K_\chi\otimes K_\chi,
 \qquad
 \Delta_{\rm dec}(\wh X_\alpha)
 =\wh X_\alpha\otimes1+1\otimes\wh X_\alpha.
\end{equation}
Here $\epsilon(\wh X_\alpha)=0$ and
$S_{\rm dec}(\wh X_\alpha)=-\wh X_\alpha$.

For $\gamma\in\Gamma$, introduce the orthogonal idempotents
\beq\label{eq:idemp}
 e_\gamma=\frac1{|\Gamma|}
 \sum_{\chi\in\wh\Gamma}\chi(\gamma)^{-1}K_\chi.
\eeq
They satisfy
\[
 e_\gamma e_\delta=\delta_{\gamma \delta}e_\gamma,
 \qquad
 \sum_{\gamma\in\Gamma}e_\gamma=1,
 \qquad
 \Delta_{\rm col}(e_\gamma)=\Delta_{\rm dec}(e_\gamma)=\sum_{\mu+\nu=\gamma}e_\mu\otimes e_\nu.
\]
The first two relations follow directly
from character orthogonality.
To verify the third, note that
\[
\Delta_{\rm col}(e_\gamma)
=\Delta_{\rm dec}(e_\gamma)
=\frac1{|\Gamma|}
\sum_{\chi\in\wh\Gamma}
\chi(\gamma)^{-1}K_\chi\otimes K_\chi.
\]
Using the completeness of the
idempotents and the identity
$e_\alpha K_\chi=\chi(\alpha)e_\alpha$,
we can rewrite the right hand side as
\[
\begin{aligned}
&\sum_{\mu,\nu}\frac1{|\Gamma|}
\sum_{\chi\in\wh\Gamma}
\chi(\gamma)^{-1}
e_\mu K_\chi\otimes e_\nu K_\chi\\
&=\sum_{\mu,\nu}\frac1{|\Gamma|}
\sum_{\chi\in\wh\Gamma}
\chi(\gamma-\mu-\nu)^{-1}
e_\mu\otimes e_\nu\\
&=\sum_{\mu+\nu=\gamma}
e_\mu\otimes e_\nu.
\end{aligned}
\]

Define the invertible element
\begin{equation}\label{eq:appendix-twist}
 F=\sum_{\alpha,\beta\in\Gamma}
 \sigma(\alpha,\beta)^{-1}e_\alpha\otimes e_\beta
 \ \in\C[\wh\Gamma]^{\otimes2}.
\end{equation}

\begin{theorem}\label{thm:appendix-hopf-correspondence}
The two ordinary Hopf structures on
the common smash product algebra satisfy
\begin{equation}\label{eq:appendix-hopf-intertwining}
\Delta_{\rm dec}(a)=F^{-1}\Delta_{\rm col}(a)F,
\qquad a\in\CA.
\end{equation}
With this convention, the element
$F^{-1}$ is a normalised Drinfeld twist
for $(\CA,\Delta_{\rm col})$.
Thus the colour correspondence identifies
the two smash products as associative
algebras, while their Hopf structures
differ by an explicit coproduct twist.
\end{theorem}

\begin{proof}
The bicharacter identity and the formula for
$\Delta(e_\gamma)$ show that both $F$ and
$F^{-1}$ satisfy the twist cocycle identity.
The normalisation of $\sigma$ gives
\[
(\epsilon\otimes\id)(F^{\pm1})
=(\id\otimes\epsilon)(F^{\pm1})=1.
\]
Consequently,
$F^{-1}\Delta_{\rm col}(-)F$ is a
coassociative coproduct with the same
counit.

Put $\tau_\alpha=\sigma(-,\alpha)\in\wh\Gamma$.
The relations $e_\gamma X_\alpha=X_\alpha e_{\gamma-\alpha}$
imply
\begin{equation}\label{eq:appendix-twist-conjugation}
\begin{aligned}
 F^{-1}(X_\alpha\otimes1)F
 &=X_\alpha\otimes K_{\sigma_\alpha},\\
 F^{-1}(1\otimes X_\alpha)F
 &=K_{\tau_\alpha}\otimes X_\alpha.
\end{aligned}
\end{equation}
Since $F$ commutes with $K_\chi\otimes K_\psi$,
we obtain, using $\wh X_\alpha=X_\alpha K_{\sigma_\alpha}^{-1}$,
\[
\begin{aligned}
 F^{-1}\Delta_{\rm col}(\wh X_\alpha)F
 &=(X_\alpha\otimes K_{\sigma_\alpha}
   +K_{\rho_\alpha}K_{\tau_\alpha}\otimes X_\alpha)
   (K_{\sigma_\alpha}^{-1}\otimes K_{\sigma_\alpha}^{-1})\\
 &=\wh X_\alpha\otimes1+1\otimes\wh X_\alpha,
\end{aligned}
\]
where the last equality uses
$\rho_\alpha\tau_\alpha=\sigma_\alpha$.
The twisted coproduct also sends each $K_\chi$ to
$K_\chi\otimes K_\chi$.  It therefore agrees with
$\Delta_{\rm dec}$ on the generators of $\CA$, proving
\eqref{eq:appendix-hopf-intertwining}.  
Since the twisted coproduct and counit
agree with those of the decoloured
Hopf algebra, the twisted antipode
also agrees with $S_{\rm dec}$ by
uniqueness of the antipode.
\end{proof}

\begin{remark}
The equivalence of graded module categories in
Theorem~\ref{thm:module-correspondence} is an equivalence of
abelian categories without any reference to coproducts.
Theorem~\ref{thm:appendix-hopf-correspondence}
supplies its monoidal refinement:
the tensor products defined by
$\Delta_{\rm col}$ and $\Delta_{\rm dec}$
are related by the natural intertwining
isomorphisms given by the action of $F$
from the decoloured tensor product to
the colour tensor product, and by $F^{-1}$
in the opposite direction.
The coherence of these natural
isomorphisms follows from the twist
cocycle identity and the normalisation
of $F$.
Moreover, this monoidal equivalence is symmetric.
Indeed, let $b_{\rm col}$ denote the colour braiding
and $b_{\rm dec}$ the ordinary flip, and write
$F_{V,W}$ for the action of $F$ on $V\otimes W$.
Then
\[
b_{\rm col}\circ F_{V,W}
=
F_{W,V}\circ b_{\rm dec},
\]
as follows immediately from
\[
\omega(\alpha,\beta)\sigma(\alpha,\beta)^{-1}
=
\sigma(\beta,\alpha)^{-1}.
\]
Thus the colour correspondence yields an equivalence
of symmetric monoidal categories of graded modules.
\end{remark}

\begin{example}
For Scheunert's algebra $\mathfrak{sch}_3$
to be considered in Part~II,
we have $\Gamma=\Z_3^2$ and
$\sigma(\alpha,\beta)=\xi^{\alpha_1\beta_2}$, where $\xi$ is a primitive third root of unity.
Thus the twist has the concrete form
\[
 F=\sum_{\alpha,\beta\in\Z_3^2}
 \xi^{-\alpha_1\beta_2}e_\alpha\otimes e_\beta.
\]
\end{example}

\section{The intrinsic colour category $\mathcal O$}
\label{sec:colour-category-O-foundations}

This section lays the foundations for
an intrinsic graded category $\CO$
associated with a class of Lie colour
algebras, which we call
\emph{BGG-admissible}.
We begin by introducing the relevant
structural conditions.

\subsection{BGG-compatible and BGG-admissible
Lie colour algebras}
We maintain the standing assumptions on 
the grading abelian group $\Gamma$ and 
commutative factor $\omega$ that
$\Gamma$ is finite and $\omega$ is alternating.
Put 
\[
H=\wh\Gamma.
\]
The finiteness of $\Gamma$ ensures that
every $\C[H]$-module decomposes into
its character spaces.

\subsubsection{Definitions}

Recall that an ordinary semisimple Lie
algebra or Kac--Moody Lie algebra admits
a triangular decomposition associated
with a root space decomposition and a
choice of positive roots.
It provides the framework for the BGG
theory of highest weight representations; 
see, in particular, the general theory developed in \cite{MP}.
For easy reference, we call such a
triangular decomposition a
\emph{Cartan--Killing triangular decomposition}.

We introduce below a notion of graded
triangular decompositions for Lie colour
algebras, where the Cartan components 
are maximal graded commutative subalgebras
but do not facilitate a root space
decomposition in the usual sense.

Let
$
\fg=\bigoplus_{\alpha\in\Gamma}\fg_\alpha
$
be a complex Lie colour algebra with
decolouration $\fg^{\rm dec}$.

\begin{definition}
A \emph{graded triangular decomposition}
of $\fg$ is a decomposition
\beq\label{eq:decomp-colour}
\fg=\fn_-\oplus\fh\oplus\fn_+
\eeq
into graded Lie colour subalgebras
such that
\[
[\fh,\fh]=0,\qquad
[\fh,\fn_\pm]\subseteq\fn_\pm,
\]
where $\fh$ is maximal among graded
commutative Lie colour subalgebras
of $\fg$, and $\fn_-$ and $\fn_+$
admit a nondegenerate graded bilinear pairing
$
\langle-,-\rangle:
\fn_-\times\fn_+\longrightarrow\C,
$
which is homogeneous of degree $0$. 
\end{definition}

\begin{definition}
We say that $\fg$ has a
\emph{BGG-compatible decolouration}
if $\fg^{\rm dec}$ admits an
$H$-stable Cartan-Killing triangular decomposition
\beq\label{eq:decomp-ordinary}
\fg^{\rm dec}
=
\fn_-^{\rm dec}\oplus
\fh^{\rm dec}\oplus
\fn_+^{\rm dec}.
\eeq
\end{definition}

\begin{definition}
A graded triangular decomposition
$
\fg=\fn_-\oplus\fh\oplus\fn_+
$
of $\fg$ is called {\em BGG-compatible} if its decolouration 
$\fg^{\rm dec}
=
\fn_-^{\rm dec}\oplus
\fh^{\rm dec}\oplus
\fn_+^{\rm dec}$
is a Cartan-Killing triangular decomposition for $\fg^{\rm dec}$.
In this case, we set $\fb=\fh\oplus \fn_+$, and call $\fh$ the {\em colour Cartan subalgebra} 
and $\fb$ the {\em colour Borel subalgebra}.
\end{definition}

\begin{proposition}
\label{prop:BGG-triangular-correspondence}
Let $\fg$ be a finite dimensional complex Lie colour algebra
graded by a finite abelian group $\Gamma$,
with alternating commutative factor
$\omega$, and put $H=\wh\Gamma$.
Under the colour correspondence,
there is a bijection between
BGG-compatible graded triangular
decompositions of $\fg$ and
$H$-stable Cartan-Killing triangular decompositions
of $\fg^{\rm dec}$.
In particular, $\fg$ has a
BGG-compatible decolouration if and
only if it admits a BGG-compatible
graded triangular decomposition.
\end{proposition}

\begin{proof}
Recall that the colour correspondence
identifies the underlying
$\Gamma$-graded vector spaces of
$\fg$ and $\fg^{\rm dec}$ by
\[
X_\alpha\longmapsto
\wh X_\alpha
=X_\alpha K_{\sigma_\alpha}^{-1},
\qquad X_\alpha\in\fg_\alpha.
\]
By \eqref{eq:g-dec}, for homogeneous
$X_\alpha,Y_\beta\in\fg$,
\beq\label{eq:bracket}
[\wh X_\alpha,\wh Y_\beta]_0
=
\sigma(\alpha,\beta)^{-1}
\wh{[X_\alpha,Y_\beta]}.
\eeq
Since $\sigma(\alpha,\beta)\ne0$,
the correspondence preserves
vanishing brackets and the
subalgebra and normalisation
conditions for graded subspaces.

Suppose first that
\[
\fg^{\rm dec}
=
\fn_-^{\rm dec}\oplus
\fh^{\rm dec}\oplus
\fn_+^{\rm dec}
\]
is an $H$-stable BGG triangular
decomposition.

Since $H$ acts by grading
characters and $\Gamma$ is finite,
each $H$-stable subspace is graded.
Indeed, the projection onto its
degree-$\alpha$ component is given by
\[
p_\alpha
=
\frac1{|H|}
\sum_{\chi\in H}
\chi(\alpha)^{-1}\theta_\chi.
\]

Let $\fn_-$, $\fh$ and $\fn_+$
be the inverse images of the three
subspaces under the colour
correspondence. They are graded
Lie colour subalgebras, and
\[
\fg=\fn_-\oplus\fh\oplus\fn_+.
\]
Moreover,
\[
[\fh,\fh]=0,\qquad
[\fh,\fn_\pm]\subseteq\fn_\pm.
\]

We define the centraliser 
$C_\fg(\fh)=\{X\in\fg\mid [h, X]=0, \, \forall h\in \fh\}$
of $\fh$ with respect to the Lie colour
bracket, rather than the ordinary
commutator in $\U(\fg)$.
Since $\fh$ is graded,  $C_\fg(\fh)$ is also graded.
The bracket correspondence
\eqref{eq:bracket} therefore identifies
$C_\fg(\fh)$ with
$C_{\fg^{\rm dec}}(\fh^{\rm dec})$.
Since $\fh^{\rm dec}$ is self-centralising
in the ordinary Cartan-Killing triangular
decomposition, we obtain
\[
C_\fg(\fh)=\fh.
\]
In particular, $\fh$ is maximal
graded commutative.

Let $\kappa$ be the Killing form of
$\fg^{\rm dec}$. Its restriction to
$\fn_-^{\rm dec}\times\fn_+^{\rm dec}$
is nondegenerate.
Since $\kappa$ is invariant under the action
of $H$, for homogeneous elements
$\wh X_\alpha$ and $\wh Y_\beta$ we have
\[
\kappa(\wh X_\alpha,\wh Y_\beta)
=
\chi(\alpha+\beta)
\kappa(\wh X_\alpha,\wh Y_\beta),
\qquad \chi\in H.
\]
Thus the pairing vanishes unless
$\alpha+\beta=0$.
Pulling it back through the colour
correspondence gives a nondegenerate
graded bilinear pairing
\[
\langle-,-\rangle:
\fn_-\times\fn_+\longrightarrow\C
\]
homogeneous of degree zero.
Thus the lifted decomposition is
a BGG-compatible graded triangular
decomposition of $\fg$.
\end{proof}

\begin{definition}
\label{def:BGG-admissible}
A \emph{BGG-admissible Lie colour algebra}
is a finite dimensional complex Lie
colour algebra $\fg$ with semisimple
decolouration, equipped with a fixed
BGG-compatible graded triangular
decomposition \eqref{eq:decomp-colour}.
\end{definition}

\begin{remark}\label{rmk:CW-def}
If a finite dimensional Lie colour algebra
satisfies the Cartan--Weyl paradigm
in the sense of \cite{Z26}, it is BGG-admissible.
In this case,  the colour Cartan subalgebra $\fh$
is concentrated in degree zero:
\[
\fh=\fh_0.
\]
Thus $\fh=\fh^{\rm dec}$, 
and the grading character group
$H$ acts trivially on $\fh$.
\end{remark}

\begin{remark} In Section \ref{subsubsec:BGG-adm-construct},
we construct infinite families of examples of BGG-admissible 
simple Lie colour algebras, whose grading character groups 
act  nontrivially on the colour Cartan subalgebras.
\end{remark}

Given a Lie colour algebra $\fg$ with a BGG-compatible 
triangular decomposition \eqref{eq:decomp-colour}, 
the colour correspondence gives 
the common smash product algebra  \eqref{eq:dec-iso},
\[
\mathcal A=\U(\fg)\rtimes\C[\wh\Gamma]
           =\U(\fg^{\rm dec})\rtimes\C[\wh\Gamma],
\]
where $\U(\fg)$ denotes the universal enveloping colour algebra of $\fg$, 
while $\U(\fg^{\rm dec})$ is the ordinary universal enveloping algebra of the Lie algebra 
$\fg^{\rm dec}$. 
Set 
\begin{align*}
\mathcal H_{\rm col}&=\U(\fh)\rtimes\C[\wh\Gamma],&
\mathcal B_{\rm col}&=\U(\fb)\rtimes\C[\wh\Gamma],\\
\mathcal H_{\rm dec}&=\U(\fh^{\rm dec})\rtimes\C[\wh\Gamma],&
\mathcal B_{\rm dec}&=\U(\fb^{\rm dec})\rtimes\C[\wh\Gamma],
\end{align*}
where $\fb^{\rm dec}=\fh^{\rm dec}\oplus\fn_+^{\rm dec}$.
\begin{lemma}\label{lem:cartan-borel-smash-equality}
Inside $\mathcal A$ one has
\[
\mathcal H_{\rm col}=\mathcal H_{\rm dec},\qquad
\mathcal B_{\rm col}=\mathcal B_{\rm dec}.
\]
\end{lemma}
\begin{proof}
For homogeneous $X_\alpha\in\fg_\alpha$, 
the decoloured generator is $\wh X_\alpha=X_\alpha K_{\sigma_\alpha}^{-1}$, 
and conversely $X_\alpha=\wh X_\alpha K_{\sigma_\alpha}$. 
Hence adjoining $\C[\wh\Gamma]$ to the homogeneous generators 
of any graded Lie subalgebra gives the same associative subalgebra 
as adjoining it to their decoloured counterparts. 
Applying this to $\fh$ and $\fb$ we obtain the lemma.
\end{proof}

\subsubsection{BGG compatibility and
automorphisms of semisimple Lie algebras}

Gradings of finite dimensional semisimple
Lie algebras by finite abelian groups
have been extensively studied; see,
for example, the work of Bahturin
and collaborators \cite{BK, BKM} and the monograph
of Elduque and Kochetov \cite{EK}.
Such gradings give rise to finite
diagonalizable subgroups of the
automorphism group through the
grading character action.
For our purposes, the relevant question
is whether the grading character action
preserves a Cartan--Killing triangular
decomposition. The following elementary
criterion follows from the standard
structure of the automorphism group
of a complex semisimple Lie algebra.

Let $\mathfrak s$ be a finite dimensional
complex semisimple Lie algebra, and put
$G=\operatorname{Int}(\mathfrak s)$, the group of inner automorphisms.
Fix a Cartan--Borel pair
$(\mathfrak t,\mathfrak b)$, and let
$T\subseteq G$ be the corresponding
maximal torus.

Choose a pinning of $\mathfrak s$,
consisting of the Cartan--Borel pair
$(\mathfrak t,\mathfrak b)$ together
with a nonzero root vector
$e_\alpha\in\mathfrak s_\alpha$
for each simple root $\alpha$.
Let $D$ be the group of automorphisms
preserving this pinning, allowing
permutations of the simple roots and
their chosen root vectors.
Then $D$ is naturally isomorphic to
the automorphism group of the Dynkin
diagram, including permutations of
isomorphic simple components.

Recall the standard decomposition
\[
\operatorname{Aut}(\mathfrak s)
=G\rtimes D.
\]

\begin{proposition}
\label{prop:BGG-automorphism-criterion}
Let $H$ be a finite subgroup of
$\operatorname{Aut}(\mathfrak s)$.
The following conditions are equivalent:
\begin{enumerate}
\item $H$ preserves a Cartan--Borel
pair of $\mathfrak s$.
\item $H$ preserves a Cartan--Killing
triangular decomposition of
$\mathfrak s$.
\item $H$ is conjugate in
$\operatorname{Aut}(\mathfrak s)$
to a subgroup of $T\rtimes D$.
\end{enumerate}
\end{proposition}

\begin{proof}
The equivalence of the first two
conditions is immediate.

The stabiliser of the fixed
Cartan--Borel pair in
$\operatorname{Aut}(\mathfrak s)$
is $T\rtimes D$.
Since all Borel subalgebras are conjugate
under $G$, and all Cartan subalgebras
contained in a fixed Borel subalgebra
are conjugate under the corresponding
Borel subgroup of $G$, all Cartan--Borel
pairs are conjugate under $G$.   
 A subgroup
preserves some such pair if and
only if it is conjugate to a
subgroup of $T\rtimes D$.
\end{proof}

\begin{corollary}
\label{cor:BGG-admissibility-criterion}
Let $\fg$ be a finite dimensional
Lie colour algebra with semisimple
decolouration $\mathfrak s$, and let
$H=\wh\Gamma$ act on $\mathfrak s$
through grading characters.
Then $\fg$ admits a BGG-compatible
graded triangular decomposition, and
hence can be equipped with the structure
of a BGG-admissible Lie colour algebra,
if and only if the image of $H$ in
$\operatorname{Aut}(\mathfrak s)$
is conjugate to a subgroup of
$T\rtimes D$.
\end{corollary}

\begin{proof}
This follows from
Propositions~
\ref{prop:BGG-triangular-correspondence}
and
\ref{prop:BGG-automorphism-criterion}.
\end{proof}

\subsubsection{A family of BGG-admissible Lie colour algebras}
\label{subsubsec:BGG-adm-construct}

The construction given below applies Scheunert's general 
change of commutative factor procedure \cite{Sch79} 
to cyclic current Lie algebras. It extends the structure of 
the \(\mathbb Z_3^2\)-graded example \cite{Sch79} considered in Part II 
to arbitrary finite dimensional complex simple Lie algebras 
and cyclic grading groups.

Let $\fa$ be a finite dimensional
complex simple Lie algebra with a
$\Z_n$-grading
\[
\fa=\bigoplus_{r\in\Z_n}\fa_r.
\]
Assume that $\fa$ admits a
Cartan--Killing triangular decomposition
\[
\fa=\fn_-^{\fa}\oplus
\fh^{\fa}\oplus\fn_+^{\fa}
\]
such that $\fn_-^{\fa}$,
$\fh^{\fa}$ and $\fn_+^{\fa}$
are all $\Z_n$-graded subalgebras.

Put
$
\Gamma=\Z_n^2,
$
and let $\eta$ be a primitive
$n$-th root of unity. Define
\[
\omega(\alpha,\beta)
=\eta^{\alpha_1\beta_2-\alpha_2\beta_1},
\qquad
\sigma(\alpha,\beta)
=\eta^{\alpha_1\beta_2}.
\]
Consider the current Lie algebra
\[
\mathfrak s_n
=\mathfrak a\otimes\C[\Z_n]
\]
with the standard Lie bracket 
\[
[x\ot f, y\ot g]_0=[x, y]\ot f g, \quad x\ot f, \, y\ot g\in \fs_n.
\]
For $x_r\in\mathfrak a_r$, assign
\[
\deg(x_r\otimes z^i)
=(i,i+r).
\]
This defines a $\Gamma$-grading
of $\mathfrak s_n$.

On homogeneous elements of $\mathfrak s_n$, define
\[
[X_\alpha,Y_\beta]_\omega
=
\sigma(\alpha,\beta)
[X_\alpha,Y_\beta]_0.
\]
This yields a Lie colour algebra. 
We have the following result. 

\begin{proposition}
\label{prop:generalised-Scheunert}
The preceding construction defines
a finite dimensional graded-simple Lie colour
algebra $\fg_n(\mathfrak a)$ with
commutative factor $\omega$.
Its decolouration satisfies
\[
\fg_n(\mathfrak a)^{\rm dec}
\cong
\mathfrak a^{\oplus n}.
\]
Moreover, the triangular decomposition of
$\fa$ induces a BGG-compatible graded
triangular decomposition of $\fg_n(\fa)$,
making it BGG-admissible.
\end{proposition}

\begin{proof}
Since $\sigma$ is a bicharacter
and
$
\omega(\alpha,\beta)
=
\frac{\sigma(\alpha,\beta)}
{\sigma(\beta,\alpha)},
$
the twisted bracket satisfies
colour skew-symmetry and the colour
Jacobi identity, by the cocycle
identity and the ordinary Jacobi
identity of $\mathfrak s_n$.

By the colour correspondence,
$\fg_n(\fa)^{\rm dec}$ is isomorphic
to $\mathfrak s_n$ as a graded ordinary Lie algebra.
The Fourier
decomposition of $\C[\Z_n]$
gives
\[
\mathfrak s_n\cong
\mathfrak a^{\oplus n},
\]
which is semisimple.
Let
\[
\mathfrak N_\pm
=\fn_\pm^{\fa}\ot\C[\Z_n],
\qquad
\mathfrak T
=\fh^{\fa}\ot\C[\Z_n].
\]
Then
\[
\mathfrak s_n
=\mathfrak N_-\oplus
\mathfrak T\oplus\mathfrak N_+
\]
is a Cartan--Killing triangular
decomposition of $\mathfrak s_n$.

Since $\fn_\pm^{\fa}$ and
$\fh^{\fa}$ are $\Z_n$-graded,
the subalgebras $\mathfrak N_\pm$
and $\mathfrak T$ are $\Gamma$-graded.
Consequently, they are stable under
the grading character group
$\wh\Gamma$.
Thus $\mathfrak s_n$ admits a
$\wh\Gamma$-stable Cartan--Killing
triangular decomposition, and
$\fg_n(\fa)$ is BGG-admissible by
Proposition~
\ref{prop:BGG-triangular-correspondence}.

It remains to prove graded simplicity.

Under the Fourier decomposition,
$
\mathfrak s_n\cong\fa^{\oplus n},
$
and the grading character group
$\wh\Gamma$ acts transitively on
the $n$ simple ideals, since the
characters acting by
\[
x_r\ot z^i\longmapsto
\eta^{pi}x_r\ot z^i,
\qquad p\in\Z_n,
\]
cyclically permute the Fourier
components.

Every ideal of $\mathfrak s_n$ is
a direct sum of some of these simple
ideals. Hence its only
$\wh\Gamma$-stable ideals are
$0$ and $\mathfrak s_n$.
Since $\wh\Gamma$-stability is
equivalent to $\Gamma$-gradedness,
$\mathfrak s_n$ is graded simple.
Finally, cocycle twisting preserves
graded ideals, so $\fg_n(\fa)$
is graded simple as well.
\end{proof}

\begin{remark}
Let $\fg$ be a finite dimensional Lie colour
algebra with semisimple decolouration
\[
\fg^{\rm dec}
=\mathfrak s_1\oplus\cdots\oplus\mathfrak s_r,
\]
where the $\mathfrak s_i$ are simple ideals.
The grading character group $H=\wh\Gamma$
permutes these simple ideals.
Since the colour correspondence identifies
graded ideals of $\fg$ with $H$-stable
ideals of $\fg^{\rm dec}$, we have
\[
\fg\text{ is graded simple}
\quad\Longleftrightarrow\quad
H\text{ acts transitively on }
\{\mathfrak s_1,\ldots,\mathfrak s_r\}.
\]
Consequently, if $\fg$ is graded simple,
then all the simple ideals of
$\fg^{\rm dec}$ are mutually isomorphic.

In particular, graded simplicity of
$\fg$ does not require its decolouration
to be simple. The algebras
$\fg_n(\fa)$ constructed above provide
examples with arbitrarily many simple
ideals in their decolourations.
\end{remark}

\begin{example}[Scheunert-type Lie colour algebras]
\label{ex:Scheunert-series}
Let $\fa=\fsl_2$, with standard generators
$e,f,h$ satisfying
\[
[h,e]=2e,\qquad [h,f]=-2f,\qquad [e,f]=h.
\]
For each integer $n\geq 2$, equip $\fsl_2$
with the $\Z_n$-grading determined by
\beq\label{eq:Zn-deg}
\deg e={1},\qquad
\deg f=-{1},\qquad
\deg h={0}.
\eeq
This grading is compatible with the
standard triangular decomposition
\[
\fsl_2=\C f\oplus\C h\oplus\C e.
\]

Applying the preceding construction,
we obtain a series of $\Z_n^2$-graded
Lie colour algebras
\[
\mathfrak{sch}_n:=\fg_n(\fsl_2),
\qquad n\geq 2.
\]
By Proposition~\ref{prop:generalised-Scheunert},
each $\mathfrak{sch}_n$ is graded simple
and BGG-admissible, with
\[
\mathfrak{sch}_n^{\rm dec}
\cong\fsl_2^{\oplus n}.
\]
In particular, $\mathfrak{sch}_3$ is
the member corresponding to Scheunert's
$\Z_3^2$-graded Lie colour algebra
considered in Part II.
\end{example}

\begin{remark}
The $\Z_n$-grading for $\fsl_2$ discussed in Example \ref{ex:Scheunert-series} 
generalises to any Lie algebra $\fa$ defined by a Serre presentation. 
If $\{ e_i, f_i, h_i\mid i=1, 2, \dots, r\}$ is the set of Chevalley generators, 
we let $\Theta=\{d_i\in\Z_n\mid i=1, 2, \dots, r\}$, then 
there is a unique  $\Z_n$-grading for $\fa$ associated with $\Theta$ 
such that $\deg e_i=d_i$, $\deg f_i=-d_i$ and $\deg h_i=0$ for all $i$. 
\end{remark}

\subsection{Intrinsic and smash product categories $\mathcal O$}

\begin{remark}
Hereafter  $\fg$ denotes a BGG-admissible finite dimensional
complex Lie colour algebra with a semisimple
decolouration $\fg^{\rm dec}$ and a fixed
BGG-compatible graded triangular decomposition \eqref{eq:decomp-colour}.
\end{remark}

We put $\fb=\fh\oplus \fn_+$.
\begin{definition}\label{def:intrinsic-colour-O}
The \emph{colour category $\mathcal O^{\rm col}(\fg)$} is the full subcategory of $\Gamma$-graded $\U(\fg)$-modules $M$ such that
\begin{enumerate}
\item $M$ is finitely generated over $\U(\fg)$;
\item $M|_{\U(\fh)}$ is semisimple in the category of $\Gamma$-graded $\U(\fh)$-modules;
\item $M$ is locally finite over $\U(\fb)$, i.e.,  every vector belongs to a finite dimensional $\U(\fb)$-submodule.
\end{enumerate}
Morphisms are degree-preserving module homomorphisms.
\end{definition}

Note that conditions (2) and (3) imply
that every simple graded Cartan summand
of $M$ is finite dimensional.

\begin{lemma}\label{lem:intrinsic-colour-O-abelian}
The intrinsic colour category
$\mathcal O^{\rm col}(\fg)$ is closed
under taking finite direct sums,
graded submodules and graded quotients.
In particular, it is an abelian category,
with kernels and cokernels inherited
from the category of graded
$\U(\fg)$-modules.
Its simple objects are precisely the
simple graded $\U(\fg)$-modules
belonging to $\mathcal O^{\rm col}(\fg)$.
\end{lemma}

\begin{proof}
Closure under finite direct sums follows
immediately from the defining conditions.

Since $\U(\fg)$ is Noetherian (see Section \ref{sect:background}), graded
submodules of finitely generated
$\U(\fg)$-modules are finitely generated,
as are their graded quotients.
Moreover, graded Cartan semisimplicity
and local Borel finiteness are inherited
by graded submodules and graded quotients.

Consequently, $\mathcal O^{\rm col}(\fg)$
is a full additive subcategory of the
abelian category of graded $\U(\fg)$-modules,
closed under taking kernels and cokernels.
It is therefore itself an abelian category,
with the inherited kernels and cokernels.

The assertion concerning simple objects
follows immediately from closure under
taking graded submodules.
\end{proof}

\begin{definition}\label{def:smash-O}
Let $\mathcal O_{\rm col}(\mathcal A)$ be the full subcategory of $\mathcal A$-modules which are finitely generated over $\mathcal A$, semisimple over $\mathcal H_{\rm col}$, and locally finite over $\mathcal B_{\rm col}$. Define $\mathcal O_{\rm dec}(\mathcal A)$ by the same conditions with $\mathcal H_{\rm dec}$ and $\mathcal B_{\rm dec}$ in place of the colour subalgebras.
\end{definition}

\begin{theorem}[Colour and smash product categories]\label{thm:colour-smash-O}
Extension of the grading character action gives a canonical equivalence
\[
\mathcal O^{\rm col}(\fg)\simeq\mathcal O_{\rm col}(\mathcal A),
\]
which will be called the grading-extension equivalence. 
Moreover, inside $\operatorname{Mod}(\mathcal A)$,
\[
\mathcal O_{\rm col}(\mathcal A)=\mathcal O_{\rm dec}(\mathcal A).
\]
\end{theorem}
\begin{proof}
By Theorem~\ref{thm:module-correspondence},
extension of the grading character action
gives a canonical equivalence between
the category of graded $\U(\fg)$-modules
and the category of $\CA$-modules.
We check that this equivalence preserves
the three defining conditions.

Since $\CA$ is a finite free left
$\U(\fg)$-module, finite generation over
$\CA$ is equivalent to finite generation
over $\U(\fg)$ for an $\CA$-module.

The grading-extension equivalence restricts
to an equivalence between graded
$\U(\fh)$-modules and $\CH_{\rm col}$-modules.
Since this equivalence preserves simple
objects and arbitrary direct sums,
graded semisimplicity over $\U(\fh)$
is equivalent to semisimplicity over
$\CH_{\rm col}$.

Finally, the smash product relations in 
Lemma \ref{lem:cartan-borel-smash-equality} give
\[
\mathcal B_{\rm col}m
=\sum_{\chi\in\wh\Gamma}
K_\chi\bigl(\U(\fb)m\bigr)
\]
for every element $m$ of an $\CA$-module.
Since $\wh\Gamma$ is finite,
$\mathcal B_{\rm col}m$ is finite
dimensional if and only if $\U(\fb)m$
is finite dimensional.
Thus local Borel finiteness is preserved.
Consequently, the grading-extension
equivalence restricts to the canonical
equivalence
\[
\mathcal O^{\rm col}(\fg)
\simeq\mathcal O_{\rm col}(\CA).
\]
The literal equality
\[
\mathcal O_{\rm col}(\CA)
=\mathcal O_{\rm dec}(\CA)
\]
follows directly from
Lemma~\ref{lem:cartan-borel-smash-equality},
since the Cartan and Borel smash product
subalgebras occurring in the two
definitions coincide inside $\CA$.
\end{proof}

We will use the same notation $\mathcal O(\mathcal A)$ 
for both $\mathcal O_{\rm col}(\mathcal A)$ and $\mathcal O_{\rm dec}(\mathcal A)$.

\subsection{Colour Verma modules and their simple quotients}

Assume that $\fg$ is a BGG-admissible finite dimensional
complex Lie colour algebra with a fixed
BGG-compatible graded triangular decomposition \eqref{eq:decomp-colour}. 
We put 
\[
R=\U(\fh),\qquad R_0=\U(\fh)_0.
\]

We will need the following general result 
to study graded $R$-modules.  
\begin{lemma}
\label{lem:unique-graded-simple-quotient}
Let $A=\bigoplus_{\gamma\in\Gamma}A_\gamma$
be a unital associative algebra graded by
a group $\Gamma$, and suppose that
$A_0=\C 1$.
Then $A$ has a unique maximal proper
graded left ideal $J_{\rm gr}(A)$.
Consequently, the regular graded left
$A$-module has a unique simple graded
quotient
\[
\ol A=A/J_{\rm gr}(A).
\]
Moreover,
$
\left(\ol A\right)_0=\C\ol 1.
$
\end{lemma}

\begin{proof}
Let $I$ be a proper graded left ideal
of $A$. We must have $I_0=0$, as
otherwise $1\in I$. 
Denote by $J_{\rm gr}(A)$ the sum of all proper
graded left ideals of $A$. It follows that the
degree $0$ component of $J_{\rm gr}(A)$ is $0$, 
and hence $J_{\rm gr}(A)$ is a proper left ideal. 

By construction, every proper graded
left ideal is contained in
$J_{\rm gr}(A)$. Thus it is the unique
maximal proper graded left ideal, and
$A/J_{\rm gr}(A)$ is graded simple.

Finally, since $J_{\rm gr}(A)_0=0$, we have
$
(\ol A)_0
=A_0/J_{\rm gr}(A)_0
=\C\ol 1.
$
\end{proof}

Return to the Cartan enveloping algebra.  
We have the following result.

\begin{theorem}\label{thm:general-simple-graded-Cartan}
The following statements hold.

\begin{enumerate}
\item
$R_0=R^{\wh\Gamma}$, the subalgebra of $\wh\Gamma$-invariants. It is a finitely generated
commutative $\C$-algebra contained
in the centre of $R$, and $R$ is
finite as an $R_0$-module.

\item
For every maximal ideal
$\fm\in\operatorname{MaxSpec}(R_0)$,
the graded $R$-module
\[
W_{\fm}=R/\fm R
\]
is finite dimensional and 
has a unique simple graded quotient,
denoted by $\ol W_{\fm}$.
Its degree-zero component is
one dimensional.

\item
Every finite dimensional simple graded
$R$-module is isomorphic, by a
degree-preserving isomorphism, to a degree shifted module 
$
\ol W_{\fm}\langle\gamma\rangle
$
for some
$\fm\in\operatorname{MaxSpec}(R_0)$
and $\gamma\in\Gamma$.

The maximal ideal $\fm$ is
uniquely determined. For fixed
$\fm$,  let
\beq\label{eq:Gamma-m}
\Gamma_{\fm}
=
\{\gamma\in\Gamma\mid
\ol W_{\fm}\langle\gamma\rangle
\cong\ol W_{\fm}\}.
\eeq
Then 
two such shifts are
isomorphic precisely when their
degrees differ by an element of $\Gamma_\fm$.
\end{enumerate}
Put
\beq \label{eq:PR-Gamma}
\SP_\Gamma(R)
:=
\coprod_{\fm\in
\operatorname{MaxSpec}(R_0)}
\Gamma/\Gamma_{\fm}.
\eeq
Then the isomorphism classes of
finite dimensional simple graded
$R$-modules are parametrised by
$\mathscr P_\Gamma(R)$.
\end{theorem}

\begin{proof}
Since $[\fh,\fh]=0$ and $\dim\fh<\infty$,
the enveloping algebra $R$ is graded
commutative and is generated by finitely
many homogeneous elements.
In particular, its degree zero subalgebra
$R_0$ is commutative and central in $R$.

Under the grading character action of
$H=\wh\Gamma$, each homogeneous component
$R_\alpha$ satisfies
\[
\chi\cdot r_\alpha=\chi(\alpha)r_\alpha,
\qquad
r_\alpha\in R_\alpha,\quad \chi\in H.
\]
Since the characters of $\Gamma$ separate
its elements, the invariant subalgebra
is precisely the degree zero subalgebra,
that is, $R^H=R_0$.

Choose a homogeneous basis
$x_1,\ldots,x_r$ of $\fh$.
By the colour PBW theorem, the ordered
monomials
\[
M_{\bf k}=x_1^{k_1}\cdots x_r^{k_r},
\qquad
{\bf k}\in\Z_{\geq0}^{\,r},
\]
form a basis of $R$.

Since $\Gamma$ is finite, choose
positive integers $N_i$ such that
$N_i\deg x_i=0$.
The nonzero elements $x_i^{N_i}$
belong to $R_0$ and hence are central.
Let $B$ be the commutative subalgebra
of $R_0$ generated by these elements.
By reducing the exponents in the
colour PBW monomials modulo $N_i$,
we see that $R$ is generated as a
$B$-module by the finitely many
monomials
\[
x_1^{s_1}\cdots x_r^{s_r},
\qquad 0\leq s_i<N_i.
\]
Since the reduction preserves the
total degree of each monomial,
$R_0$ is generated as a $B$-module
by those bounded-exponent monomials
of total degree zero.
Thus $R_0$ is a finitely generated
commutative $\C$-algebra, and $R$
is finite over $R_0$.

Let $\fm$ be a maximal ideal
of $R_0$. Since $R_0$ is central,
$\fm R$ is a graded two-sided
ideal of $R$. Moreover,
\[
(W_{\fm})_0
=
R_0/\fm
\cong\C,
\]
where the last isomorphism follows
from the Nullstellensatz.

The algebra $W_{\fm}$ is
finite dimensional, and
Lemma~\ref{lem:unique-graded-simple-quotient}
applies to it. Hence it has a unique
simple graded quotient
$\ol W_{\fm}$, with
\[
(\ol W_{\fm})_0\cong\C.
\]

Now let $V$ be a finite dimensional
simple graded $R$-module.
Every element $u_0\in R_0$ acts on $V$
as a degree-preserving endomorphism
commuting with the $R$-action.
Since $V$ is finite dimensional,
this endomorphism has an eigenvalue $c$.
The image under $u_0-c$ is a proper
graded $R$-submodule of $V$, and
hence must be zero by graded simplicity.
Thus the action of $R_0$ determines
a character
\[
\chi_V:R_0\longrightarrow\C.
\]
Let $\fm=\ker\chi_V$. This is a maximal ideal
uniquely determined by the action of
$R_0$. 

Choose a nonzero homogeneous vector
$v\in V_\gamma$. Since $V$ is
graded simple, $Rv=V$.
The map
\[
R\longrightarrow V\langle-\gamma\rangle,
\qquad r\longmapsto rv,
\]
is therefore a degree-preserving
epimorphism.
Since $\fm$ annihilates $V$,
this map factors through
\[
W_{\fm}
\twoheadrightarrow
V\langle-\gamma\rangle.
\]
By uniqueness of the simple graded
quotient,
$
V\langle-\gamma\rangle
\cong\ol W_{\fm},
$
and hence
\[
V\cong
\ol W_{\fm}\langle\gamma\rangle.
\]

Finally, two shifts of
$\ol W_{\fm}$ are isomorphic
if and only if their difference belongs
to $\Gamma_{\fm}$, by the
definition of this subgroup.
This proves the theorem.
\end{proof}

\begin{remark}
Every simple graded $R$-module is
automatically finite dimensional.
Indeed, such a module $V$ is generated
over $R$ by any nonzero homogeneous
vector. Since $R$ is finite over $R_0$,
the module $V$ is finitely generated
over $R_0$.
Choose a maximal ideal $\fm$ of $R_0$
in the support of $V$:
\[
\operatorname{Supp}_{R_0}(V)
=
\{\mathfrak p\in\operatorname{Spec}(R_0):
V_{\mathfrak p}\ne0\}.
\]
By Nakayama's lemma,
$V/\fm V\ne0$.
Since $\fm V$ is a graded $R$-submodule,
graded simplicity implies that
$\fm V=0$.
Thus $V$ is a finitely generated
module over $R_0/\fm\cong\C$,
and hence is finite dimensional.
\end{remark}

\begin{remark}
\label{rem:graded-Cartan-homogeneous-dimensions}
Every finite dimensional simple graded
$\U(\fh)$-module $V$ has the property that
\[
\dim V_\gamma\leq 1, 
\quad \forall \gamma\in\Gamma.
\]
Indeed, let $0\ne v\in V_\gamma$.
By graded simplicity, $V=\U(\fh)v$.
Since $\U(\fh)_0$ acts on $V$ by scalars,
every element of $V_\gamma$ is a scalar
multiple of $v$, and
$
V_\gamma=\C v.
$
Hence
\[
\dim V=|\operatorname{Supp}_\Gamma V|\leq|\Gamma|, \quad \operatorname{Supp}_\Gamma V=\{\gamma\in\Gamma\mid V_\gamma\ne 0\}.
\]
Moreover, by
Theorem~\ref{thm:general-simple-graded-Cartan},
\[
\operatorname{Supp}_\Gamma
\ol W_{\fm}
=\Gamma_{\fm}.
\]
Indeed, a nonzero homogeneous vector of
degree $\gamma$ in $\ol W_{\fm}$
gives an isomorphism
$\ol W_{\fm}\langle-\gamma\rangle
\cong\ol W_{\fm}$,
and the converse follows from
$(\ol W_{\fm})_0\ne0$.
Consequently,
\[
\dim\ol W_{\fm}
=|\Gamma_{\fm}|,
\]
and the number of isomorphism classes
of simple graded $R$-modules with
central character $\fm$ is
$[\Gamma:\Gamma_{\fm}]$.
\end{remark}

\begin{remark}
Although $R=\U(\fh)$ is generally
noncommutative as an ordinary algebra,
its degree zero subalgebra $R_0$
is contained in the centre of $R$.
Thus the affine variety
\[
X=\operatorname{MaxSpec}(R_0)
\]
provides a natural geometric parameter
space for the characters of $R_0$
afforded by finite dimensional
simple graded $R$-modules.

For each $\fm\in X$, the fibre
\[
R(\fm)=R/\fm R
\]
is a finite dimensional graded algebra,
and the simple graded $R$-modules
with central character $\fm$
are precisely the simple graded
$R(\fm)$-modules.

Hence $\mathscr P_\Gamma(R)$ may be
viewed as a family of graded simple
module classes over the affine variety
$X$. In general the fibres are
noncommutative, and their graded
representation theory may vary with
$\fm$. This provides a
noncommutative analogue of the
geometric description encountered
for Scheunert's algebra in Part II.
\end{remark}

\begin{theorem}
\label{thm:general-simple-graded-Borel}
Every finite dimensional simple
graded $\U(\fb)$-module is annihilated
by $\fn_+$.
Consequently, restriction to $\fh$
gives a bijection between the
isomorphism classes of finite dimensional
simple graded $\U(\fb)$-modules and
finite dimensional simple graded
$\U(\fh)$-modules. The inverse
correspondence is given by extending
the action of $\fh$ to $\fb$ with
$\fn_+$ acting trivially.
\end{theorem}

\begin{proof}
Let $V$ be a finite dimensional simple
graded $\U(\fb)$-module. 
Then $H$ naturally acts on $V$ by grading characters, 
making $V$ a simple $\mathcal B_{\rm col}$-module. 
Under the colour correspondence, $V$ becomes a
finite dimensional simple $\mathcal B_{\rm dec}$-module.

Since the triangular decomposition is
BGG-compatible, $\fb^{\rm dec}
= \fh^{\rm dec}\oplus\fn_+^{\rm dec}
$
is a Borel subalgebra of the semisimple
Lie algebra $\fg^{\rm dec}$. Hence
$\fb^{\rm dec}$ is solvable and
\[
[\fb^{\rm dec},\fb^{\rm dec}]
=
\fn_+^{\rm dec}.
\]
By Lie's theorem, the action of
$\fb^{\rm dec}$ on $V$ can be
simultaneously upper triangularised.
Its derived algebra
$\fn_+^{\rm dec}$ therefore acts
by strictly upper triangular
operators. In particular,
\[
V^{\fn_+^{\rm dec}}
=
\{v\in V\mid
xv=0\text{ for all }
x\in\fn_+^{\rm dec}\}\ne \{0\}.
\]

Since $\fn_+^{\rm dec}$ is an ideal
of $\fb^{\rm dec}$, this subspace
is stable under $\fb^{\rm dec}$.
It is also $H$-stable, because
$H$ preserves $\fn_+^{\rm dec}$.
Thus $V^{\fn_+^{\rm dec}}$ is a
nonzero $\mathcal B_{\rm dec}$-submodule of $V$.
By $\mathcal B_{\rm dec}$-simplicity of $V$,
we have $
V^{\fn_+^{\rm dec}}=V.
$
Therefore
\[
\fn_+^{\rm dec}V=0.
\]

For each homogeneous $X_\alpha\in\fn_+$,
the corresponding decoloured generator is
\[
\widehat X_\alpha
=
X_\alpha K_{\sigma_\alpha}^{-1}.
\]
Since $K_{\sigma_\alpha}$ acts
invertibly on $V$, the vanishing of
$\fn_+^{\rm dec}V$ implies
$\fn_+V=0$.

It follows that $V$ is a simple
graded $\U(\fh)$-module.
Conversely, every finite dimensional
simple graded $\U(\fh)$-module
extends to a simple graded
$\U(\fb)$-module by letting
$\fn_+$ act trivially.
These constructions are mutually
inverse, proving the theorem.
\end{proof}

\begin{corollary}
\label{cor:general-simple-graded-Borel}
For each
$\fm\in\operatorname{MaxSpec}(R_0)$,
let $\ol W_{\fm}$ be the unique
simple graded quotient of
$R/\fm R$, regarded as a
$\U(\fb)$-module with $\fn_+$ acting
trivially.
Then every finite dimensional simple
graded $\U(\fb)$-module is isomorphic to
$
\ol{W}_{\fm}\langle\gamma\rangle
$
for some $\fm$ and
$\gamma\in\Gamma$.
Moreover, the isomorphism classes of
these modules are parametrised by $\SP_\Gamma(R)$ (see \eqref{eq:PR-Gamma}).
\end{corollary}

\begin{proof}
This follows immediately from
Theorems~\ref{thm:general-simple-graded-Cartan}
and~\ref{thm:general-simple-graded-Borel}.
\end{proof}

For a finite dimensional simple graded
$\U(\fh)$-module $V$, extend its action to
$\U(\fb)$ by letting $\fn_+$ act trivially.
Define the \emph{colour Verma module}
induced from $V$ by
\[
M_{\rm col}(V)
=
\U(\fg)\ot_{\U(\fb)}V.
\]
It is naturally a graded $\U(\fg)$-module.
By the colour PBW theorem, its underlying
graded vector space is isomorphic to
$\U(\fn_-)\ot V$.

\begin{lemma}
\label{lem:colour-Verma-in-O}
For every finite dimensional simple graded
$\U(\fh)$-module $V$, the colour Verma
module $M_{\rm col}(V)$ belongs to
$\mathcal O^{\rm col}(\fg)$.
\end{lemma}
\begin{proof}
Since $V$ is finite dimensional,
$M_{\rm col}(V)$ is finitely generated.

The graded simple $\U(\fh)$-module $V$
is naturally a simple $\CH_{\rm col}$-module,
and hence a simple $\CH_{\rm dec}$-module,
since $\CH_{\rm col}=\CH_{\rm dec}$.

Since $\fh^{\rm dec}$ is abelian and
$V$ is finite dimensional, the sum of
the ordinary simultaneous eigenspaces
of $\fh^{\rm dec}$ in $V$ is nonzero.
This sum is $H$-stable, since the grading
character action permutes the ordinary
weight spaces. It is therefore a nonzero
$\CH_{\rm dec}$-submodule of $V$,
and hence equals $V$.
Thus $V$ is semisimple over
$\U(\fh^{\rm dec})$.

By compatibility with induction and
the PBW theorem, we have
\[
M_{\rm col}(V)^{\rm dec}
\cong\U(\fn_-^{\rm dec})\otimes V,
\]
where $\fh^{\rm dec}$ acts diagonally,
with the adjoint action on the first
factor.
Since $\U(\fn_-^{\rm dec})$ is semisimple
under the adjoint action of $\fh^{\rm dec}$,
the tensor product is semisimple over
$\U(\fh^{\rm dec})$.

Semisimplicity over $\U(\fh^{\rm dec})$
implies semisimplicity over
$\CH_{\rm dec}$ by averaging over $H$.
Indeed, let $M$ be a $\CH_{\rm dec}$-module
which is semisimple over
$\U(\fh^{\rm dec})$, and let $N$ be
a $\CH_{\rm dec}$-submodule of $M$.
Choose a $\U(\fh^{\rm dec})$-linear
projection $p:M\to N$.
Then
\[
\ol p=\frac1{|H|}
\sum_{\chi\in H}K_\chi pK_\chi^{-1}
\]
is $\CH_{\rm dec}$-linear.
Since each summand has image in $N$
and restricts to the identity on $N$,
the map $\ol p$ is a projection onto $N$.
Hence
\[
M=N\oplus\ker\ol p.
\]
Thus every $\CH_{\rm dec}$-submodule
is a direct summand.

Local finiteness over $\U(\fb^{\rm dec})$
follows from the ordinary PBW argument
for Verma modules, since $V$ is finite
dimensional and $\fn_+^{\rm dec}V=0$.
As $H$ is finite, this implies local
finiteness over $\CB_{\rm dec}$.

The assertion now follows from
Theorem~\ref{thm:colour-smash-O}.
\end{proof}

\begin{theorem}
\label{thm:general-colour-Verma-quotient}
For every finite dimensional simple graded
$\U(\fh)$-module $V$, the colour Verma
module $M_{\rm col}(V)$ has a unique
maximal proper graded submodule.
Consequently, it has a unique simple
graded quotient, denoted by
$L_{\rm col}(V)$.
\end{theorem}
\begin{proof}
By the colour PBW theorem, we have an
isomorphism of graded vector spaces
\[
M_{\rm col}(V)
\cong \U(\fn_-)\otimes V.
\]
We identify $V$ with the graded
$\U(\fh)$-submodule $1\otimes V$
of $M_{\rm col}(V)$. In particular,
$V$ generates $M_{\rm col}(V)$
as a $\U(\fg)$-module.

Let $N$ be a proper graded
$\U(\fg)$-submodule of $M_{\rm col}(V)$.
Then $N\cap V$ is a graded
$\U(\fh)$-submodule of $V$.
Since $V$ is graded simple,
$N\cap V$ is either $0$ or equal to $V$. The latter would imply
$N=M_{\rm col}(V)$, a contradiction.
Hence
\[
N\cap V=0.
\]

We next show that the sum of all
proper graded submodules is proper.

Let $\Phi^+$ be the positive root
system of $\fg^{\rm dec}$ associated
with the BGG-compatible triangular
decomposition. Choose an element
$d_0\in\fh^{\rm dec}$ in the real
span of the fundamental coweights
such that
\[
\alpha(d_0)>0, \quad \forall \alpha\in\Phi^+.
\]
Define the $H$-invariant element
\[
d=\frac1{|H|}\sum_{h\in H}h(d_0).
\]
Since $H$ preserves $\Phi^+$, for
every $\alpha\in\Phi^+$ we have
\[
\alpha(d)
=
\frac1{|H|}
\sum_{h\in H}
(h^{-1}\alpha)(d_0)>0.
\]
Thus $d$ is an $H$-fixed regular
dominant element of $\fh^{\rm dec}$.
Under the colour correspondence,
$d$ belongs to the degree-zero
component $\fh_0$ of $\fh$.

Since $[\fh,\fh]=0$, the element $d\in\fh_0$
is central in $\U(\fh)$ in the usual sense.
By the scalar-action argument in
Theorem~\ref{thm:general-simple-graded-Cartan},
$d$ acts on $V$ by a scalar, say $c$.

Since $d$ belongs to the degree-zero
component of $\fh$, its colour and
decoloured realisations coincide.
By Lemma~\ref{lem:colour-Verma-in-O}
and its proof, $d$ acts semisimply on
$M_{\rm col}(V)$.

By the PBW decomposition on the
decoloured side, its eigenvalues are
of the form
\[
c-\beta(d),
\qquad
\beta\in\Z_{\geq0}\Phi^+.
\]
Since $d$ is regular dominant,
$\beta(d)>0$ whenever $\beta\ne0$.
Consequently, the eigenspace
corresponding to $c$ is precisely $V$.

Every graded $\U(\fg)$-submodule
is stable under $d$, and hence
decomposes into its $d$-eigenspaces.
Since every proper graded submodule
intersects $V$ trivially, its
$d$-eigenspace of eigenvalue $c$
is zero.

The same is therefore true of the
sum of all proper graded submodules.
In particular, this sum cannot
contain $V$ and is thus proper.

Let $N_{\max}$ denote the sum of
all proper graded submodules of
$M_{\rm col}(V)$. By construction,
$N_{\max}$ contains every proper
graded submodule and is itself
proper. Hence it is the unique
maximal proper graded submodule.
The quotient
\[
L_{\rm col}(V)
=
M_{\rm col}(V)/N_{\max}
\]
is therefore graded simple and is
the unique simple graded quotient
of $M_{\rm col}(V)$.
\end{proof}

\begin{theorem}
\label{thm:general-colour-simple-classification}
Let $\fg$ be a BGG-admissible Lie colour algebra.
Then every simple object of
$\mathcal O^{\rm col}(\fg)$ is isomorphic
to $L_{\rm col}(V)$ for some
finite dimensional simple graded
$\U(\fh)$-module $V$.
Moreover, the correspondence
\[
V\longmapsto L_{\rm col}(V)
\]
induces a bijection between the
isomorphism classes of finite dimensional
simple graded $\U(\fh)$-modules and
the simple objects of
$\mathcal O^{\rm col}(\fg)$.
Consequently, the simple objects of
$\mathcal O^{\rm col}(\fg)$ are parametrised by 
$\SP_\Gamma(R)$ (see \eqref{eq:PR-Gamma}).
\end{theorem}
\begin{proof}
Let $L$ be a simple object of
$\mathcal O^{\rm col}(\fg)$.
Choose a nonzero homogeneous vector
$v\in L$.
By local finiteness over $\U(\fb)$,
the graded $\U(\fb)$-submodule
\[
E=\U(\fb)v
\]
is finite dimensional.
Choose a simple graded $\U(\fb)$-submodule
$V$ of $E$.
By Theorem~\ref{thm:general-simple-graded-Borel},
$V$ is a finite dimensional simple
graded $\U(\fh)$-module and
$\fn_+V=0$.

The inclusion $V\hookrightarrow L$
therefore extends, by the universal
property of induction, to a nonzero
graded homomorphism
\[
M_{\rm col}(V)\longrightarrow L.
\]
Since $L$ is graded simple, this map
is surjective.
By Theorem~
\ref{thm:general-colour-Verma-quotient},
we obtain
\[
L\cong L_{\rm col}(V).
\]

Conversely, $L_{\rm col}(V)$ belongs
to $\mathcal O^{\rm col}(\fg)$,
since it is a quotient of
$M_{\rm col}(V)$ and the three defining
conditions are preserved under
graded quotients.
It is a simple object by graded
simplicity.

To prove uniqueness, recall that
the proof of
Theorem~\ref{thm:general-colour-Verma-quotient}
constructs a degree-zero element
$d\in\fh$ whose eigenspace of
eigenvalue $c$ on $M_{\rm col}(V)$
is precisely $V$, while all other
eigenvalues have the form
\[
c-\beta(d),
\qquad 0\ne\beta\in Q_+,
\]
with $\beta(d)>0$.
The same properties hold in the
simple quotient $L_{\rm col}(V)$.

We claim that
\[
L_{\rm col}(V)^{\fn_+}=V.
\]
Indeed, the invariant subspace
$L_{\rm col}(V)^{\fn_+}$ is graded
and stable under $\fh$, hence under $d$.

If it were strictly larger than $V$,
we could choose a nonzero homogeneous
$d$-eigenvector $w$ in this subspace
with eigenvalue
\[
a=c-\beta(d),
\qquad \beta\ne0,\quad\beta(d)>0.
\]
Since $\fn_+w=0$, the triangular
PBW decomposition gives
\[
\U(\fg)w=\U(\fn_-)\U(\fh)w.
\]
The action of $\fh$ preserves the
$d$-eigenvalue, while the action of
$\fn_-$ produces only components
with strictly lower $d$-eigenvalues.
Consequently, every $d$-eigenvalue
occurring in $\U(\fg)w$ differs from
$c$ by a strictly negative real number.
Thus $\U(\fg)w$ is a nonzero proper
graded submodule of $L_{\rm col}(V)$,
contradicting its graded simplicity.
This proves the claim.

It follows that any graded isomorphism
\[
L_{\rm col}(V)\cong L_{\rm col}(V')
\]
restricts to a graded $\U(\fh)$-module
isomorphism, which in particular implies
$
V\cong V'.
$
Hence the correspondence
$V\mapsto L_{\rm col}(V)$ is bijective.

Finally, the parametrisation by
maximal ideals and degree shifts
follows from
Theorem~\ref{thm:general-simple-graded-Cartan}.
\end{proof}

\begin{remark}
The preceding results give an intrinsic
classification of the simple objects of
the colour category $\mathcal O$ in terms
of maximal ideals of $\U(\fh)_0$ and
degree shifts.
In Section \ref{sec:compare-parametrisations},
we shall relate this parametrisation to
the orbit--stabiliser classification of
simple objects in the ordinary BGG
category equipped with the grading
character group action.
\end{remark}

\section{The equivariant BGG category}
The general theory of group actions on categories
and equivariantisation is well established;
see, for example, \cite[\S2.7, \S4.15]{EGNO}.
In this section,  we specialise this theory
to the ordinary BGG category
$\mathcal O(\fg^{\rm dec})$ under the action
of the grading character group $\wh\Gamma$.
We will establish the highest weight structure of the resulting
equivariant category $\mathcal O(\fg^{\rm dec})^{\wh\Gamma}$, 
including explicit descriptions of  standard and costandard objects,
simple modules, projective covers and BGG reciprocity.

Our purpose is to identify this equivariant category with the intrinsic colour
category $\mathcal O$ for $\fg$, and to transport the results obtained 
to the latter category.

\subsection{Equivariantisation and smash product categories}
Put $\mathfrak s=\fg^{\rm dec}$ and $H=\wh\Gamma$, and denote by $\mathcal O_0=\mathcal O(\mathfrak s)$ the ordinary BGG category. The conjugation action of $K_\chi$ on $\mathfrak s$ defines automorphisms
\[
\theta_\chi(x)=K_\chi xK_\chi^{-1},\qquad \chi\in H.
\]
They preserve $\fh^{\rm dec}$ and $\fb^{\rm dec}$. 

\subsubsection{Equivariant objects and morphisms}
Define an exact autoequivalence $T_\chi$ of $\mathcal O_0$ by keeping the underlying vector space and morphisms and putting
\[
x\cdot_{T_\chi M}m=\theta_\chi^{-1}(x)\cdot_M m.
\]
The equality $T_\chi T_\psi=T_{\chi\psi}$ holds with this convention.

An $H$-equivariant object is a module $M\in\mathcal O_0$ together with isomorphisms $u_\chi:T_\chi M\to M$ satisfying $u_1=\operatorname{id}$ and
\[
u_{\chi\psi}=u_\chi\circ T_\chi(u_\psi).
\]
Equivalently, these are linear operators on $M$ satisfying
\beq
&u_\chi u_\psi=u_{\chi\psi}, \nonumber\\
&u_\chi(xm)=\theta_\chi(x)u_\chi(m).\label{eq:comp}
\eeq
A morphism between equivariant objects
$(M,u)$ and $(N,v)$ is a morphism
$f:M\to N$ in $\mathcal O_0$ satisfying
\[
f\circ u_\chi
=v_\chi\circ T_\chi(f),
\qquad \chi\in H.
\]
We denote this category by $\mathcal O_0^H$.

\begin{remark}
In plain terms, an $H$-equivariant object is 
a module $M\in\mathcal O_0$ equipped with a linear representation 
$u$ of $H$ satisfying the compatibility condition \eqref{eq:comp}, 
and a morphism between equivariant objects
$(M,u)$ and $(N,v)$ is a morphism
$f:M\to N$ in $\mathcal O_0$ satisfying
$
fu_\chi=v_\chi f
$
on the underlying vector spaces.
\end{remark}

\begin{theorem}[Smash product and equivariant categories]\label{thm:smash-equivariant-O}
There is a canonical equivalence
\[
\mathcal O_{\rm dec}(\mathcal A)\simeq\mathcal O(\fg^{\rm dec})^{\wh\Gamma}.
\]
Consequently,
\begin{equation}\label{eq:colour-equivariant-O}
\mathcal O^{\rm col}(\fg)
\simeq\mathcal O(\mathcal A)
\simeq\mathcal O(\fg^{\rm dec})^{\wh\Gamma}.
\end{equation}
\end{theorem}
\begin{proof}
An $\mathcal A=\U(\mathfrak s)\rtimes\C[H]$-module is precisely a $\U(\mathfrak s)$-module with operators $K_\chi$ satisfying
\[
K_\chi K_\psi=K_{\chi\psi},\qquad
K_\chi(xm)=\theta_\chi(x)K_\chi m.
\]
Thus $u_\chi=K_\chi$ identifies smash product modules with equivariant $\U(\mathfrak s)$-modules, and likewise identifies their morphisms.

It remains to compare the category $\mathcal O$ conditions. 

Finite generation over $\mathcal A$ is equivalent to 
finite generation over $\U(\mathfrak s)$ because $H$ is finite. 

Local finiteness over $\CB_{\rm dec}$
is equivalent to local finiteness over
$\U(\fb^{\rm dec})$, by the same
finite-orbit argument as in the proof of
Theorem~\ref{thm:colour-smash-O}.

Finally, under the local finiteness
condition, every simple $\CH_{\rm dec}$-summand
is finite dimensional.
By the arguments in the proof of
Lemma~\ref{lem:colour-Verma-in-O},
such a summand is semisimple over
$\U(\fh^{\rm dec})$, and conversely,
semisimplicity over $\U(\fh^{\rm dec})$
implies semisimplicity over
$\CH_{\rm dec}$ by averaging projections
over $H$.
Thus the two Cartan semisimplicity
conditions are equivalent.

The final assertion follows from Theorem~\ref{thm:colour-smash-O}.
\end{proof}

\begin{remark}
The theorem identifies categories, not just their simple objects. 
In particular, graded submodules, extensions and finite-length 
properties can be studied in the equivariant BGG category. 
No assertion about the highest weight structure of $\mathcal O_0^H$ 
is needed for this equivalence; that question will be 
considered separately using established results on equivariant highest weight categories.
\end{remark}

\subsubsection{Remarks on the categorical and algebraic viewpoints}
Although we have defined the equivariant
BGG category abstractly in terms of the
action of $H$ on $\mathcal O_0$, the
preceding theorem provides a concrete
algebraic realisation of this category.

Indeed, one could equivalently define
the equivariant BGG category to be the
full subcategory of $\CA$-modules
consisting of modules $M$ such that
\[
\operatorname{Res}_{\U(\fg^{\rm dec})}M
\in\mathcal O_0,
\]
where $\CA$ is regarded as $\U(\fg^{\rm dec})\rtimes\C[H]$.
With this alternative definition, the
equivariant BGG category and the smash
product category $\mathcal O(\CA)$
are literally the same full subcategory
of $\CA$-modules.

In this algebraic realisation, equivariant
structures are encoded by the grading
character operators $K_\chi$ in $\CA$,
and equivariant morphisms are precisely
$\CA$-module homomorphisms.
Equivariant subobjects and quotients
are realised as submodules and quotients
over $\CA$.
Moreover, equivariant induction and
restriction for subgroups of $H$ admit
their usual algebraic descriptions in
terms of the corresponding smash product
algebras.

We adopt the abstract categorical
formulation because of its greater
flexibility and its applicability beyond
the present BGG-admissible setting.
The algebraic and categorical viewpoints
are complementary, and we shall use
both in the development of the highest
weight theory below.

\subsection{Equivariant highest weight category}\label{subsec:equivariant-highest-weight}

Retain the assumptions and notation of the preceding
subsections. In particular, write
$
\mathcal O_0=\mathcal O(\mathfrak s)
$
for the ordinary BGG category, and
$\mathcal O_0^H$ for its equivariant category.

We establish the highest weight structure of
$\mathcal O_0^H$ using the standard highest weight
theory of BGG category $\mathcal O$ and results
on quasi hereditary skew group algebras \cite{Ra}.

\subsubsection{Orders on weights and their orbits}

Let $\Lambda$ denote the set of highest weights
of simple objects in $\mathcal O_0$.
We equip $\Lambda$ with the usual BGG
highest weight order $\leq$ \cite[\S20.2]{H}.
Since $H$ preserves the Cartan and Borel
subalgebras, it acts on $\Lambda$ by
order automorphisms.
For $\lambda\in\Lambda$, write
\[
H\lambda=\{h\lambda\mid h\in H\},
\qquad
H_\lambda=\{h\in H\mid h\lambda=\lambda\}.
\]
Here the action on highest weights is
given by
\[
(h\lambda)(x)=\lambda(\theta_h^{-1}(x)),
\qquad x\in\fh^{\rm dec}.
\]
We say that $\lambda\in\Lambda$ is $H$-invariant if $H_\lambda= H$, and non-$H$-invariant otherwise. 

Since $H$ is abelian, its action on $H\lambda$
descends to a free and transitive action of 
$H/H_\lambda$. We henceforth identify
\beq\label{eq:H-lambda}
H/H_\lambda\cong H\lambda,\qquad
hH_\lambda\longmapsto h\lambda.
\eeq
In expressions indexed by $h\in H/H_\lambda$,
a choice of coset representatives is understood
whenever necessary.

Define a relation on the set $\Lambda/H$
of $H$-orbits by
\begin{equation}
H\mu\preceq H\lambda
\quad\Longleftrightarrow\quad
h\mu\leq\lambda
\quad\text{for some }h\in H.
\label{eq:equivariant-orbit-order}
\end{equation}
Since $H$ acts by order automorphisms,
this relation is independent of the
chosen representatives of the orbits.

\begin{lemma}
\label{lem:equivariant-orbit-order}
The relation $\preceq$ is a partial order
on $\Lambda/H$.
\end{lemma}

\begin{proof}
Reflexivity is immediate.

Suppose
\[
H\lambda\preceq H\mu,
\qquad
H\mu\preceq H\nu.
\]
Then there exist $h,k\in H$ such that
$
h\lambda\leq\mu$ and $
k\mu\leq\nu.
$
Applying $k$ to the first inequality gives
$
kh\lambda\leq k\mu\leq\nu.
$
Hence 
\[
H\lambda\preceq H\nu,
\]
proving
transitivity.

For antisymmetry, suppose
\[
H\lambda\preceq H\mu,
\qquad
H\mu\preceq H\lambda.
\]
Then, for suitable $h,k\in H$, we have 
$
h\lambda\leq\mu$ and $
k\mu\leq\lambda.
$
Consequently,
\[
kh\lambda\leq k\mu\leq\lambda.
\]
Since $H$ is finite, some positive power
of $kh$ is the identity. Iterating the
inequality
$
kh\lambda\leq\lambda
$
therefore forces equality. It follows
that $\mu=h\lambda$, so
$H\lambda=H\mu$.
\end{proof}

Denote by ${\rm Irr}(H_\lambda)$ the set of isomorphism classes of simple $H_\lambda$-modules. Since $H$ is abelian, we have $H_{h\lambda}=H_\lambda$ for every $h\in H$. Moreover, the canonical stabiliser actions on the ordinary highest weight modules are compatible with transport under $H$. Thus the orbit--stabiliser pairs are identified by
\[
(\lambda,\rho)\sim(h\lambda,\rho),
\qquad h\in H.
\]
We write the resulting equivalence classes as
\beq\label{eq:equiv-parameters}
(H\lambda,\rho),
\qquad
\rho\in{\rm Irr}(H_\lambda),
\eeq
We shall show below that these pairs
parametrise the simple objects of $\mathcal O_0^H$.

We caution that the innerness of automorphisms of
a matrix algebra does not guarantee that a group
action lifts to a linear representation on its
simple module, as assumed in the proof of
\cite[Lemma 2.15]{Ra}.
In our setting, this projective representation
obstruction is absent because of the canonical
normalisation of the stabiliser action on the
highest weight line, as we now explain.

Let $v_\lambda$ be the canonical highest weight vector 
of the ordinary Verma module $M(\lambda)$. For $h\in H_\lambda$, 
the automorphism $\theta_h$ induces an operator $u_h$ on $M(\lambda)$ determined by
\[
u_h(xv_\lambda)=\theta_h(x)v_\lambda,
\qquad x\in\U(\mathfrak s).
\]
Since $\theta_h$ preserves the Borel subalgebra and fixes $\lambda$, this operator is well defined. Moreover,
\[
u_h(v_\lambda)=v_\lambda,
\qquad
u_hu_k=u_{hk}.
\]
The operators preserve the unique maximal proper submodule of $M(\lambda)$ and hence descend to its simple quotient $L(\lambda)$. Thus $L(\lambda)$ carries a canonical $H_\lambda$-equivariant structure, and no projective multiplier occurs in the orbit--stabiliser parametrisation.

We extend the orbit order to the pairs \eqref{eq:equiv-parameters} by
\begin{equation}
\begin{aligned}
&(H\mu,\eta)\preceq(H\lambda,\rho)\\
&\quad\Longleftrightarrow\quad
H\mu\prec H\lambda
\quad\text{or}\quad
(H\mu,\eta)=(H\lambda,\rho).
\end{aligned}
\label{eq:equivariant-weight-order}
\end{equation}
Thus distinct stabiliser representations
over the same orbit are incomparable.


To apply the theory of quasi hereditary
skew group algebras  \cite{Ra}, we introduce an
auxiliary order on $\Lambda$:
\begin{equation}
\lambda\leq_H\mu
\quad\Longleftrightarrow\quad
\lambda=\mu
\quad\text{or}\quad
H\lambda\prec H\mu.
\label{eq:auxiliary-equivariant-order}
\end{equation}

\begin{lemma}
\label{lem:auxiliary-equivariant-order}
The relation $\leq_H$ is a partial order on $\Lambda$.
It has the following properties:
\begin{enumerate}
\item If $\lambda<\mu$ in the ordinary
BGG highest weight order, then
$\lambda<_H\mu$.

\item If $\lambda<_H\mu$, then
\[
h\lambda<_H k\mu
\qquad\text{for all }h,k\in H.
\]
In other words, the partial order $\leq_H$ is
\emph{strongly $H$-compatible}.

\item The ordinary Verma modules remain
standard objects in $\mathcal O_0$ for the auxiliary
highest weight order.

\item The partial order $\leq_H$ is the smallest strongly $H$-compatible  extension of  $\leq$. 
\end{enumerate}
\end{lemma}

\begin{proof}
By Lemma~\ref{lem:equivariant-orbit-order},
the relation $\preceq$ is a partial
order on $\Lambda/H$. It follows
immediately from the definition that
$\leq_H$ is a partial order on
$\Lambda$.

Since $H$ acts on $\Lambda$ by
order automorphisms, distinct weights
in the same finite $H$-orbit cannot
be strictly comparable under $\leq$.
Thus, if $\lambda<\mu$, then
$H\lambda\prec H\mu$, and hence
$\lambda<_H\mu$. This proves (1).

To prove (2), suppose that
$\lambda<_H\mu$. Then
$
H\lambda\prec H\mu.
$
For arbitrary $h,k\in H$, we have
\[
H(h\lambda)=H\lambda
\prec H\mu=H(k\mu).
\]
Consequently,
$
h\lambda<_H k\mu,
$
which proves strong $H$-compatibility.

For the third assertion, recall that
the ordinary Verma modules $M(\lambda)$
are the standard objects of $\mathcal O_0$
for the BGG highest weight  order $\leq$.
In each block of $\mathcal O_0$, the projective
cover $P(\lambda)$ admits an exact sequence
\[
0\longrightarrow K(\lambda)
\longrightarrow P(\lambda)
\longrightarrow M(\lambda)
\longrightarrow0,
\]
where $K(\lambda)$ has a finite
filtration by Verma modules $M(\mu)$
with $\lambda<\mu$.
Since $\leq_H$ extends $\leq$,
all these filtration factors satisfy
$\lambda<_H\mu$. Moreover, every
composition factor $L(\nu)$ of
$M(\lambda)$ satisfies
$\nu\leq\lambda$, and hence
$\nu\leq_H\lambda$.

Thus the same Verma modules and
projective presentations satisfy
the standard highest weight  axioms
for the auxiliary order $\leq_H$.
By the characterisation of standard
objects through these projective
presentations, the standard objects
for $\leq_H$ remain precisely the
ordinary Verma modules $M(\lambda)$.

Finally, let \(\leq'\) be any strongly \(H\)-compatible 
partial order extending \(\leq\). 
If \(\lambda<_H\mu\), then \(\lambda<h\mu\) 
for some \(h\in H\), hence \(\lambda<'h\mu\). 
Strong compatibility gives \(\lambda<'\mu\), 
proving that \(\leq_H\) is the smallest such extension.
\end{proof}

\begin{remark}
The partial order $\leq_H$ is introduced only
to apply the existing theory of
quasi hereditary skew group algebras.
The natural highest weight order on
the equivariant category is
\eqref{eq:equivariant-weight-order}.
\end{remark}

\subsubsection{Equivariant Verma modules and simple objects}

We first construct the equivariant Verma
modules and their simple heads, and then
establish the classification of simple
objects of $\mathcal O_0^H$.

Let $\lambda\in\Lambda$.
Since $H_\lambda$ preserves the Borel
subalgebra and fixes $\lambda$, the
one dimensional highest weight
$\U(\fb^{\rm dec})$-module $\C_\lambda$
has a canonical $H_\lambda$-equivariant
structure, with the highest weight
vector fixed.

For any $\rho\in\operatorname{Irr}(H_\lambda)$,
consider the module
$
\C_\lambda\otimes\rho
$
for
$\U(\fb^{\rm dec})\rtimes\C[H_\lambda]$,
where $\fn_+^{\rm dec}$ acts trivially
and $H_\lambda$ acts diagonally.
Define
\begin{equation}
\begin{aligned}
\Delta^H(\lambda,\rho)
:={}&
\bigl(\U(\mathfrak s)\rtimes\C[H]\bigr)
\otimes_{
\U(\fb^{\rm dec})\rtimes\C[H_\lambda]}
(\C_\lambda\otimes\rho).
\end{aligned}
\label{eq:equivariant-Verma}
\end{equation}
These modules will be called
\emph{equivariant Verma modules}.

We begin with an elementary property
of simple equivariant objects.

\begin{lemma}
\label{lem:equivariant-simple-restriction}
The restriction of a simple object of
$\mathcal O_0^H$ to $\mathcal O_0$
is semisimple.
\end{lemma}

\begin{proof}
Let $S$ be a simple object of
$\mathcal O_0^H$.
Since $\operatorname{Res}S$ has finite
length, its ordinary socle is nonzero.
Moreover, the equivariant structure
permutes the ordinary simple submodules
of $\operatorname{Res}S$, and hence
preserves its socle.
The latter is therefore a nonzero
equivariant subobject of $S$.
By equivariant simplicity,
$
\operatorname{soc}(\operatorname{Res}S)
=\operatorname{Res}S.
$
Thus $\operatorname{Res}S$ is semisimple.
\end{proof}

\begin{lemma}[Equivariant Verma modules
and their simple heads]
\label{lem:equivariant-Verma-restriction}
For $\lambda\in\Lambda$ and
$\rho\in\operatorname{Irr}(H_\lambda)$,
we have
\[
\Delta^H(\lambda,\rho)
\cong
\operatorname{Ind}_{H_\lambda}^{H}
\bigl(M(\lambda)\otimes\rho\bigr).
\]
Its ordinary restriction is
\beq\label{eq:formula-Verma}
\begin{aligned}
\operatorname{Res}\Delta^H(\lambda,\rho)
&\cong
\bigoplus_{g\in H/H_\lambda}
T_g\bigl(M(\lambda)\otimes\rho\bigr)
&\cong
\bigoplus_{g\in H/H_\lambda}
M(g\lambda)\otimes\rho, 
\end{aligned}
\eeq
and hence  $\Delta^H(\lambda,\rho)$
belongs to $\mathcal O_0^H$.
The module
\[
L^H(\lambda,\rho)
:=
\operatorname{Ind}_{H_\lambda}^{H}
\bigl(L(\lambda)\otimes\rho\bigr)
\]
is simple in $\mathcal O_0^H$,
and its ordinary restriction is
\beq\label{eq:formula-simples}
\begin{aligned}
\operatorname{Res}L^H(\lambda,\rho)
&\cong
\bigoplus_{g\in H/H_\lambda}
T_g\bigl(L(\lambda)\otimes\rho\bigr)
&\cong
\bigoplus_{g\in H/H_\lambda}
L(g\lambda)\otimes\rho.
\end{aligned}
\eeq
Moreover, $L^H(\lambda,\rho)$ is the
unique simple head of
$\Delta^H(\lambda,\rho)$.
\end{lemma}

\begin{proof}
The canonical $H_\lambda$-equivariant
structure on $\C_\lambda$ induces
an equivariant structure on the
ordinary Verma module $M(\lambda)$.
Since the unique maximal proper
submodule of $M(\lambda)$ is preserved
by this structure, the simple quotient
$L(\lambda)$ inherits a canonical
$H_\lambda$-equivariant structure.

By transitivity of induction,
\[
\Delta^H(\lambda,\rho)
\cong
\operatorname{Ind}_{H_\lambda}^{H}
\bigl(M(\lambda)\otimes\rho\bigr).
\]
The decomposition of the smash product
algebra over $H/H_\lambda$, together
with the identification
\eqref{eq:H-lambda}, gives the restriction
formulae \eqref{eq:formula-Verma}
and \eqref{eq:formula-simples}.
Here $\rho$ is regarded as a multiplicity
space after forgetting the equivariant
structure.
In particular, both modules belong
to $\mathcal O_0^H$.

The object $L(\lambda)\otimes\rho$
is simple in $\mathcal O_0^{H_\lambda}$.
Indeed, its underlying ordinary module
is a direct sum of copies of $L(\lambda)$,
and since
$\operatorname{End}_{\mathcal O_0}
(L(\lambda))=\C$,
its ordinary submodules correspond
to subspaces of $\rho$.
The equivariant subobjects correspond
precisely to $H_\lambda$-subrepresentations
of $\rho$, which is irreducible.

The summands in \eqref{eq:formula-simples}
belonging to distinct cosets have
pairwise nonisomorphic simple constituents.
Hence every equivariant subobject of
$L^H(\lambda,\rho)$ decomposes according
to these ordinary isotypic components.
Its component over the identity coset
is an $H_\lambda$-equivariant subobject
of $L(\lambda)\otimes\rho$, and is
therefore either zero or the whole
summand.
Since $H$ permutes the isotypic
components transitively, the equivariant
subobject is either zero or
$L^H(\lambda,\rho)$.
Thus $L^H(\lambda,\rho)$ is simple.

The canonical epimorphism
$M(\lambda)\twoheadrightarrow L(\lambda)$
induces an equivariant epimorphism
\[
\Delta^H(\lambda,\rho)
\twoheadrightarrow L^H(\lambda,\rho).
\]
By the restriction formulae, its kernel
is the radical of the underlying
ordinary module.
By Lemma~\ref{lem:equivariant-simple-restriction},
every simple equivariant quotient is
semisimple upon restriction to
$\mathcal O_0$.
Hence every maximal proper equivariant
submodule contains this radical.
Since the quotient by the radical
is equivariantly simple, the radical
is the unique maximal proper equivariant
submodule of $\Delta^H(\lambda,\rho)$.
This proves the assertion concerning
its simple head.
\end{proof}

We next show that the simple objects
constructed above exhaust the simple
objects of the equivariant category.

\begin{lemma}[Classification of equivariant
simple objects]
\label{lem:equivariant-Verma-heads}
The simple objects of $\mathcal O_0^H$
are precisely the modules
$L^H(\lambda,\rho)$ constructed in
Lemma~\ref{lem:equivariant-Verma-restriction},
up to isomorphism.
Their isomorphism classes are parametrised
by the pairs \eqref{eq:equiv-parameters},
subject to the identifications under
the $H$-action.
\end{lemma}

\begin{proof}
Let $S$ be a simple object of
$\mathcal O_0^H$.
By Lemma~\ref{lem:equivariant-simple-restriction},
$\operatorname{Res}S$ is semisimple.
The sum of the ordinary isotypic
components belonging to any $H$-orbit
is an equivariant subobject.
Thus equivariant simplicity implies
that the ordinary simple constituents
of $\operatorname{Res}S$ belong to a
single $H$-orbit.

Choose one constituent $L(\lambda)$.
Using the canonical $H_\lambda$-equivariant
structure on $L(\lambda)$, its multiplicity
space
\[
E_\lambda=
\operatorname{Hom}_{\mathcal O_0}
(L(\lambda),\operatorname{Res}S)
\]
inherits an $H_\lambda$-representation.
Explicitly, for $h\in H_\lambda$
and $f\in E_\lambda$, the action is
given by
\[
h\cdot f
=
u_h^S\circ T_h(f)\circ
(u_h^{L(\lambda)})^{-1},
\]
where $u_h^S$ and $u_h^{L(\lambda)}$
are the respective equivariant
structure maps.

The evaluation map
\[
L(\lambda)\otimes E_\lambda
\longrightarrow\operatorname{Res}S,
\qquad
v\otimes f\longmapsto f(v),
\]
identifies its domain with the
$L(\lambda)$-isotypic component of
$\operatorname{Res}S$, compatibly
with the $H_\lambda$-action.

The representation $E_\lambda$ is
irreducible.
Indeed, any nonzero proper
$H_\lambda$-subrepresentation of
$E_\lambda$ would give a nonzero
proper submodule of the
$L(\lambda)$-isotypic component,
whose $H$-translates would form
a nonzero proper equivariant
subobject of $S$.

Writing $\rho$ for the representation
$E_\lambda$, equivariant induction
of the evaluation map, followed by
the adjunction morphism, gives
an equivariant morphism
\[
L^H(\lambda,\rho)
\longrightarrow S.
\]
Its restriction to the summand over
the identity coset is the evaluation
map, so it is nonzero.
Since both objects are simple,
it is an isomorphism.

The orbit $H\lambda$ and the
isomorphism class of the stabiliser
representation $\rho$, relative to
the chosen representative $\lambda$,
are recovered from $S$.
Changing the representative transports
the stabiliser representation by the
$H$-action.
This establishes the asserted
parametrisation.
\end{proof}

\subsubsection{Highest weight structure}

Having classified the simple objects
of $\mathcal O_0^H$ and constructed
the corresponding equivariant Verma
modules, we now establish the highest
weight structure of the equivariant
category.
Although the result follows from the
theory of quasi hereditary skew group
algebras \cite{Ra}, we explain the
construction of the projective covers
and their standard filtrations in
some detail.

We first recall the relevant facts
about ordinary BGG category $\mathcal O_0$.
For each highest weight $\lambda$, let
$P(\lambda)$ denote the projective cover
of the simple module $L(\lambda)$.

The projective $P(\lambda)$ admits
a finite Verma filtration, and there
is a short exact sequence
\[
0\longrightarrow K(\lambda)
\longrightarrow P(\lambda)
\longrightarrow M(\lambda)
\longrightarrow0,
\]
where $K(\lambda)$ has a filtration
by Verma modules $M(\mu)$ with
$\mu>\lambda$ in the highest weight
order.
Moreover,
\[
\operatorname{End}_{\mathcal O_0}
(M(\lambda))=\C.
\]

The group $H$ acts on $\mathcal O_0$,
transporting Verma modules and
projective covers according to
their labels:
\[
T_hM(\lambda)\cong M(h\lambda),
\qquad
T_hP(\lambda)\cong P(h\lambda).
\]

\begin{lemma}
\label{lem:equivariant-induction-projectives}
Let $\mathcal C$ be an $H$-stable finite
union of ordinary BGG blocks.
The forgetful functor
\[
\operatorname{Res}:\mathcal C^H
\longrightarrow\mathcal C
\]
has an exact left adjoint
$\operatorname{Ind}$, given on objects by
\[
\operatorname{Ind}(M)
=
\bigoplus_{h\in H}T_hM,
\]
with the natural equivariant structure.
Consequently, $\operatorname{Ind}$
sends projective objects to projective
objects, and $\mathcal C^H$ has enough
projectives.
\end{lemma}

\begin{proof}
By the algebraic realisation of
equivariantisation, the forgetful functor
$\operatorname{Res}$ is restriction
from the smash product algebra
$
\CA=\U(\fs)\rtimes\C[H]
$
to $\U(\fs)$, and equivariant induction
is given by extension of scalars,
\[
\operatorname{Ind}(M)
=\CA\otimes_{\U(\fs)}M.
\]
Since $\CA$ is free as a right
$\U(\fs)$-module, with decomposition
$
\CA=\bigoplus_{h\in H}K_h\U(\fs),
$
the functor $\operatorname{Ind}$ is exact.
Moreover, the smash product relations
give
\[
\operatorname{Res}\operatorname{Ind}(M)
\cong\bigoplus_{h\in H}T_hM,
\]
with the natural equivariant structure
given by reindexing the summands.
Since $\mathcal C$ is $H$-stable,
$\operatorname{Ind}(M)$ belongs to
$\mathcal C^H$ for every $M\in\mathcal C$.

The usual induction--restriction
adjunction for associative algebras
therefore gives
\[
\operatorname{Hom}_{\mathcal C^H}
(\operatorname{Ind}M,N)
\cong
\operatorname{Hom}_{\mathcal C}
(M,\operatorname{Res}N).
\]
Since $\operatorname{Res}$ is exact,
its left adjoint $\operatorname{Ind}$
sends projective objects to projective
objects.

For any $N\in\mathcal C^H$, choose
an ordinary projective object $P$
and an epimorphism
\[
P\twoheadrightarrow\operatorname{Res}N.
\]
By adjunction, this gives an equivariant
morphism
\[
\operatorname{Ind}P\longrightarrow N,
\]
which is an epimorphism since its
restriction to the identity summand
is the original epimorphism.
Thus $\mathcal C^H$ has enough
projectives.
\end{proof}

We next establish the standard
filtrations of projective objects
by passing to a finite dimensional
skew group algebra.

\begin{lemma}
\label{lem:equivariant-standard-filtrations}
Let $\mathcal C$ be an $H$-stable finite
union of ordinary BGG blocks.

Every indecomposable projective object
of $\mathcal C^H$ admits a finite
filtration whose factors are equivariant
Verma modules.
Furthermore, the projective cover
$P^H(\lambda,\rho)$ of $L^H(\lambda,\rho)$
has a quotient
\[
P^H(\lambda,\rho)
\twoheadrightarrow
\Delta^H(\lambda,\rho)
\]
whose kernel admits a filtration by
equivariant Verma modules
$\Delta^H(\mu,\eta)$ with
\[
(H\lambda,\rho)\prec(H\mu,\eta).
\]
\end{lemma}

\begin{proof}
Choose a projective generator $P$ of
$\mathcal C$, and put
\[
Q=\bigoplus_{h\in H}T_hP.
\]
Then $Q$ is again a projective generator
of $\mathcal C$.
The strict action of the functors $T_h$
endows $Q$ with a genuine $H$-equivariant
structure, given by reindexing the
summands.

Put
\[
E=\operatorname{End}_{\mathcal C}(Q)^{\rm op}.
\]
Then $E$ is a finite dimensional algebra,
and the equivariant structure on $Q$
induces an action of $H$ on $E$ by
algebra automorphisms.
Explicitly, the action of $H$ on
$\operatorname{End}_{\mathcal C}(Q)$
is given by
\[
h\cdot a
=
u_h^Q\circ T_h(a)\circ(u_h^Q)^{-1}.
\]
For an equivariant object $M$, the induced
action on $\operatorname{Hom}_{\mathcal C}(Q,M)$
is given by
\[
h\cdot f
=
u_h^M\circ T_h(f)\circ(u_h^Q)^{-1}.
\]
These actions satisfy the smash product
compatibility condition.

The resulting Morita equivalence
$\mathcal C\simeq E\text{-}\mathrm{mod}$
is $H$-equivariant and induces an
equivalence
\[
\mathcal C^H
\simeq
(E\rtimes\C[H])\text{-}\mathrm{mod}.
\]
Moreover, the equivariant Morita
equivalences for subgroups of $H$
are compatible with restriction,
and hence, by adjunction, with
induction.

By Lemma~\ref{lem:auxiliary-equivariant-order},
$E$ is quasi-hereditary with respect
to the auxiliary order $\leq_H$,
and its standard modules correspond
to the ordinary Verma modules
$M(\lambda)$.
Moreover, $\leq_H$ is strongly
$H$-compatible, that is, $H$-equivariant
in the terminology of
\cite[Definition~4.1]{Ra}.

By \cite[Definition~4.2 and
Proposition~4.3]{Ra}, the auxiliary
order $\leq_H$ induces a partial order
on the simple modules of
$E\rtimes\C[H]$ by comparing their
restrictions to $E$.
Since $\leq_H$ is strongly $H$-compatible,
the induced strict order on the
orbit--stabiliser labels is given by
\[
(H\lambda,\rho)\prec(H\mu,\eta)
\quad\Longleftrightarrow\quad
H\lambda\prec H\mu.
\]
Thus the induced partial order is
precisely \eqref{eq:equivariant-weight-order}.
It follows from
\cite[Theorem~4.14(1)]{Ra}
that $E\rtimes\C[H]$ is quasi-hereditary
with respect to this order.

By \cite[Lemma 3.10]{Ra}, the standard
and pseudostandard modules coincide
for both quasi-hereditary algebras
$E$ and $E\rtimes\C[H]$.
It follows from \cite[Proposition 4.6]{Ra}
that
\[
\operatorname{Ind}_{1}^{H}M(\lambda)
\cong
\bigoplus_{S\in\operatorname{Irr}(\mathcal C^H)}
[\operatorname{Ind}_{1}^{H}L(\lambda):S]\,
\Delta_{\mathcal C^H}(S),
\]
where $\Delta_{\mathcal C^H}(S)$ denotes
the standard object associated with $S$.

On the other hand, using the canonical
$H_\lambda$-equivariant structure on
$M(\lambda)$, we have
\[
\begin{aligned}
\operatorname{Ind}_{1}^{H}M(\lambda)
&\cong
\operatorname{Ind}_{H_\lambda}^{H}
\bigl(M(\lambda)\otimes\C[H_\lambda]\bigr)
&\cong
\bigoplus_{\rho\in\operatorname{Irr}(H_\lambda)}
\Delta^H(\lambda,\rho)^{\oplus\dim\rho}.
\end{aligned}
\]
Each $\Delta^H(\lambda,\rho)$ has simple
head $L^H(\lambda,\rho)$ and is therefore
indecomposable.
Comparing the two decompositions by the
Krull--Schmidt theorem and identifying
the simple heads, we conclude that
\[
\Delta_{\mathcal C^H}(L^H(\lambda,\rho))
\cong\Delta^H(\lambda,\rho).
\]
Thus the standard objects of the
highest weight category $\mathcal C^H$
are precisely the equivariant Verma modules.

It now follows from the quasi-hereditary
structure that each indecomposable
projective cover $P^H(\lambda,\rho)$
admits an epimorphism onto
$\Delta^H(\lambda,\rho)$ whose kernel
has a finite filtration by equivariant
Verma modules $\Delta^H(\mu,\eta)$
with
\[
(H\lambda,\rho)\prec(H\mu,\eta).
\]
This proves the lemma.
\end{proof}

Having established the standard
filtrations of projective objects,
we now give an explicit construction
of the equivariant projective covers
in terms of ordinary projective covers
and stabiliser representations.

\begin{lemma}[Equivariant projective covers]
\label{lem:equivariant-projective-induction}
Let $\mathcal C$ be an $H$-stable
finite union of ordinary BGG blocks.
For $\lambda$ in the highest weight
set of $\mathcal C$, put $K=H_\lambda$.

The ordinary projective cover $P(\lambda)$
admits a $K$-equivariant structure
whose induced action on its simple head
$L(\lambda)$ is the canonical one.
With such a structure, for every
$\rho\in\operatorname{Irr}(K)$,
\begin{equation}
\label{eq:equivariant-projective-induction}
P^H(\lambda,\rho)
\cong
\operatorname{Ind}_{K}^{H}
\bigl(P(\lambda)\otimes\rho\bigr).
\end{equation}
Consequently,
\begin{equation}
\label{eq:formula-projectives}
\operatorname{Res}P^H(\lambda,\rho)
\cong
\bigoplus_{g\in H/K}
P(g\lambda)^{\oplus\dim\rho}.
\end{equation}
Moreover, $\operatorname{Ind}$ is also
right adjoint to $\operatorname{Res}$.
Consequently, $\operatorname{Res}$
preserves projective objects.
\end{lemma}

\begin{proof}
Maintain notation in the proof of
Lemma~\ref{lem:equivariant-standard-filtrations}, 
in particular, 
\[
E=\operatorname{End}_{\mathcal C}(Q)^{\rm op}.
\]
Use the equivariant Morita equivalence
constructed in there.
For every subgroup $K\leq H$, the
category $\mathcal C^K$ is equivalent
to the module category of
$E\rtimes\C[K]$, compatibly with
restriction to $\mathcal C$.
Restriction from $E\rtimes\C[K]$ to $E$
is exact and preserves projective objects,
since its right adjoint, coinduction,
is exact by the freeness of
$E\rtimes\C[K]$ as a left $E$-module.
Moreover, by the radical identity
\cite[Lemma~2.11]{Ra},
\[
\operatorname{rad}(E\rtimes\C[K])
=
(\operatorname{rad}E)\rtimes\C[K],
\]
restriction commutes with taking
semisimple heads.

Now put $K=H_\lambda$.
Equip $L(\lambda)$ with its canonical
$K$-equivariant structure, and let
$\widetilde P(\lambda)$ be its
projective cover in $\mathcal C^K$.
By the preceding observations,
the ordinary restriction of
$\widetilde P(\lambda)$ is projective
and has simple head $L(\lambda)$.
Hence
\[
\operatorname{Res}_K\widetilde P(\lambda)
\cong P(\lambda).
\]
This equips $P(\lambda)$ with a genuine
$K$-equivariant structure compatible
with the canonical action on its head.

For $\rho\in\operatorname{Irr}(K)$,
tensoring with $\rho$ preserves
projective objects in $\mathcal C^K$,
since its right adjoint, tensoring
with $\rho^*$, is exact.
Moreover, the radical identity above gives the head
\[
\operatorname{hd}
\bigl(\widetilde P(\lambda)\otimes\rho\bigr)
\cong L(\lambda)\otimes\rho.
\]
Since induction from $K$ to $H$ is
left adjoint to the exact restriction
functor, it preserves projective
objects.
Consequently,
$
\operatorname{Ind}_K^H
\bigl(\widetilde P(\lambda)\otimes\rho\bigr)
$
is projective in $\mathcal C^H$.

The radical identities for the
corresponding skew group algebras
show that induction commutes with
taking semisimple heads.
Therefore
\[
\begin{aligned}
&\operatorname{hd}
\operatorname{Ind}_K^H
\bigl(\widetilde P(\lambda)\otimes\rho\bigr)
\cong
\operatorname{Ind}_K^H
\bigl(L(\lambda)\otimes\rho\bigr)
\cong L^H(\lambda,\rho).
\end{aligned}
\]
By Lemma~\ref{lem:equivariant-Verma-restriction},
the latter is simple.
Thus the induced projective is the
projective cover $P^H(\lambda,\rho)$,
proving
\eqref{eq:equivariant-projective-induction}.

Finally, forgetting the equivariant
structure gives
\[
\operatorname{Res}P^H(\lambda,\rho)
\cong
\bigoplus_{g\in H/K}
T_g\bigl(P(\lambda)\otimes\rho\bigr).
\]
Since $T_gP(\lambda)\cong P(g\lambda)$,
this yields \eqref{eq:formula-projectives}.

Since $H$ is finite, induction and
coinduction coincide.
Thus $\operatorname{Ind}$ is also an
exact right adjoint to $\operatorname{Res}$,
which consequently preserves
projective objects.
\end{proof}

We can now formulate the highest weight
structure of the equivariant category.

\begin{theorem}
\label{thm:equiv-hw}
Let $\mathfrak s$ be a finite dimensional
complex semisimple Lie algebra, and let
$H$ be a finite abelian group acting on
$\mathfrak s$ by automorphisms preserving
a fixed Cartan--Killing triangular
decomposition.
For every finite $H$-stable union
$\mathcal C$ of ordinary BGG blocks, 
let $\mathcal C^H$ be the equivariant category.
Then
\begin{enumerate}
\item 
 $\mathcal C^H$
is a highest weight category with the
order \eqref{eq:equivariant-weight-order}.

\item
Its simple objects are the modules
$L^H(\lambda,\rho)$ parametrised by
the orbit--stabiliser pairs
\eqref{eq:equiv-parameters}, and its
standard objects are the corresponding
equivariant Verma modules
$\Delta^H(\lambda,\rho)$.

\item
Every simple object has a projective
cover $P^H(\lambda,\rho)$, which admits
an epimorphism
\[
P^H(\lambda,\rho)
\twoheadrightarrow
\Delta^H(\lambda,\rho)
\]
whose kernel has a finite filtration
by equivariant Verma modules with
strictly larger labels in the
equivariant highest weight order.
\end{enumerate}
Consequently, $\mathcal O(\mathfrak s)^H$
has a highest weight structure in
the usual blockwise sense.
\end{theorem}

\begin{proof}
We verify the highest weight axioms
on each finite $H$-stable union
$\mathcal C$ of ordinary BGG blocks.

\begin{itemize}

\item
By Lemma~\ref{lem:equivariant-Verma-heads},
the simple objects are parametrised
by the orbit--stabiliser pairs
\eqref{eq:equiv-parameters}, with
$\lambda$ in the highest weight
set of $\mathcal C$.

\item
By Lemma~\ref{lem:equivariant-Verma-restriction},
the equivariant Verma modules
$\Delta^H(\lambda,\rho)$ have the
simple objects $L^H(\lambda,\rho)$
as their respective heads.

\item
The order
\eqref{eq:equivariant-weight-order}
is a partial order by
Lemma~\ref{lem:equivariant-orbit-order}.

\item
By the restriction formulae
\eqref{eq:formula-simples} and
\eqref{eq:formula-Verma}, and the
ordinary highest weight properties
of Verma modules, every composition
factor of $\Delta^H(\lambda,\rho)$
has highest weight orbit not exceeding
$H\lambda$.
Since distinct weights in an $H$-orbit
are incomparable, all ordinary
composition factors belonging to
$H\lambda$ are accounted for by
the simple head $L^H(\lambda,\rho)$.
Thus the latter occurs with multiplicity
one, and all other composition factors
have strictly smaller equivariant labels.

\item
By Lemma~\ref{lem:equivariant-induction-projectives},
$\mathcal C^H$ has enough projectives.
The projective covers of its simple
objects are constructed explicitly in
Lemma~\ref{lem:equivariant-projective-induction}.
Furthermore, by
Lemma~\ref{lem:equivariant-standard-filtrations},
each projective cover $P^H(\lambda,\rho)$
admits an epimorphism onto
$\Delta^H(\lambda,\rho)$ whose kernel
has a finite filtration by equivariant
Verma modules with strictly larger labels.

\item
Since $\Delta^H(\lambda,\rho)$ has
simple head $L^H(\lambda,\rho)$ occurring
with multiplicity one, we have
\[
\operatorname{End}_{\mathcal C^H}
\bigl(\Delta^H(\lambda,\rho)\bigr)=\C.
\]

\end{itemize}

These properties establish the highest
weight structure on $\mathcal C^H$.

Since $H$ is finite, every ordinary
BGG block belongs to a finite
$H$-stable union of blocks.
Moreover, every object of
$\mathcal O(\mathfrak s)^H$ belongs
to the equivariantisation of such
a finite union.

The highest weight structures on
these finite subcategories are
compatible, since their standard
objects, projective covers and
highest weight orders are restrictions
of the same global constructions.
Hence $\mathcal O(\mathfrak s)^H$
has a highest weight structure in
the usual blockwise sense.
\end{proof}

\subsection{Equivariant costandard modules and BGG reciprocity}
\label{subsec:equivariant-duality}

We retain the notation of the preceding subsections, in particular, 
\[
\mathfrak s=\fg^{\rm dec}, \quad \mathcal A=\U(\mathfrak s)\rtimes\C[H],
\quad
\mathcal O_0=\mathcal O(\mathfrak s).
\]
We have established the equivalence
$
\mathcal O(\mathcal A)\simeq\mathcal O_0^H.
$

The highest weight structure of the
equivariant category was established in
Theorem~\ref{thm:equiv-hw}.
The simple objects are denoted by
$L^H(\lambda,\rho)$, where $\rho$ is an irreducible representation
of the stabiliser subgroup $H_\lambda$, and $\lambda\in\fh^*$ 
which can in fact be taken as any element in the orbit $H\lambda$.
The corresponding standard objects are
\[
\Delta^H(\lambda,\rho)
=
\operatorname{Ind}_{H_\lambda}^{H}
\bigl(M(\lambda)\otimes\rho\bigr).
\]
Here $M(\lambda)$ denotes the ordinary Verma
module, equipped with its canonical
$H_\lambda$-equivariant structure fixing
its highest weight vector.

\subsubsection{Equivariant costandard objects}

Let $\nabla(\lambda)$ denote the ordinary
costandard module of highest weight $\lambda$.
Thus $\nabla(\lambda)$ is the restricted
contragredient dual of $M(\lambda)$ with
respect to the ordinary Chevalley
anti-involution.
In particular,
\[
\operatorname{soc}\nabla(\lambda)
\cong L(\lambda).
\]
Since $H_\lambda$ preserves the Cartan and
Borel subalgebras, it acts canonically on
$\nabla(\lambda)$, with the highest weight
line fixed.

Let 
$
\fb_-^{\rm dec}
=
\fh^{\rm dec}\oplus\fn_-^{\rm dec}
$
be the opposite Borel subalgebra of $\mathfrak s$. 
The ordinary costandard module also admits
the restricted coinduced realisation
\[
\nabla(\lambda)
\cong
\left(
\operatorname{Hom}_{\U(\fb_-^{\rm dec})}
\bigl(\U(\mathfrak s),\C_\lambda\bigr)
\right)_{\rm wt},
\]
where
 the subscript denotes the direct
sum of ordinary Cartan weight spaces
(see, e.g., \cite[\S3.2]{H-cat-O}).
The ordinary $\U(\mathfrak s)$-action
on this realisation is given by
\[
(xf)(u)=f(ux), \quad x\in \U(\mathfrak s).
\]
Since $H_\lambda$ preserves
$\fb_-^{\rm dec}$ and fixes $\lambda$,
it acts on this coinduced module by
\[
(k\cdot f)(u)
=
f\bigl(\theta_{k^{-1}}(u)\bigr),
\qquad k\in H_\lambda.
\]
This action preserves the restricted
weight space part and fixes its
one dimensional highest weight  space.
It therefore gives a canonical genuine
$H_\lambda$-equivariant structure
on $\nabla(\lambda)$.

\begin{definition}
For $\rho\in{\rm Irr}(H_\lambda)$, define
\begin{equation}
\nabla^H(\lambda,\rho)
=
\operatorname{Ind}_{H_\lambda}^{H}
\bigl(\nabla(\lambda)\otimes\rho\bigr).
\label{eq:equivariant-costandard}
\end{equation}
\end{definition}

\begin{remark}
The definition of $\nabla^H(\lambda,\rho)$ is independent of any choice
of anti-involution of the smash product algebra.
\end{remark}

\noindent{\bf Costandard objects}.
We first establish the socle and
composition factor properties of
$\nabla^H(\lambda,\rho)$.
Together with the standard--costandard
orthogonality established below, these
will identify $\nabla^H(\lambda,\rho)$
as the costandard object associated with
$(H\lambda,\rho)$ in $\mathcal C^H$.

\begin{proposition}
\label{prop:equivariant-costandard}
For $\lambda\in\Lambda$ and
$\rho\in\operatorname{Irr}(H_\lambda)$,
the module $\nabla^H(\lambda,\rho)$
has the following properties:
\begin{enumerate}
\item
As an object of $\mathcal C$,
\[
\operatorname{Res}\nabla^H(\lambda,\rho)
\cong
\bigoplus_{h\in H/H_\lambda}
\nabla(h\lambda)\otimes\rho.
\]

\item
Its socle is simple, with
\[
\operatorname{soc}\nabla^H(\lambda,\rho)
\cong L^H(\lambda,\rho).
\]

\item
Every composition factor
$L^H(\mu,\eta)$ of
$\nabla^H(\lambda,\rho)$ satisfies
\[
(H\mu,\eta)\preceq(H\lambda,\rho),
\]
and $L^H(\lambda,\rho)$ occurs
with multiplicity one.
\end{enumerate}
\end{proposition}

\begin{proof}
The restriction formula follows from the
coset decomposition of the smash product,
exactly as for the equivariant Verma modules.

Each ordinary costandard module
$\nabla(h\lambda)$ has simple socle
$L(h\lambda)$.
By the canonical normalisation of the
stabiliser action on the highest weight
line, the ordinary socle
\[
\bigoplus_{h\in H/H_\lambda}
L(h\lambda)\otimes\rho
\]
with its inherited equivariant structure
is precisely $L^H(\lambda,\rho)$.

By Lemma~\ref{lem:equivariant-simple-restriction},
every simple equivariant submodule is
semisimple upon restriction to $\mathcal C$,
and hence is contained in the ordinary
socle. Consequently,
\[
\operatorname{soc}\nabla^H(\lambda,\rho)
\cong L^H(\lambda,\rho).
\]

Finally, every ordinary composition factor
of $\nabla(h\lambda)$ other than its
simple socle has highest weight
$\nu<h\lambda$, and hence
$H\nu\prec H\lambda$.

By the restriction formula, all ordinary
composition factors of
$\operatorname{Res}\nabla^H(\lambda,\rho)$
with highest weights belonging to
$H\lambda$ are therefore accounted for
by its socle.

Since restriction is exact, every
composition factor of
$\nabla^H(\lambda,\rho)/L^H(\lambda,\rho)$
has a strictly smaller orbit.
Consequently, $L^H(\lambda,\rho)$ occurs
with multiplicity one, and every other
composition factor has a strictly
smaller equivariant label.
\end{proof}

\subsubsection{Restricted duality}

We now assume that $\mathcal A$ admits a
complex-linear anti-involution
\[
\tau:\mathcal A\longrightarrow\mathcal A
\]
such that
\[
\tau|_{\fh^{\rm dec}}=\operatorname{id}_{{\fh}^{\rm dec}},
\quad
\tau(\fn_+^{\rm dec})=\fn_-^{\rm dec},
\quad
\tau(\fn_-^{\rm dec})=\fn_+^{\rm dec},
\quad
\tau(\C[H])=\C[H].
\]
We further assume that the restriction
of $\tau$ to $\U(\mathfrak s)$ is the
ordinary Chevalley anti-involution,
with the chosen normalisation of the
root vectors.  

We assume that the restriction of $\tau$ to
$\C[H]$ is induced by an involutive group
anti-automorphism $\phi:H\to H$, so that
\begin{equation}
\tau(K_h)=K_{\phi(h)},
\qquad h\in H.
\label{eq:tau-group-action}
\end{equation}
Since $\tau^2=\operatorname{Id}$,
the map $\phi$ is involutive.

Write the action of \(H\) on \(\U(\mathfrak s)\) as \(\theta\). The smash product relation is
\[
K_huK_h^{-1}=\theta_h(u), \quad h\in H.
\]
Applying \(\tau\) gives
\[
\tau(\theta_h(u))
=
K_{\phi(h)}^{-1}\tau(u)K_{\phi(h)}.
\]
Therefore we arrive at the necessary compatibility condition 
\beq
\tau\circ\theta_h
=
\theta_{\phi(h)^{-1}}\circ\tau, \quad h\in H.
\eeq
Conversely, this compatibility condition
is sufficient for the ordinary Chevalley
anti-involution and the assignment
$K_h\mapsto K_{\phi(h)}$ to extend to
an anti-involution of $\CA$.

For \(X\in\mathfrak h^{\rm dec}\), compatibility gives
\[
\tau(\theta_h(X))
=
\theta_{\phi(h)^{-1}}(X).
\]
Since \(H\) preserves the decoloured Cartan subalgebra $\fh^{\rm dec}$ and \(\tau\) fixes it pointwise, 
we obtain
\[
\theta_h|_{\mathfrak h^{\rm dec}}
=
\theta_{\phi(h)^{-1}}|_{\mathfrak h^{\rm dec}}.
\]
Consequently, \(h\) and \(\phi(h)^{-1}\) induce the same transformation of highest weights. In particular,
\[
\phi(H_\lambda)=H_\lambda.
\]

For $M\in\mathcal O(\mathcal A)$, write
\[
M=\bigoplus_{\lambda\in(\fh^{\rm dec})^*}M_\lambda.
\]

\begin{definition}
The \emph{restricted contragredient dual}
of $M$ is
\begin{equation}
D_\tau M
=
\bigoplus_{\lambda\in(\fh^{\rm dec})^*}M_\lambda^*,
\label{eq:equivariant-restricted-dual}
\end{equation}
with $\mathcal A$-action
\[
(a\varphi)(m)=\varphi(\tau(a)m).
\]
\end{definition}
Because $\tau$ fixes $\fh^{\rm dec}$
pointwise, the restricted dual has
the same ordinary Cartan weights as $M$.

\begin{proposition}
\label{prop:equivariant-duality}
The functor
\[
D_\tau:\mathcal O(\mathcal A)
\longrightarrow\mathcal O(\mathcal A)
\]
is an exact contravariant equivalence
satisfying
$
D_\tau^2\cong\operatorname{Id}.
$
It preserves formal characters and
maps simple objects to simple objects.
\end{proposition}

\begin{proof}
The restricted dual is stable under
$\U(\mathfrak s)$ by the ordinary
restricted duality construction.
Moreover, for $f\in M_\lambda^*$,
we have
\[
K_hf\in M_{\phi(h)^{-1}\lambda}^*
=M_{h\lambda}^*.
\]
Thus the restricted dual is also
stable under the grading character
operators, and hence is a $\CA$-module.

Every Cartan weight space is finite
dimensional. Hence taking its linear
dual is exact, and the direct sum of
the weight-space duals defines an
exact contravariant functor.

The ordinary restriction of $D_\tau M$
is the usual restricted contragredient
dual of an object of $\mathcal O_0$.
Thus, by Theorem~\ref{thm:smash-equivariant-O},
$D_\tau M$ belongs to $\mathcal O(\CA)$.

The canonical evaluation maps on
finite dimensional weight spaces give
\[
D_\tau^2M\cong M.
\]
Thus $D_\tau$ is a contravariant
equivalence. Exactness implies that
it preserves simplicity.
\end{proof}


The ordinary weight space of weight
$\lambda$ in $\Delta^H(\lambda,\rho)$
carries the stabiliser representation
$\rho$ of $H_\lambda$.
Its restricted dual carries the
representation on $\rho^*$ defined, for any $f\in\rho^*$ and $h\in H_\lambda$, by
\begin{equation}
\bigl(\rho^\tau(h)f\bigr)(v)
=
f\bigl(\rho(\phi(h))v\bigr).
\label{eq:dual-stabiliser-representation}
\end{equation}
Since $\phi$ is an anti-automorphism,
this defines a representation of
$H_\lambda$, provided
$\phi(H_\lambda)=H_\lambda$.

In the case of an abelian group $H$,
every irreducible representation is
one dimensional, and the formula becomes
\begin{equation}
\rho^\tau(h)=\rho(\phi(h)).
\label{eq:dual-stabiliser-character}
\end{equation}

Define an involution on the equivariant
highest weight labels by
\[
\delta(H\lambda,\rho)
=
(H\lambda,\rho^\tau).
\]

\begin{proposition}
\label{prop:duality-standards-costandards}
Under the preceding assumptions,
\begin{equation}
D_\tau\Delta^H(\lambda,\rho)
\cong\nabla^H(\lambda,\rho^\tau), \quad D_\tau L^H(\lambda,\rho)
\cong L^H(\lambda,\rho^\tau).
\label{eq:duality-standard-costandard}
\end{equation}
Consequently,
\[
\nabla^H(\lambda,\rho)
\cong
D_\tau\Delta^H(\lambda,\rho^\tau).
\]
\end{proposition}

\begin{proof}
The restriction of $D_\tau$ to ordinary
$\U(\mathfrak s)$-modules is the usual
restricted contragredient duality. Hence
\[
D_\tau M(\lambda)\cong\nabla(\lambda),
\qquad
D_\tau L(\lambda)\cong L(\lambda).
\]

We first verify that the identification
$D_\tau M(\lambda)\cong\nabla(\lambda)$
respects the canonical stabiliser actions.

Put $K=H_\lambda$, and let $v_\lambda$
be the highest weight  vector of
$M(\lambda)$, fixed by $K$.
Under the restricted coinduced realisation,
a functional $f\in D_\tau M(\lambda)$
corresponds to
\[
F_f(u)=f(\tau(u)v_\lambda),
\qquad u\in\U(\mathfrak s).
\]
For $k\in K$, the compatibility relation
gives
\[
\theta_{\phi(k)}\circ\tau
=
\tau\circ\theta_{k^{-1}}
\]
on $\U(\mathfrak s)$. Consequently,
\[
\begin{aligned}
F_{K_kf}(u)
&=f(K_{\phi(k)}\tau(u)v_\lambda)
&=f(\tau(\theta_{k^{-1}}u)v_\lambda)
&=F_f(\theta_{k^{-1}}u).
\end{aligned}
\]
This is precisely the canonical
$K$-action on the coinduced module.
Hence the identification is
$K$-equivariant.

The action of $K$
on the highest weight  multiplicity space
of the restricted dual is given by
\eqref{eq:dual-stabiliser-representation}.
Consequently,
\[
D_\tau\bigl(M(\lambda)\otimes\rho\bigr)
\cong
\nabla(\lambda)\otimes\rho^\tau
\]
as $K$-equivariant modules.

Since $\phi(K)=K$, the anti-involution
restricts to the subgroup smash product
algebra. Restricted duality therefore
commutes with restriction from $H$ to $K$.

By adjunction, restricted duality
transforms equivariant induction into
equivariant coinduction $
D_{\tau,H}\operatorname{Ind}_K^H
\cong
\operatorname{Coind}_K^H D_{\tau,K}$. 
Since $H$ is finite, induction and coinduction are
naturally isomorphic, and hence
\[
D_\tau\operatorname{Ind}_K^H
\cong
\operatorname{Ind}_K^H D_\tau.
\]
It follows that
\begin{align*}
D_\tau\Delta^H(\lambda,\rho)
\cong
D_\tau\operatorname{Ind}_K^H
\bigl(M(\lambda)\otimes\rho\bigr)
\cong
\operatorname{Ind}_K^H
\bigl(\nabla(\lambda)\otimes\rho^\tau\bigr)
=
\nabla^H(\lambda,\rho^\tau).
\end{align*}

Since $D_\tau$ is an exact contravariant
equivalence, it sends the simple head
of $\Delta^H(\lambda,\rho)$ to the
simple socle of its dual. Therefore
\[
D_\tau L^H(\lambda,\rho)
\cong L^H(\lambda,\rho^\tau).
\]

Finally, since $D_\tau^2\cong\operatorname{Id}$
and $(\rho^\tau)^\tau\cong\rho$,
the first isomorphism also yields
\[
D_\tau\nabla^H(\lambda,\rho)
\cong
\Delta^H(\lambda,\rho^\tau).
\]
This completes the proof.
\end{proof}

\subsubsection{Standard--costandard orthogonality}
The results of this subsubsection
do not require the existence of
the restricted duality $D_\tau$.

Recall that ordinary BGG category
$\mathcal O(\mathfrak s)$ satisfies \cite[\S3.3]{H-cat-O}
\beq
&\operatorname{Hom}_{\mathcal C}
(M(\lambda),\nabla(\mu))
=
\begin{cases}
\C,&\lambda=\mu,\\
0,&\lambda\ne\mu,
\end{cases}
\label{eq:ordinary-standard-costandard-Hom}\\
&\operatorname{Ext}^n_{\mathcal C}
(M(\lambda),\nabla(\mu))=0,
\quad n>0,\
\text{for all $\lambda,\mu$.}
\label{eq:ordinary-standard-costandard-Ext}
\eeq

We first establish their equivariant analogues.

\begin{lemma}\label{lem:equivariant-orthogonality}
For equivariant highest weight labels
$x=(H\lambda,\rho)$ and $y=(H\mu,\eta)$, 
\begin{align*}
&\operatorname{Hom}_{\mathcal C^H}
(\Delta^H(x),\nabla^H(y))
=
\begin{cases}
\C,&x=y,\\
0,&x\ne y,
\end{cases}
\\
&\operatorname{Ext}^n_{\mathcal C^H}
(\Delta^H(x),\nabla^H(y))=0,
\qquad n>0.
\end{align*}
\end{lemma}

\begin{proof}
Since restriction preserves projective
objects, an equivariant projective
resolution restricts to an ordinary
projective resolution.

Equivariant Hom spaces are the
$H$-invariants of the corresponding
ordinary Hom spaces.
Since $H$ is finite and we work over
$\C$, taking invariants is exact.
Consequently,
\[
\operatorname{Ext}_{\mathcal C^H}^n(M,N)
\cong
\operatorname{Ext}_{\mathcal C}^n
(\operatorname{Res}M,\operatorname{Res}N)^H,
\qquad n\geq0.
\]

The restrictions of the standard and
costandard objects are
\begin{align*}
\operatorname{Res}\Delta^H(\lambda,\rho)
&\cong
\bigoplus_{h\in H/H_\lambda}
M(h\lambda)\otimes\rho,\\
\operatorname{Res}\nabla^H(\mu,\eta)
&\cong
\bigoplus_{k\in H/H_\mu}
\nabla(k\mu)\otimes\eta.
\end{align*}
The ordinary Ext vanishing
\eqref{eq:ordinary-standard-costandard-Ext}
therefore implies the asserted
equivariant Ext vanishing in all
positive degrees.

For Hom spaces, it follows from Frobenius reciprocity that
\[
\begin{aligned}
\operatorname{Hom}_{\mathcal C^H}
\bigl(\Delta^H(\lambda,\rho),\nabla^H(\mu,\eta)\bigr)
\cong
\operatorname{Hom}_{\mathcal C^{H_\lambda}}
\bigl(M(\lambda)\otimes\rho,
\operatorname{Res}^{H}_{H_\lambda}
\nabla^H(\mu,\eta)\bigr).
\end{aligned}
\]
By the Mackey decomposition and Frobenius reciprocity,
the latter space is isomorphic to
\[
\bigoplus_{g\in H_\lambda\backslash H/H_\mu}
\operatorname{Hom}_{\mathcal C^{K_g}}
\bigl(
M(\lambda)\otimes\rho,\,
T_g(\nabla(\mu)\otimes\eta)
\bigr),
\]
where $K_g=H_\lambda\cap gH_\mu g^{-1}$,
and the restrictions to $K_g$ are understood.

By ordinary standard--costandard orthogonality,
a summand vanishes unless $\lambda=g\mu$.
Thus the Hom space vanishes unless
$H\lambda=H\mu$.
In the latter case, we may choose $\lambda=\mu$,
and only the summand corresponding to the identity
double coset survives. Hence
\[
\begin{aligned}
&\operatorname{Hom}_{\mathcal C^H}
\bigl(\Delta^H(\lambda,\rho),\nabla^H(\lambda,\eta)\bigr)
\\
&\quad\cong
\operatorname{Hom}_{\mathcal C^{H_\lambda}}
\bigl(M(\lambda)\otimes\rho,
\nabla(\lambda)\otimes\eta\bigr)
\\
&\quad\cong
\left(
\operatorname{Hom}_{\mathcal C}
(M(\lambda),\nabla(\lambda))
\otimes
\operatorname{Hom}_{\mathbb C}(\rho,\eta)
\right)^{H_\lambda}.
\end{aligned}
\]
The one dimensional space
$
\operatorname{Hom}_{\mathcal C}
(M(\lambda),\nabla(\lambda))
$
carries the trivial $H_\lambda$-action,
since the canonical nonzero map is normalised
on the highest weight line. Hence 
the right hand side of the above equation is  isomorphic to
$
\operatorname{Hom}_{H_\lambda}(\rho,\eta).
$
Schur's lemma now gives the assertion.
\end{proof}

\subsubsection{BGG reciprocity}

We first state reciprocity without using
the duality.

\begin{theorem}[Equivariant BGG reciprocity]
\label{thm:equivariant-BGG-reciprocity}
Let $P^H(\lambda,\rho)$ denote the
projective cover of $L^H(\lambda,\rho)$
in the equivariant category $\mathcal O_0^H$.
Then
\begin{equation}
[P^H(\lambda,\rho):\Delta^H(\mu,\eta)]
=
[\nabla^H(\mu,\eta):L^H(\lambda,\rho)].
\label{eq:equivariant-BGG-costandard}
\end{equation}
\end{theorem}

\begin{proof}
We work in a finite $H$-stable union
$\mathcal C$ of ordinary BGG blocks
containing the modules in question.
Write $x=(H\lambda,\rho)$ and
$y=(H\mu,\eta)$.

By Lemma~\ref{lem:equivariant-standard-filtrations},
$P^H(x)$ admits a finite filtration by
equivariant standard modules. The
standard--costandard orthogonality of
Lemma~\ref{lem:equivariant-orthogonality}
therefore gives
\[
[P^H(x):\Delta^H(y)]
=
\dim\operatorname{Hom}_{\mathcal C^H}
(P^H(x),\nabla^H(y)).
\]

Since $P^H(x)$ is the projective cover
of $L^H(x)$, the functor
$\operatorname{Hom}_{\mathcal C^H}(P^H(x),-)$
is exact and satisfies
\[
\dim\operatorname{Hom}_{\mathcal C^H}
(P^H(x),L^H(z))
=
\delta_{x,z}.
\]
Consequently,
\[
\dim\operatorname{Hom}_{\mathcal C^H}
(P^H(x),\nabla^H(y))
=
[\nabla^H(y):L^H(x)].
\]
Combining these equalities proves
the assertion.
\end{proof}

\begin{remark}
Theorem \ref{thm:equivariant-BGG-reciprocity} also follows from the standard
projective-costandard reciprocity
for highest weight categories,  since by Theorem \ref{thm:equiv-hw}, 
the equivariant category is a
highest weight category,  with standard
objects $\Delta^H(\lambda,\rho)$
and costandard objects
$\nabla^H(\lambda,\rho)$.

By Proposition~\ref{prop:equivariant-costandard}
and Lemma~\ref{lem:equivariant-orthogonality},
the modules $\nabla^H(x)$ satisfy the
characterising properties of the costandard
objects of the highest weight category
$\mathcal C^H$.
\end{remark}

The formula above does not require
an anti-involution or a duality.
If the duality $D_\tau$ exists, we obtain
a second formulation.

\begin{corollary}[Modified BGG reciprocity]
\label{cor:modified-equivariant-BGG}
Under the hypotheses of
Proposition~\ref{prop:duality-standards-costandards},
\begin{equation}
[P^H(\lambda,\rho):\Delta^H(\mu,\eta)]
=
[\Delta^H(\mu,\eta^\tau):
 L^H(\lambda,\rho^\tau)].
\label{eq:modified-equivariant-BGG}
\end{equation}
\end{corollary}

\begin{proof}
By Theorem~\ref{thm:equivariant-BGG-reciprocity},
\[
[P^H(\lambda,\rho):\Delta^H(\mu,\eta)]
=
[\nabla^H(\mu,\eta):L^H(\lambda,\rho)].
\]

Using the restricted duality and
Proposition~\ref{prop:duality-standards-costandards},
the right hand side becomes
\[
\begin{aligned}
[\nabla^H(\mu,\eta):L^H(\lambda,\rho)]
&=
[D_\tau\Delta^H(\mu,\eta^\tau):
 L^H(\lambda,\rho)]\\
&=
[\Delta^H(\mu,\eta^\tau):
 D_\tau L^H(\lambda,\rho)]\\
&=
[\Delta^H(\mu,\eta^\tau):
 L^H(\lambda,\rho^\tau)].
\end{aligned}
\]
This proves the assertion.
\end{proof}

\begin{remark}
The modified reciprocity formula is
the natural analogue of the formula
obtained by Khare for categories
$\mathcal O$ over skew group rings.

If the duality fixes all simple
highest weight  labels, then
\eqref{eq:modified-equivariant-BGG}
reduces to the usual BGG reciprocity
formula.

More generally, the same conclusion
holds whenever the equivariant Verma
decomposition multiplicities are
invariant under the simultaneous
application of the duality involution
$\delta$ to both labels, namely
\[
[\Delta^H(y):L^H(x)]
=
[\Delta^H(\delta y):L^H(\delta x)].
\]
As we shall see, this multiplicity symmetry holds for
Scheunert's algebra, even though
the duality does not fix every
equivariant simple module.
\end{remark}

\section{Highest weight structure of the
intrinsic colour category $\CO$}
\label{sec:intrinsic-colour-highest weight }

We now return to the intrinsic colour
category $\mathcal O^{\rm col}(\fg)$.
The results of the preceding section
allow us to describe its highest weight
structure entirely in terms of graded
colour modules.

We first compare the intrinsic
parametrisation by simple graded Cartan
modules with the orbit--stabiliser
parametrisation in the equivariant BGG
category. We then transport the
equivariant highest weight structure,
including standard and costandard
objects and BGG reciprocity, to the
intrinsic colour category.

\subsection{Parametrisations in colour and equivariant categories}
\label{sec:compare-parametrisations}
The following proposition identifies
the two parametrisations and establishes
the compatibility of colour Verma
induction with equivariant Verma
induction.

Let $\fg$ be BGG-admissible complex
Lie colour algebra with a fixed graded triangular decomposition.
We retain the notation
\[
R=\U(\fh),\qquad R_0=\U(\fh)_0,
\qquad H=\wh\Gamma.
\]

\begin{proposition}
\label{prop:intrinsic-equivariant-parametrisation}
Under the colour--equivariant equivalence,
there is a natural bijection
\[
\operatorname{MaxSpec}(R_0)
\longleftrightarrow
(\fh^{\rm dec})^*/H.
\]
Let $\fm\in\operatorname{MaxSpec}(R_0)$
correspond to the orbit $H\lambda$.
Then the normalised simple graded
$R$-module $\ol W_{\fm}$
corresponds to the equivariant simple
Cartan module associated with
$(H\lambda,\mathbf{1})$,
where $\mathbf{1}$ denotes the trivial
character of $H_\lambda$.
More generally, for $\gamma\in\Gamma$,
the shifted module
$\ol W_{\fm}\langle\gamma\rangle$
corresponds to
\[
(H\lambda,\chi_\gamma|_{H_\lambda}),
\qquad
\chi_\gamma(h)=h(\gamma).
\]
Moreover, the degree-shift stabiliser
of $\ol W_{\fm}$ is
\[
\Gamma_{\fm}
=
\{\gamma\in\Gamma\mid
\chi_\gamma|_{H_\lambda}=1\}.
\]
Consequently,
\[
\Gamma/\Gamma_{\fm}
\cong\wh{H}_\lambda.
\]

Under the same equivalence, the
colour Verma modules induced from
these simple graded Cartan modules
correspond to the equivariant Verma
modules, and their unique simple
graded quotients correspond to the
equivariant simple quotients.
\end{proposition}

\begin{proof}
\emph{(i) Correspondence of simple Cartan modules.}
Inside the common smash product algebra
\[
\U(\fh)\rtimes\C[H]
=
\U(\fh^{\rm dec})\rtimes\C[H],
\]
the degree zero components of the colour
and decoloured Cartan enveloping algebras
coincide. Indeed, a homogeneous PBW monomial
of total degree zero and its decoloured
counterpart differ only by a nonzero scalar.
Consequently,
\[
R_0
=\U(\fh^{\rm dec})_0
=\U(\fh^{\rm dec})^H.
\]
Since $\fh^{\rm dec}$ is abelian, we have
\[
R_0=\C[(\fh^{\rm dec})^*]^H.
\]
The standard correspondence between
maximal ideals of the invariant ring
of a finite group and its orbits gives
the natural bijection
\[
\operatorname{MaxSpec}(R_0)
\longleftrightarrow
(\fh^{\rm dec})^*/H,
\]
where the orbit $H\lambda$ corresponds
to the maximal ideal
\[
\fm_\lambda
=\{f\in R_0\mid f(\lambda)=0\}.
\]

By the colour correspondence, finite
dimensional simple graded $R$-modules
correspond to finite dimensional simple
equivariant $\U(\fh^{\rm dec})$-modules.
On an equivariant simple Cartan module
associated with $(H\lambda,\rho)$,
every element $f\in R_0$ acts by the
scalar $f(\lambda)$, since $f$ is
$H$-invariant.
As $R_0$ is the same subalgebra on
both sides of the colour correspondence,
the annihilator in $R_0$ of the
corresponding simple graded Cartan
module is precisely $\fm_\lambda$.

Thus, if $\fm$ corresponds to the orbit
$H\lambda$, the normalised simple graded
Cartan module $\ol W_{\fm}$ corresponds
to an equivariant simple Cartan module
associated with $(H\lambda,\rho_{\fm})$
for some $\rho_{\fm}\in
\operatorname{Irr}(H_\lambda)$.

It remains to identify the stabiliser
character corresponding to $\ol W_{\fm}$.
Since the canonical $H_\lambda$-action
on $\C_\lambda$ is trivial, the equivariant
simple Cartan module associated with
$(H\lambda,\rho)$ restricts to the
$H$-module $\operatorname{Ind}_{H_\lambda}^H\rho$.
By Frobenius reciprocity,
\[
\operatorname{Hom}_H
\bigl(\mathbf{1},
\operatorname{Ind}_{H_\lambda}^H\rho\bigr)
\cong
\operatorname{Hom}_{H_\lambda}
(\mathbf{1},\rho).
\]
On the other hand, the degree zero
component of $\ol W_{\fm}$ is one
dimensional and corresponds to the
$H$-invariant subspace.
Consequently, the stabiliser character
associated with $\ol W_{\fm}$ is
the trivial character.

\medskip
\noindent
\emph{(ii) Degree shifts and stabiliser characters.}
Under a degree shift by $\gamma\in\Gamma$,
the grading character operator $K_\chi$
is multiplied by $\chi(\gamma)$,
while the action of a decoloured
homogeneous generator $\wh X_\alpha$
is multiplied by
$\sigma(\alpha,\gamma)^{-1}$.
Put
\[
\eta_\gamma(\alpha)=\sigma(\alpha,\gamma),
\qquad
\chi_\gamma(h)=h(\gamma).
\]
The effect of the degree shift on an
equivariant module is therefore to twist
its underlying ordinary module by
$T_{\eta_\gamma}$ and its equivariant
structure by the character $\chi_\gamma$.
Since $H$ is abelian, the original
equivariant structure identifies
$T_{\eta_\gamma}M$ equivariantly with $M$.
Consequently, under the colour--equivariant
equivalence, degree shifting by $\gamma$
corresponds, up to equivariant isomorphism,
to tensoring with $\chi_\gamma$.

It follows that
\[
\ol W_{\fm}\langle\gamma\rangle
\longleftrightarrow
(H\lambda,
\rho_{\fm}\otimes
\chi_\gamma|_{H_\lambda}).
\]
Since $H_\lambda$ is abelian,
$\rho_{\fm}$ is one dimensional.
Thus
\[
\rho_{\fm}\otimes
\chi_\gamma|_{H_\lambda}
\cong\rho_{\fm}
\]
if and only if
$\chi_\gamma|_{H_\lambda}=1$.
Hence
\[
\Gamma_{\fm}
=
\{\gamma\in\Gamma\mid
\chi_\gamma|_{H_\lambda}=1\}.
\]

Every character of $H_\lambda$ extends
to a character of $H$.
Therefore the restriction homomorphism
\[
\Gamma\cong\wh H
\longrightarrow\wh{H_\lambda},
\qquad
\gamma\longmapsto
\chi_\gamma|_{H_\lambda},
\]
is surjective with kernel $\Gamma_{\fm}$.
This gives the asserted isomorphism
\[
\Gamma/\Gamma_{\fm}
\cong\wh{H_\lambda}.
\]

\medskip
\noindent
\emph{(iii) Colour Verma modules and their simple
quotients.}
Let $W$ be a simple graded Cartan module
corresponding to the equivariant simple
Cartan module associated with
$(H\lambda,\rho)$.
Regard $W$ as a graded $\U(\fb)$-module
by letting $\fn_+$ act trivially.

Under the common smash product realisation,
$W$, regarded as a module for
\[
\U(\fb)\rtimes\C[H]
=
\U(\fb^{\rm dec})\rtimes\C[H],
\]
is isomorphic to
\[
\bigl(\U(\fb^{\rm dec})\rtimes\C[H]\bigr)
\otimes_{\U(\fb^{\rm dec})\rtimes
\C[H_\lambda]}
(\C_\lambda\otimes\rho),
\]
where $\fn_+^{\rm dec}$ acts trivially
on $\C_\lambda\otimes\rho$.

By compatibility of the colour
correspondence with induction, the
colour Verma module
$
\U(\fg)\otimes_{\U(\fb)}W
$
corresponds to the $\CA$-module
$
\CA\otimes_{\U(\fb)\rtimes\C[H]}W.
$
Using the equality of the two Borel
smash product algebras and transitivity
of induction, we obtain
\[
\begin{aligned}
&\CA\otimes_{\U(\fb)\rtimes\C[H]}W
\cong
\CA\otimes_{\U(\fb^{\rm dec})\rtimes
\C[H_\lambda]}
(\C_\lambda\otimes\rho)
=\Delta^H(\lambda,\rho).
\end{aligned}
\]
This establishes the correspondence
between the colour and equivariant
Verma modules.

Finally, since the colour--equivariant
equivalence is exact and preserves
simple objects, it identifies the
unique simple graded quotient of
the colour Verma module with
$L^H(\lambda,\rho)$.
\end{proof}

\begin{remark}
The proof of the proposition also yields
\[
\dim\overline W_{\fm}
=
[H:H_\lambda]
=
|\Gamma_{\fm}|.
\]
\end{remark}

\subsection{Highest weight structure
and BGG reciprocity}
\label{subsec:intrinsic-colour-highest weight }

\subsubsection{The intrinsic colour highest weight theorem}
We now establish the highest weight
structure of $\mathcal O^{\rm col}(\fg)$
and formulate BGG reciprocity directly
in the intrinsic colour category.

Throughout this section, $\fg$ is
BGG-admissible, and
\[
\mathfrak s=\fg^{\rm dec},
\qquad H=\wh\Gamma.
\]
Recall the equivalence
\[
\Phi:\mathcal O^{\rm col}(\fg)
\xrightarrow{\sim}\mathcal O(\mathfrak s)^H
\]
established by the colour correspondence.

By Proposition~
\ref{prop:intrinsic-equivariant-parametrisation},
the simple graded $\U(\fh)$-modules,
up to degree-preserving isomorphism,
are parametrised by the equivariant
highest weight labels
\[
x=(H\lambda,\rho),
\qquad
\rho\in\operatorname{Irr}(H_\lambda),
\]
subject to the usual identifications
under the $H$-action.

For each such label $x$, let $W_x$
denote the corresponding simple graded
$\U(\fh)$-module. We extend $W_x$
to a graded $\U(\fb)$-module by letting
$\fn_+$ act trivially, and define
the colour Verma module
\[
\Delta^{\rm col}(x)
=
\U(\fg)\ot_{\U(\fb)}W_x.
\]
Its unique simple graded quotient
is denoted by $L^{\rm col}(x)$.

Let $\nabla^{\rm col}(x)$ and
$P^{\rm col}(x)$ denote the objects
corresponding,  under $\Phi$,  to the
equivariant costandard module
$\nabla^H(x)$ and the projective
cover $P^H(x)$, respectively.

\begin{theorem}[Intrinsic colour
highest weight theorem]
\label{thm:intrinsic-colour-highest weight}

Let $\fg$ be a BGG-admissible
Lie colour algebra.

For every finite $H$-stable union
$\mathcal C$ of ordinary BGG blocks
of $\mathcal O(\fg^{\rm dec})$,
the corresponding full subcategory
of $\mathcal O^{\rm col}(\fg)$
is a highest weight category,
with highest weight labels and
partial order given by
\eqref{eq:equivariant-weight-order}.
Consequently, the intrinsic colour
category $\mathcal O^{\rm col}(\fg)$
has a highest weight structure
in the usual blockwise sense, with
highest weight labels and partial
order given by the equivariant
highest weight order
\eqref{eq:equivariant-weight-order}.

Its simple objects are
$L^{\rm col}(x)$, and its standard
objects are precisely the colour
Verma modules $\Delta^{\rm col}(x)$
induced from simple graded Cartan
modules.
The corresponding costandard objects
are $\nabla^{\rm col}(x)$.
They satisfy standard--costandard
orthogonality:
\begin{align*}
&\operatorname{Hom}_{\mathcal O^{\rm col}(\fg)}
\bigl(\Delta^{\rm col}(x),
\nabla^{\rm col}(y)\bigr)
\cong
\begin{cases}
\C,&x=y,\\
0,&x\ne y,
\end{cases}\\
&\operatorname{Ext}^i_{\mathcal O^{\rm col}(\fg)}
\bigl(\Delta^{\rm col}(x),
\nabla^{\rm col}(y)\bigr)=0,
\qquad i>0.
\end{align*}

Every simple object has a projective
cover $P^{\rm col}(x)$.
There is an epimorphism
\[
P^{\rm col}(x)
\twoheadrightarrow
\Delta^{\rm col}(x)
\]
whose kernel admits a finite
filtration by colour Verma modules
with strictly larger highest weight
labels.

In particular, every indecomposable projective object 
admits a finite filtration by colour Verma modules.
\end{theorem}

\begin{proof}
By Theorem~\ref{thm:equiv-hw},
the equivariant category
$\mathcal O(\mathfrak s)^H$
has a highest weight structure
in the usual blockwise sense.

The equivalence $\Phi$ is exact
and identifies simple objects
according to Proposition~
\ref{prop:intrinsic-equivariant-parametrisation}.
Moreover, that proposition establishes
the compatibility of colour Verma
induction with equivariant Verma
induction. Thus
\[
\Phi\bigl(\Delta^{\rm col}(x)\bigr)
\cong\Delta^H(x).
\]
In particular, the standard objects
transported to the intrinsic category
are precisely the colour Verma modules
defined above.

The equivalence also identifies
the simple quotients, projective
covers and costandard objects.
Since an exact equivalence preserves
composition factors, projectivity,
finite filtrations, Hom spaces and
Ext groups, all the assertions follow
from Theorem~\ref{thm:equiv-hw},
Lemma~\ref{lem:equivariant-orthogonality},
and the identification of the
equivariant costandard objects
in the preceding subsection.
\end{proof}

\begin{corollary}[Realisations of colour
highest weight modules]
\label{cor:colour-highest weight-realisations}
Retain the hypotheses and notation of
Theorem~\ref{thm:intrinsic-colour-highest weight}.
Put
\[
\mathscr F=\operatorname{Res}\circ\Phi,
\qquad
\mathfrak s=\mathfrak g^{\rm dec}.
\]
Thus $\mathscr F M$ is the ordinary
module obtained from $M$ by
decolouration and forgetting the grading.
Let $x=(H\lambda,\rho)$ be an intrinsic
highest weight label, where
$\rho\in\operatorname{Irr}(H_\lambda)$.
Then the colour simple, Verma and
costandard modules have the following
ordinary realisations:
\begin{align}
\mathscr F L^{\rm col}(x)
&\cong
\bigoplus_{h\in H/H_\lambda}
L(h\lambda)\otimes\rho,
\label{eq:colour-simple-realisation}
\\
\mathscr F\Delta^{\rm col}(x)
&\cong
\bigoplus_{h\in H/H_\lambda}
M(h\lambda)\otimes\rho,
\label{eq:colour-Verma-realisation}
\\
\mathscr F\nabla^{\rm col}(x)
&\cong
\bigoplus_{h\in H/H_\lambda}
\nabla(h\lambda)\otimes\rho.
\label{eq:colour-costandard-realisation}
\end{align}
Here $\rho$ is regarded as a multiplicity
space after forgetting the equivariant
structure.
Moreover, the ordinary realisation of
the colour projective cover is given by
\begin{equation}
\label{eq:colour-projective-realisation}
\mathscr F P^{\rm col}(x)
\cong
\bigoplus_{h\in H/H_\lambda}
P(h\lambda)^{\oplus\dim\rho}.
\end{equation}
\end{corollary}

\begin{proof}
By the intrinsic--equivariant correspondence,
\[
\begin{aligned}
\Phi L^{\rm col}(x)&\cong L^H(\lambda,\rho),\\
\Phi\Delta^{\rm col}(x)&\cong\Delta^H(\lambda,\rho),\\
\Phi\nabla^{\rm col}(x)&\cong\nabla^H(\lambda,\rho).
\end{aligned}
\]
The first two formulae therefore follow
from \eqref{eq:formula-simples} and
\eqref{eq:formula-Verma}, respectively.
The third follows from
Proposition~\ref{prop:equivariant-costandard}.

Finally, since
$\Phi P^{\rm col}(x)\cong P^H(\lambda,\rho)$,
the projective realisation
\eqref{eq:colour-projective-realisation}
follows from
Lemma~\ref{lem:equivariant-projective-induction},
specifically \eqref{eq:formula-projectives}.
\end{proof}

\subsubsection{Intrinsic colour BGG reciprocity}
We now formulate BGG reciprocity
entirely within the intrinsic colour
category.

\begin{corollary}[Colour BGG reciprocity]
\label{cor:intrinsic-colour-BGG}
For all intrinsic highest weight
labels $x,y$,
\begin{equation}
\label{eq:intrinsic-colour-BGG}
[P^{\rm col}(x):\Delta^{\rm col}(y)]
=
[\nabla^{\rm col}(y):L^{\rm col}(x)].
\end{equation}
Here projective covers and standard
filtrations are understood in the
usual blockwise sense.
\end{corollary}

\begin{proof}
Under $\Phi$, the two sides of
\eqref{eq:intrinsic-colour-BGG}
are identified with the corresponding
multiplicities in the equivariant
category. The assertion therefore
follows from Theorem~
\ref{thm:equivariant-BGG-reciprocity}.
\end{proof}

Under the hypotheses of
Proposition~
\ref{prop:duality-standards-costandards},
the restricted duality $D_\tau$
transports through $\Phi$ to
a contravariant duality of
$\mathcal O^{\rm col}(\fg)$.
It induces the involution
\[
\delta(H\lambda,\rho)
=
(H\lambda,\rho^\tau)
\]
on the intrinsic highest weight
labels.

Consequently, Corollary~
\ref{cor:modified-equivariant-BGG}
gives the modified colour BGG
reciprocity formula
\begin{equation}
\label{eq:modified-intrinsic-colour-BGG}
[P^{\rm col}(x):\Delta^{\rm col}(y)]
=
[\Delta^{\rm col}(\delta y):
 L^{\rm col}(\delta x)].
\end{equation}

In particular, the usual untwisted
BGG reciprocity formula holds
whenever the colour Verma composition
multiplicities are invariant under
simultaneous application of $\delta$
to both labels.

\subsection{Finite dimensional simple graded modules}
\label{sec:finite-dimensional}
Corollary \ref{cor:colour-highest weight-realisations} 
enables us to gain a thorough understanding of the finite dimensional 
simple graded modules.

\begin{corollary}[Finite dimensional simple graded modules]
\label{cor:fd-colour-simples}
Let $L^{\rm col}(\lambda,\rho)$ be the
simple graded $\fg$-module determined by
the pair $(H\lambda,\rho)$, where
$\rho\in\operatorname{Irr}(H_\lambda)$.
Then $L^{\rm col}(\lambda,\rho)$ is finite
dimensional if and only if $\lambda$ is
integral dominant for $\fg^{\rm dec}$.
In this case, its ordinary formal character,
computed with respect to the Cartan
subalgebra of $\fg^{\rm dec}$, is
\begin{equation}
\label{eq:fd-colour-character}
\operatorname{ch}L^{\rm col}(\lambda,\rho)
=
(\dim\rho)
\frac{
\displaystyle\sum_{h\in H/H_\lambda}
\sum_{w\in W}
(-1)^{\ell(w)}
e^{w(h\lambda+{\delta_0})}
}{
\displaystyle\prod_{\alpha\in\Delta^+}
(e^{\alpha/2}-e^{-\alpha/2})
}, \quad \dim\rho=1.
\end{equation}
Here $W$ is the Weyl group of
$\fg^{\rm dec}$, $\Delta^+$ is the
positive root system determined by the
$H$-stable Borel subalgebra
$\fb^{\rm dec}$, and
$
{\delta_0}=\frac12\sum_{\alpha\in\Delta^+}\alpha.
$
\end{corollary}

\begin{proof}
By Corollary~
\ref{cor:colour-highest weight-realisations},
\[
\operatorname{Res}\Phi
L^{\rm col}(\lambda,\rho)
\cong
\bigoplus_{h\in H/H_\lambda}
L(h\lambda)^{\oplus\dim\rho}.
\]
Hence $L^{\rm col}(\lambda,\rho)$ is finite
dimensional if and only if $L(\lambda)$
is finite dimensional, equivalently,
if and only if $\lambda$ is integral
dominant.

Since $H$ preserves the positive root
system, it fixes ${\delta_0}$.
The Weyl character formula gives
\[
\operatorname{ch}L(h\lambda)
=
\frac{
\displaystyle\sum_{w\in W}
(-1)^{\ell(w)}e^{w(h\lambda+{\delta_0})}
}{
\displaystyle\prod_{\alpha\in\Delta^+}
(e^{\alpha/2}-e^{-\alpha/2})
}.
\]
Summing over $H/H_\lambda$ and taking
account of the multiplicity $\dim\rho$
gives \eqref{eq:fd-colour-character}.
\end{proof}

\begin{remark}\label{rmk:extended-Weyl-group}
Since $H$ preserves the positive root system,
it acts on the Weyl group $W$ by automorphisms.
Thus the semidirect product
\[
\widetilde W=W\rtimes H
\]
acts naturally on the weight lattice.
Moreover,
$
\varepsilon(w,h)=(-1)^{\ell(w)}
$
defines a character of $\widetilde W$.
Since $H$ fixes ${\delta_0}$ and is abelian,
so that $\dim\rho=1$, the character
formula \eqref{eq:fd-colour-character}
may equivalently be written as
\[
\operatorname{ch}L^{\rm col}(\lambda,\rho)
=
\frac{
\displaystyle\sum_{\gamma\in\widetilde W}
\varepsilon(\gamma)e^{\gamma(\lambda+{\delta_0})}
}{
\displaystyle |H_\lambda|
\prod_{\alpha\in\Delta^+}
(e^{\alpha/2}-e^{-\alpha/2})
}.
\]
\end{remark}

\begin{remark}
By the ordinary realisation of $L^{\rm col}(x)$
and the Weyl dimension formula, we have
\begin{equation}\label{eq:colour-Weyl-dimension}
\dim L^{\rm col}(x)
=
\frac{1}{|H_\lambda|}
\sum_{h\in H}
\prod_{\alpha\in\Delta^+}
\frac{\langle h\lambda+\delta_0,\alpha^\vee\rangle}
     {\langle\delta_0,\alpha^\vee\rangle},
\end{equation}
where $x$ corresponds to $(H\lambda,\rho)$.
Since $H$ permutes the positive roots and fixes
$\delta_0$, the summands are independent of $h$.
Noting that $\dim W_x=[H:H_\lambda]$, we obtain
\[
\frac{\dim L^{\rm col}(x)}{\dim W_x}
=
\prod_{\alpha\in\Delta^+}
\frac{\langle\lambda+\delta_0,\alpha^\vee\rangle}
     {\langle\delta_0,\alpha^\vee\rangle}.
\]
Thus the classical Weyl dimension formula computes
the dimension of a finite dimensional simple graded
colour module relative to that of its simple graded
highest weight space.
\end{remark}

A geometric formulation of the classification
in terms of orbit polytopes, together with
its connections with Ehrhart theory, will
be developed in Section~\ref{sec:orbit-polytopes}.

\subsection{Extended Weyl linkage and toral equivariantisation}
\label{subsec:colour-linkage}
The character formula given in
Remark~\ref{rmk:extended-Weyl-group}
motivates the following definition.

\begin{definition}
The \emph{extended Weyl group} of $\fg$ is
the semidirect product
\[
\widetilde W=W\rtimes H,
\]
where $H$ acts on $W$ through its
action on the root system of $\fg^{\rm dec}$.
\end{definition}

Since $H$ preserves the positive root system,
it fixes the Weyl vector $\sigma$ and acts
on $W$ by automorphisms. Consequently,
the ordinary Weyl dot action extends to
an action of $\widetilde W$ on weights, given by
\[
(w,h)\cdot\lambda
=w(h\lambda+\sigma)-\sigma,
\qquad w\in W,\quad h\in H.
\]

We say that two ordinary highest weights
$\lambda$ and $\mu$ are extended Weyl linked
if they belong to the same orbit under
the dot action of $\widetilde W$.

The ordinary BGG linkage principle,
together with the intrinsic--equivariant
correspondence, yields the following
necessary linkage condition for colour
highest weight modules.

\begin{proposition}[Extended Weyl linkage]
\label{prop:extended-Weyl-linkage}
Let $x=(H\lambda,\rho)$ and
$y=(H\mu,\eta)$ be intrinsic highest
weight labels. If
$
[\Delta^{\rm col}(x):L^{\rm col}(y)]
\ne0,
$
then
\[
\mu\in\widetilde W\cdot\lambda.
\]
More generally, this is true if $L^{\rm col}(x)$
and $L^{\rm col}(y)$ belong to the
same indecomposable block of the
intrinsic colour category.
\end{proposition}

\begin{proof}
Under the equivalence $\Phi$, the
first hypothesis becomes
\[
[\Delta^H(\lambda,\rho):
 L^H(\mu,\eta)]\ne0.
\]
Since restriction to the ordinary
BGG category is exact, some ordinary
composition factor of
$\operatorname{Res}L^H(\mu,\eta)$
must occur in
$\operatorname{Res}\Delta^H(\lambda,\rho)$.

By the restriction formulae \eqref{eq:formula-simples} and \eqref{eq:formula-Verma},
\begin{align*}
&\operatorname{Res}\Delta^H(\lambda,\rho)
\cong
\bigoplus_{h\in H/H_\lambda}
M(h\lambda)^{\oplus\dim\rho},\\
&\operatorname{Res}L^H(\mu,\eta)
\cong
\bigoplus_{k\in H/H_\mu}
L(k\mu)^{\oplus\dim\eta},
\end{align*}
where $\dim\rho=\dim\eta=1$. 
Thus, for some $h,k\in H$,
\[
[M(h\lambda):L(k\mu)]\ne0.
\]
The ordinary BGG linkage principle
implies
\[
k\mu=w\cdot(h\lambda)
\]
for some $w\in W$.  Hence
\[
\mu=(k^{-1}wk)\cdot(k^{-1}h\lambda)
\in\widetilde W\cdot\lambda.
\]

For the second assertion, recall that
the ordinary BGG category decomposes
into central-character summands indexed
by Weyl dot orbits. The action of $H$
permutes these summands, and hence
the central-character summands belonging
to a given $\widetilde W$-orbit form
an $H$-stable direct summand.

Equivariantisation preserves the
resulting decomposition into
$H$-stable summands. Transporting
this decomposition through $\Phi$
shows that distinct
$\widetilde W$-orbits cannot belong
to the same indecomposable colour
block.
\end{proof}

The extended Weyl linkage condition
does not, in general, determine the
indecomposable blocks of the colour
category. Additional splitting may
arise from the equivariant structures.

The effect on linkage from toral automorphisms
can be described explicitly.

Let $\fs$ be a finite dimensional
complex semisimple Lie algebra with
Cartan subalgebra $\ft$, root system
$\Delta$, and root lattice
$Q=\Z\Delta$. Let $T$ be the
corresponding maximal torus of
$\operatorname{Int}(\fs)$.
For $\beta\in Q$ and $t\in T$,
write $\beta(t)$ for the value
of the corresponding character
of $T$.

\begin{proposition}[Toral equivariantisation of BGG blocks]
\label{prop:toral-equivariantisation}
Let $K$ be a finite abelian group acting
on $\fs$ through a homomorphism
$\theta:K\to T$, and let $\mathcal B$
be an indecomposable block of the
ordinary BGG category $\mathcal O(\fs)$.
Then the action of $K$ on
$\mathcal B$ by twisting functors
is coherently isomorphic to the
trivial action. Consequently,
there is an equivalence
\begin{equation}
\label{eq:toral-equivariant-blocks}
\mathcal B^K
\simeq
\bigoplus_{\chi\in\widehat K}
\mathcal B.
\end{equation}
In particular, $\mathcal B^K$
has exactly $|K|$ indecomposable
blocks.
\end{proposition}

\begin{proof}
Since the toral action fixes every ordinary
highest weight, it preserves the isomorphism
classes of all ordinary simple modules,
and hence preserves every ordinary BGG block.
Put
\[
\mathcal A_K=\U(\fs)\rtimes\C[K].
\]
By the algebraic realisation of
equivariantisation, we identify
$\mathcal B^K$ with the full subcategory
of $\mathcal A_K$-modules whose
restrictions to $\U(\fs)$ belong
to $\mathcal B$.

Choose a highest weight $\lambda_0$
belonging to $\mathcal B$.
Since ordinary weight modules decompose
into submodules according to the cosets
of the root lattice $Q$, and $\mathcal B$
is indecomposable, every weight occurring
in an object of $\mathcal B$ belongs to
the coset $\lambda_0+Q$.

For $k\in K$ and $M\in\mathcal B$,
define a linear automorphism $D_k^M$
of $M$ by
\[
D_k^M(m)=(\mu-\lambda_0)(\theta_k)m,
\qquad m\in M_\mu.
\]
This is well defined since
$\mu-\lambda_0\in Q$ and the root
lattice $Q$ is the character lattice
of the adjoint Cartan torus $T$.

For $x_\alpha\in\fs_\alpha$
and $m\in M_\mu$, we have
\[
\begin{aligned}
D_k^M(x_\alpha m)
&=(\mu+\alpha-\lambda_0)(\theta_k)
  x_\alpha m\\
&=\alpha(\theta_k)
  (\mu-\lambda_0)(\theta_k)x_\alpha m\\
&=\theta_k(x_\alpha)D_k^M(m).
\end{aligned}
\]
The same compatibility holds for
elements of $\ft$, since $K$ fixes
$\ft$ pointwise. Thus
\[
D_k^M(xm)=\theta_k(x)D_k^M(m),
\qquad x\in\fs,
\]
and hence the same identity holds
for all $x\in\U(\fs)$.
Moreover,
\[
D_k^M D_l^M=D_{kl}^M,
\qquad D_1^M=\operatorname{id}_M,
\]
because evaluation of root lattice
characters is multiplicative.
Since ordinary module homomorphisms
preserve weight spaces, the operators
$D_k^M$ are natural in $M$.

Now let $M$ be an $\mathcal A_K$-module
belonging to the algebraic realisation
of $\mathcal B^K$.
Define
\[
A_k^M=(D_k^M)^{-1}K_k,
\qquad k\in K.
\]
Since $D_k^M$ and $K_k$ implement the
same automorphism of $\U(\fs)$,
the operator $A_k^M$ commutes with
the action of $\U(\fs)$.

Furthermore, since $K$ fixes $\ft$
pointwise, each $K_k$ preserves the
ordinary weight spaces of $M$ and
hence commutes with every $D_l^M$.
As $K$ is abelian, it follows that
\[
A_k^M A_l^M=A_{kl}^M,
\qquad A_1^M=\operatorname{id}_M,
\]
and that every $A_k^M$ commutes with
the action of $\mathcal A_K$.
Thus the operators $A_k^M$ define
a representation of $K$ by
$\mathcal A_K$-module automorphisms.

For $\chi\in\widehat K$, put
\[
p_\chi^M=\frac1{|K|}
\sum_{k\in K}\chi(k)^{-1}A_k^M.
\]
By character orthogonality, these are
mutually orthogonal idempotents in
$\operatorname{End}_{\mathcal A_K}(M)$
satisfying
\[
p_\chi^M p_\eta^M
=\delta_{\chi,\eta}p_\chi^M,
\qquad
\sum_{\chi\in\widehat K}p_\chi^M
=\operatorname{id}_M.
\]
Consequently, we have a decomposition
into $\mathcal A_K$-submodules
\[
M=\bigoplus_{\chi\in\widehat K}
M^{(\chi)},
\qquad M^{(\chi)}=p_\chi^M M.
\]
On $M^{(\chi)}$, the action of $K_k$
is given by
\[
K_k|_{M^{(\chi)}}
=\chi(k)D_k^{M^{(\chi)}}.
\]

Every $\mathcal A_K$-module homomorphism
$f:M\to N$ intertwines the operators
$A_k^M$ and $A_k^N$, by the naturality
of the operators $D_k^M$ and the
$\mathcal A_K$-linearity of $f$.
Consequently,
\[
fp_\chi^M=p_\chi^Nf,
\qquad \chi\in\widehat K,
\]
so the above decomposition is functorial.

For $\chi\in\widehat K$, let
$\mathcal B_\chi$ be the full subcategory
of $\mathcal B^K$ consisting of objects
on which
\[
A_k^M=\chi(k)\operatorname{id}_M,
\qquad k\in K.
\]
There are no nonzero morphisms between
objects belonging to distinct character
subcategories, since such morphisms
must intertwine the operators $A_k^M$.
Thus
\[
\mathcal B^K\simeq
\bigoplus_{\chi\in\widehat K}\mathcal B_\chi.
\]

For each $\chi\in\widehat K$, every
object $N$ of $\mathcal B$ admits an
$\mathcal A_K$-module structure by
letting $K_k$ act as $\chi(k)D_k^N$.
The resulting module belongs to
$\mathcal B_\chi$.
By the naturality of the operators
$D_k^N$, every ordinary module
homomorphism between such objects
is $\mathcal A_K$-linear.
This construction and restriction
to $\U(\fs)$ give mutually inverse
equivalences between $\mathcal B$
and $\mathcal B_\chi$.

We thus obtain the equivalence
\eqref{eq:toral-equivariant-blocks}.
Since $\mathcal B$ is indecomposable,
the subcategories $\mathcal B_\chi$
are precisely the indecomposable
blocks of $\mathcal B^K$.

In categorical terms, the natural isomorphisms
\[
D_k:T_k\longrightarrow
\operatorname{Id}_{\mathcal B}
\]
satisfy the coherence identities
by the group law for the operators
$D_k^M$, and hence give a coherent
trivialisation of the $K$-action
on $\mathcal B$.
\end{proof}

\begin{remark}
In the setting of the intrinsic
colour highest weight theory,
let
\[
K=\theta^{-1}(T),
\]
where $\theta:H\to
\operatorname{Aut}(\fg^{\rm dec})$
is the grading character action and
$T$ is the Cartan torus of
$\operatorname{Int}(\fg^{\rm dec})$.
The preceding proposition shows
that equivariantisation by $K$
splits each ordinary BGG block
into $|K|$ character-labelled
copies.

To determine the indecomposable blocks of the
$H$-equivariant category, one must further analyse
the action of $H/K$ on the indecomposable blocks
of the $K$-equivariant category and the
equivariantisation with respect to their stabilisers.
We leave this problem for future work.
\end{remark}

\subsection{Example: the Cartan--Weyl paradigm}
Suppose that the colour Cartan subalgebra
$\fh$ is concentrated in degree zero, i.e.,
\beq\label{eq:CW-def}
\fh=\fh_0.
\eeq
In this case, the colour correspondence
identifies $\fh$ with $\fh^{\rm dec}$,
and the grading character group
$H=\wh\Gamma$ acts trivially on
$\fh^{\rm dec}$.
In particular, the ordinary root spaces
are $H$-stable and hence graded.
Thus $\fg$ satisfies the
\emph{Cartan--Weyl paradigm}
in the sense of \cite{Z26}. 
Such Lie colour algebras were classified in \cite{Z26}, 
familiar examples of which include the general and special linear 
Lie colour algebras \cite{Z25}, 
and symplectic Lie colour algebras \cite{Z26}. 

\noindent
(1).  A consequence of \eqref{eq:CW-def} is that every highest weight
$\lambda\in(\fh^{\rm dec})^*$ is fixed
by $H$, so that
\[
H_\lambda=H.
\]
The equivariant simple modules are therefore
parametrised by pairs
\[
(\lambda,\rho),
\qquad
\lambda\in(\fh^{\rm dec})^*,
\quad
\rho\in\operatorname{Irr}(H).
\]
Since $H$ is finite abelian, all such
representations $\rho$ are one dimensional.

The corresponding equivariant Verma
modules and their simple quotients are
\[
\Delta^H(\lambda,\rho)
=M(\lambda)\otimes\rho,
\qquad
L^H(\lambda,\rho)
=L(\lambda)\otimes\rho,
\]
where the ordinary modules carry their
canonical $H$-equivariant structures.

\medskip
\noindent
(2). On the intrinsic colour side,
$\U(\fh)=S(\fh)$ is a commutative
algebra concentrated in degree zero.
Hence its finite dimensional simple
graded modules are precisely the
one dimensional modules
\[
\C_\lambda\langle\gamma\rangle,
\qquad
\lambda\in\fh^*,\quad\gamma\in\Gamma.
\]
Their colour Verma modules are
\[
M_{\rm col}(\lambda,\gamma)
=
\U(\fg)\ot_{\U(\fb)}
\C_\lambda\langle\gamma\rangle,
\]
and their unique simple graded quotients
are denoted by
$L_{\rm col}(\lambda,\gamma)$.
Under the colour--equivariant
correspondence, these modules are
identified with
$
\Delta^H(\lambda,\chi_\gamma)$ {and} $
L^H(\lambda,\chi_\gamma),
$
respectively, where
$
\chi_\gamma(h)=h(\gamma).
$

Thus, when the Cartan--Weyl paradigm holds,
the classification of simple graded
highest weight  modules reduces to
ordinary highest weights together
with grading shifts. The general
orbit--stabiliser parametrisation
specialises to the pairs
$(\lambda,\chi_\gamma)$.

\medskip
\noindent
(3). Since the grading character group $H$
fixes $\fh^{\rm dec}$ pointwise,
its image in $\operatorname{Aut}(\fg^{\rm dec})$
is contained in the Cartan torus.
Thus Proposition~\ref{prop:toral-equivariantisation}
applies to the entire group $H$.
Every indecomposable block $\mathcal B$
of the ordinary BGG category gives rise
to $|\Gamma|$ indecomposable blocks
of the intrinsic colour category, each
equivalent to $\mathcal B$.

Consequently, by choosing a coherent
trivialisation on each ordinary block,
we obtain an equivalence of abelian
categories
\[
\mathcal O^{\rm col}(\fg)
\simeq
\bigoplus_{\gamma\in\Gamma}
\mathcal O(\fg^{\rm dec}).
\]
The labelling of the summands depends
on the choices of coherent
trivialisations.

\begin{corollary}[Linkage in the Cartan--Weyl paradigm]
Suppose that $\fg$ is BGG-admissible
and satisfies the Cartan--Weyl paradigm.
Let $Q$ be the root lattice of
$\fg^{\rm dec}$, and let
\[
d:Q\longrightarrow\Gamma
\]
be the group homomorphism determined
by the degrees of the ordinary root
spaces.
Then the simple graded modules
$L_{\rm col}(\lambda,\gamma)$ and
$L_{\rm col}(\mu,\eta)$ belong to the
same indecomposable block of
$\mathcal O^{\rm col}(\fg)$ if and only if
$L(\lambda)$ and $L(\mu)$ belong to
the same indecomposable block of
$\mathcal O(\fg^{\rm dec})$ and
\[
\gamma-\eta=d(\lambda-\mu).
\]
\end{corollary}

\begin{proof}
Fix an ordinary indecomposable block
$\mathcal B$ and a reference highest
weight $\lambda_0$ belonging to
$\mathcal B$.
For $\beta\in Q$ and $h\in H$, we have
\[
\beta(\theta_h)=h(d(\beta)).
\]
By the proof of
Proposition~\ref{prop:toral-equivariantisation},
the character labelling the equivariant
block containing
$L_{\rm col}(\lambda,\gamma)$
is determined by the action of
$A_h=D_h^{-1}K_h$ on its highest
weight line.
This action is given by
\[
h(\gamma)
(\lambda-\lambda_0)(\theta_h)^{-1}
=
h\bigl(\gamma-d(\lambda-\lambda_0)\bigr).
\]
Thus two simple graded modules lying
over $\mathcal B$ belong to the same
indecomposable block if and only if
\[
\gamma-d(\lambda-\lambda_0)
=
\eta-d(\mu-\lambda_0).
\]
This is equivalent to the asserted
condition.
\end{proof}

\part{Graded representation theory of Scheunert's algebra}

Scheunert's Lie colour algebra
$\mathfrak{sch}_3$ (see~\cite{Sch79})
is the $n=3$ member of the series of
$\Z_n^2$-graded BGG-admissible Lie
colour algebras $\mathfrak{sch}_n$
constructed in
Example~\ref{ex:Scheunert-series}.
In this part, we develop its graded
representation theory, making use of
the general theory established in Part~I.

\section{Finite dimensional simple graded modules for Scheunert's algebra}
\subsection{Scheunert's Lie colour algebra $\mathfrak{sch}_3$}

Put $\Gamma=\Z_3^2$ and
$\xi=\exp(2\pi i/3)$.
As in the construction of
Example~\ref{ex:Scheunert-series},
we use the normalised bicharacter
\[
\sigma:\Gamma\times\Gamma\longrightarrow\C^*,
\qquad
\sigma(\alpha,\beta)=\xi^{\alpha_1\beta_2},
\]
so that
\[
\omega(\alpha,\beta)
=\sigma(\alpha,\beta)\sigma(\beta,\alpha)^{-1}
=\xi^{\alpha_1\beta_2-\alpha_2\beta_1}.
\]

The Lie colour  algebra $\mathfrak{sch}_3$ has the homogeneous basis
\begin{equation}
\begin{aligned}
H^\alpha &\quad & \alpha &= 00, 11, 22, \\
E_+^\alpha &\quad  & \alpha &= 01, 12, 20, \\
E_-^\alpha &\quad& \alpha &= 02, 21, 10,
\end{aligned}
\end{equation}
with the following   {\bf Lie colour  brackets}
\begin{equation}
\begin{aligned}
[H^\alpha,E_\pm^\beta]
&=\pm2\sigma(\alpha,\beta)
E_\pm^{\alpha+\beta},\\
[E_+^\alpha,E_-^\beta]
&=\sigma(\alpha,\beta)H^{\alpha+\beta},\\
[H^\alpha,H^\beta]
&=[E_+^\alpha,E_+^\beta]
=[E_-^\alpha,E_-^\beta]=0.
\end{aligned}
\end{equation}
The remaining brackets are determined
by colour skew-symmetry.

In terms of the construction in
Example~\ref{ex:Scheunert-series},
these homogeneous generators correspond to
\[
H^{jj}=h\otimes z^j,\qquad
E_+^{j,j+1}=e\otimes z^j,\qquad
E_-^{j,j-1}=f\otimes z^j,
\]
with all indices taken modulo $3$.

The triple $E_+^{\alpha}, E_-^{-\alpha}, H^{00}$, for each $\alpha=01, 12, 20$, spans an $\fsl_2$ subalgebra. 
Note that $\omega(\alpha, -\alpha)= 1$ for all $\alpha$. 
For $\alpha = 01, 20$, we also have $\sigma(\alpha, -\alpha)= 1$. Hence $E_+^{\alpha}, E_-^{-\alpha}, H^{00}$ in  each of these two cases correspond to the standard generators of $\fsl_2$. However, for $\alpha=12$, we have $\sigma(12,21)=\xi$. Thus by setting $E=\xi^2  E_+^{12}$, $F= E_-^{21}$ and $H=H^{00}$,  
we again obtain the standard generators of $\fsl_2$.

\medskip

{\bf We denote Scheunert's Lie colour algebra $\mathfrak{sch}_3$ by $\fg$}.  

It  has the following graded subalgebras,
\beq
\fh = \C H^{00} +\C H^{11} + \C H^{22}, \\
\fn_+=\C E_+^{01} +\C E_+^{12} + \C E_+^{20}, \\
\fn_-=\C E_-^{10} +\C E_-^{21} + \C E_-^{02}, 
\eeq
which give the
BGG-compatible triangular decomposition
\[
\fg=\fn_-\oplus\fh\oplus\fn_+
\]
furnished by
Proposition~\ref{prop:generalised-Scheunert}.
We put $\fb=\fh\oplus\fn_+$.

Although $\fg$ is BGG-admissible,
it does not satisfy the Cartan--Weyl
paradigm in the sense of \cite{Z26}.
Indeed, the degree zero component
$\fg_0=\C H^{00}$ is one dimensional,
whereas the decolouration
$\fg^{\rm dec}\cong\fsl_2^{\oplus3}$
has rank three.
Thus $\fg$ cannot admit a Cartan
subalgebra concentrated in degree zero.

We regard $\fg$ as embedded canonically
in its universal enveloping colour algebra
$\U(\fg)$. The defining relations are
\begin{align}
H^\alpha H^\beta
-\omega(\alpha,\beta)H^\beta H^\alpha
&=0,\\
H^\alpha E_\pm^\beta
-\omega(\alpha,\beta)E_\pm^\beta H^\alpha
&=\pm2\sigma(\alpha,\beta)E_\pm^{\alpha+\beta},\\
E_+^\alpha E_-^\beta
-\omega(\alpha,\beta)E_-^\beta E_+^\alpha
&=\sigma(\alpha,\beta)H^{\alpha+\beta},\\
E_+^\alpha E_+^\beta
-\omega(\alpha,\beta)E_+^\beta E_+^\alpha
&=0,\\
E_-^\alpha E_-^\beta
-\omega(\alpha,\beta)E_-^\beta E_-^\alpha
&=0.
\end{align}
Note that $\omega((i i), (j j)) =1$ for all $i, j\in\Z_3$. Thus 
\begin{align}\label{eq:HH}
H^\alpha H^\beta - H^\beta H^\alpha=0. 
\end{align}

We now give an explicit realisation of the
decolouration of $\fg$ in the common smash
product algebra
\[
\CA=\U(\fg)\rtimes\C[\wh\Gamma]
=\U(\fg^{\rm dec})\rtimes\C[\wh\Gamma].
\]
Let $\chi_1,\chi_2$ be the characters
defined by $\chi_i(\alpha)=\xi^{\alpha_i}$,
and denote the corresponding generators
of $\wh\Gamma$ by $K_1,K_2$.
For $\alpha\in\Gamma$, we have
\[
K_{\sigma_\alpha}=K_2^{\alpha_1},
\qquad
K_{\sigma_\alpha}X_\beta
K_{\sigma_\alpha}^{-1}
=\sigma(\alpha,\beta)X_\beta.
\]
The decoloured generators are
\[
\wh H^\alpha=H^\alpha K_{\sigma_\alpha}^{-1},
\qquad
\wh E_\pm^\alpha
=E_\pm^\alpha K_{\sigma_\alpha}^{-1}.
\]
By the colour correspondence, they satisfy
the ordinary Lie algebra relations
\begin{equation}\label{eq:decoloured-relations}
\begin{aligned}
[\wh H^\alpha,\wh E_\pm^\beta]_0
&=\pm2\wh E_\pm^{\alpha+\beta},\\
[\wh E_+^\alpha,\wh E_-^\beta]_0
&=\wh H^{\alpha+\beta},\\
[\wh H^\alpha,\wh H^\beta]_0
&=[\wh E_+^\alpha,\wh E_+^\beta]_0
=[\wh E_-^\alpha,\wh E_-^\beta]_0=0.
\end{aligned}
\end{equation}

By Proposition~\ref{prop:generalised-Scheunert},
we have
\[
\fg^{\rm dec}\cong\mathfrak{sl}_2^{\oplus3}.
\]
Explicitly, the Fourier generators
\begin{equation}\label{eq:fourier-sl2}
\begin{aligned}
h_r&=\frac13\sum_{j=0}^2
\xi^{-rj}\wh H^{jj},\\
e_r&=\frac13\sum_{j=0}^2
\xi^{-rj}\wh E_+^{j\,j+1},\\
f_r&=\frac13\sum_{j=0}^2
\xi^{-rj}\wh E_-^{j\,j+2},
\qquad r\in\Z_3,
\end{aligned}
\end{equation}
satisfy
\begin{equation}\label{eq:three-sl2-relations}
\begin{aligned}
[h_r,h_s]_0&=0,&
[h_r,e_s]_0&=2\delta_{rs}e_s,&
[h_r,f_s]_0&=-2\delta_{rs}f_s,\\
[e_r,f_s]_0&=\delta_{rs}h_r,&
[e_r,e_s]_0&=0,&
[f_r,f_s]_0&=0.
\end{aligned}
\end{equation}
The inverse Fourier transformation is
\[
\wh H^{jj}=\sum_{r=0}^2\xi^{rj}h_r,\qquad
\wh E_+^{j\,j+1}=\sum_{r=0}^2\xi^{rj}e_r,\qquad
\wh E_-^{j\,j+2}=\sum_{r=0}^2\xi^{rj}f_r.
\]
Thus the triples $(h_r,e_r,f_r)$ generate
the three mutually commuting simple ideals
of $\fg^{\rm dec}$.
Note that the Fourier basis is not
homogeneous for the original $\Gamma$-grading.
We have 
\[
\fh^{\rm dec}=\bigoplus_{i=0}^2 \C h_i, \quad \fn_+^{\rm dec}=\bigoplus_{i=0}^2 \C e_i, \quad  \fn_-^{\rm dec}=\bigoplus_{i=0}^2 \C f_i.
\]

Write $K_{s t}\in\wh\Gamma$ for the
character determined by
\[
K_{s t}(11)=\xi^s,\qquad
K_{s t}(01)=\xi^t.
\]
Equivalently, for $\alpha=(\alpha_1,\alpha_2)$,
\[
K_{s t}(\alpha)
=\xi^{s\alpha_1+t(\alpha_2-\alpha_1)}.
\]
In particular,
\[
K_1=K_{1 0},\qquad K_2=K_{1 1}.
\]
The grading character action on the
Fourier generators is given by
\begin{align}\label{eq:sl2-cycl}
K_{s t}h_rK_{s t}^{-1}=h_{r-s},\quad 
K_{s t}e_rK_{s t}^{-1}=\xi^t e_{r-s},\quad 
K_{s t}f_rK_{s t}^{-1}=\xi^{-t}f_{r-s}.
\end{align}
All indices are taken modulo $3$.

\subsection{Simple graded Cartan modules}
\label{sec:simple-Cartan-modules}
By Theorem~\ref{thm:general-simple-graded-Borel},
every finite dimensional simple graded
$\U(\fb)$-module is annihilated by $\fn_+$.
Thus it suffices to classify the
finite dimensional simple graded
$\U(\fh)$-modules.
Put
\[
R=\U(\fh)
\cong\C[H^{00},H^{11},H^{22}],
\qquad R_0=\U(\fh)_0.
\]
We now determine $R_0$ and the
simple graded Cartan modules explicitly.

There is a natural geometric description
of $R_0$ in terms of invariants.
The grading character group
$H=\wh\Gamma$ acts on $R$ by
\[
K_{s t}(H^{00})=H^{00},\quad
K_{s t}(H^{11})=\xi^s H^{11},\quad
K_{s t}(H^{22})=\xi^{2s}H^{22}.
\]
This action factors through an effective
$\Z_3$-action, and $R_0=R^H$.
Setting
\[
x=H^{00},\qquad y=H^{11}H^{22},\qquad
z=(H^{11})^3,\qquad w=(H^{22})^3,
\]
we obtain
$
R_0\cong
\frac{\mathbb{C}[x,y,z,w]}{(y^3-zw)}.
$
Consequently,
\[
\operatorname{MaxSpec}(R_0)
\cong
\C\times Y,\qquad
Y=\{(y,z,w)\in\C^3 \mid y^3=zw\}.
\]
The surface \(Y\) is the \(A_2\) quotient singularity
\(\C^2/\mathbb{Z}_3\), and the singular locus of
$\operatorname{MaxSpec}(R_0)$ is the line
\[
Z=\{(a,0,0,0)\mid a\in\mathbb{C}\}.
\]

A maximal ideal of \(R_0\) is determined by a point
\(P=(a,d,b,c)\) satisfying \(d^3=bc\), and is given by
$
\mathfrak{m}_P=(x-a,y-d,z-b,w-c).
$
We associate to \(P\) the graded module
\[
W_P=\frac{R}{\mathfrak{m}_P R}
\cong
\frac{\mathbb{C}[H^{11},H^{22}]}
{(H^{11}H^{22}-d,(H^{11})^3-b,(H^{22})^3-c)}.
\]
The inclusion \(R_0\hookrightarrow R\) induces a finite morphism
\[
\pi:{\Spec}(R)\longrightarrow{\Spec}(R_0),
\]
given by
$
(x,u,v)\longmapsto(x,uv,u^3,v^3),
$
where \(u=H^{11}\) and \(v=H^{22}\). This is the quotient map
for the effective \(\mathbb{Z}_3\)-action, and its branch locus is
\(Z\).

If $b\ne0$, then $u$ is invertible
in $W_P$, and $v=du^{-1}$.
Consequently,
\[
W_P\cong\C[u]/(u^3-b).
\]
It has dimension $3$, and every nonzero
homogeneous element is invertible.
Thus $W_P$ is a simple graded $R$-module.
The case $c\ne0$ is analogous.

If \(b=c=0\), then \(d=0\) and
$
W_P\cong\frac{\mathbb{C}[u,v]}{(uv,u^3,v^3)}
$
has dimension \(5\). In this case \(W_P\) is not simple,
but it has the unique $1$-dimensional simple graded quotient $\ol{W}_P$ obtained
by setting \(u=v=0\), i.e.,  
\[
\ol{W}_{(a, 0, 0, 0)} = \U(\fh)/(H^{00}-a, H^{11}, H^{22}).
\]

\begin{remark}
The quotient morphism $\pi$
is not flat, since the dimensions of its
scheme theoretic fibres jump from $3$ to $5$
along the singular locus $Z$.
\end{remark}

We summarise the above discussion by the following lemma. 

\begin{lemma}\label{lem:Sch3-Cartan-simples}
With the notation above, the following hold.
\begin{enumerate}
\item
Every finite dimensional simple graded
$\U(\fh)$-module is isomorphic to a
grading shift
\[
\ol W_P\langle\gamma\rangle,
\qquad
P\in\operatorname{MaxSpec}(R_0),
\quad \gamma\in\Gamma.
\]

\item
If $P\notin Z$, then $\ol W_P=W_P$,
which has dimension $3$.
If $P\in Z$, then $\ol W_P$ is the
unique simple graded quotient of $W_P$
and has dimension $1$.

\item
Put $D=\langle11\rangle\subseteq\Gamma$, the subgroup generated by $11$.
The degree-shift stabiliser is given by
\[
\Gamma_{\fm_P}
=
\begin{cases}
D,&P\notin Z,\\
\{00\},&P\in Z.
\end{cases}
\]
Consequently, the isomorphism classes
of finite dimensional simple graded
$\U(\fh)$-modules are parametrised by
\[
\bigl((\operatorname{MaxSpec}(R_0)
\setminus Z)\times(\Gamma/D)\bigr)
\sqcup
(Z\times\Gamma).
\]
\end{enumerate}
\end{lemma}

\begin{proof}
The first two assertions follow from
Theorem~\ref{thm:general-simple-graded-Cartan}
and the above description of the fibres.
For the last assertion, observe that
\[
\operatorname{Supp}_\Gamma\ol W_P
=
\begin{cases}
D,&P\notin Z,\\
\{00\},&P\in Z.
\end{cases}
\]
The result follows from the equality
of the support of $\ol W_P$ with its
degree-shift stabiliser established
in Remark~\ref{rem:graded-Cartan-homogeneous-dimensions}.
\end{proof}

Thus the geometry of the invariant ring
stratifies the family of fibre algebras
$W_P$, while the classification of finite
dimensional simple graded modules requires
determining the simple graded quotients
of these scheme theoretic fibres.

Let us describe explicit bases for the simple modules \(\ol{W}_P\)
for all $P\in \operatorname{MaxSpec}(R_0)$.

Since $\U(\fh)$ is commutative in the
present case, $\ol W_P$ is a quotient
algebra of $\U(\fh)$, and the action
of $\U(\fh)$ is given by multiplication
in $\ol W_P$.
Explicitly,  
we denote by $\ol{q}$ the image in \(\ol{W}_P\) of $q\in \U(\fh)$. 
Then for all $\ol{v}\in \ol{W}_P$, we have $q\cdot\ol{v}= \ol{q}\, \ol{v}$. 

\begin{lemma}\label{lem:h-mod}
The simple graded $\U(\fh)$-modules
$\ol W_P$ can be explicitly described
as follows. In all cases, $\ol H^{00}=a$.
\begin{enumerate}
\item  Assume $P=(a, 0, 0, 0)$. Then $\ol{H}^{00}=a$ and $\ol{H}^{11}=\ol{H}^{22}=0$, thus $\ol{W}_P=\C$.

\item Assume $P=(a, 0, b, 0)$ with $b\ne 0$. Then $\ol{H}^{22}=0$. A basis of 
$\ol{W}_P$ is given by $1, \ol{H}^{11}, \Big(\ol{H}^{11}\Big)^2$, with $\Big(\ol{H}^{11}\Big)^3=b$.

\item Assume $P=(a, 0, 0, c)$ with $c\ne 0$. Then $\ol{H}^{00}=a$ and $\ol{H}^{11}=0$. A basis of 
$\ol{W}_P$ is given by $1, \ol{H}^{22}, \Big(\ol{H}^{22}\Big)^2$ with $\Big(\ol{H}^{22}\Big)^3=c$.

\item  Assume that $P=(a, d, b, c)$ with $d^3 =b c \ne 0$. Then $\ol{H}^{00}=a$, and 
$\ol{W}_P$ has the basis $1, \ol{H}^{11}, \ol{H}^{22}$ with 
\begin{align*}
&\Big(\ol{H}^{11}\Big)^3=b, \quad  \Big(\ol{H}^{22}\Big)^3=c,  \quad \ol{H}^{11} \ol{H}^{22}=d, \\
&\Big(\ol{H}^{2 2}\Big)^2=\frac{c} d \ol{H}^{1 1}, \quad   \Big(\ol{H}^{1 1}\Big)^2=\frac{d^2}c \ol{H}^{2 2}.
\end{align*}
The basis elements are homogeneous of degrees $(00), (11), (22)$ respectively.  
\end{enumerate}
\end{lemma}

For each $P\in  \operatorname{MaxSpec}(R_0)$, let
\[
V(P)=\U(\fg)\ot_{\U(\fb)}\ol W_P
\]
be the colour Verma module induced
from $\ol W_P$, regarded as a
$\U(\fb)$-module with trivial
$\fn_+$-action, and denote its unique
simple graded quotient by $L(P)$.
The existence and uniqueness of $L(P)$
follow from
Theorem~\ref{thm:general-colour-Verma-quotient}.

By the general intrinsic classification,
all simple objects of the colour category
$\mathcal O$ are obtained from the modules
$L(P)$ by degree shifts, with the same
degree shift identifications as for
the inducing modules $\ol W_P$.

\subsection{Finite dimensional 
irreducible graded representations}
We now determine the finite dimensional $L(P)$. 

We write an ordinary weight $\lambda\in (\fh^{\rm dec})^*$ as $\lambda=(m_0, m_1, m_2)$ with  
$
m_r = \lambda(h_r). 
$
Thus a weight is $H$-invariant if an only if $m_0=m_1=m_2$.

We have the following result. 
\begin{theorem}\label{thm:fd}
Given $P=(a,d,b,c)\in \operatorname{MaxSpec}(R_0)$, choose $\mu,\nu\in\C$ satisfying
\beq\label{eq:corrected-fibre}
\mu^3=b,\
\nu^3=c,\
\mu\nu=\xi d,
\eeq
and define
\beq\label{eq:ordinary-highest weights}
m_r=\frac13
\left(a+\xi^{-r}\mu+\xi^r\nu\right),
\qquad r=0,1,2.
\eeq
Then $L(P)$ is finite dimensional if and only if
\[
m_0,m_1,m_2\in\Z_{\geq0}.
\]
%
When this condition holds,
\[
\begin{aligned}
\text{if $P$ is nonsingular}, \quad 
& (m_0, m_1, m_2)\not\in\{t(1, 1, 1)\mid t\in\C \}, \\
&\dim L(P) =3(m_0+1)(m_1+1)(m_2+1), \\
\text{if $P$ is singular}, \quad 
&m_0=m_1=m_2= m,  \ a=3m, \\
&\dim L(P) =(m+1)^3. 
\end{aligned}
\]
\end{theorem}

\begin{remark}
Different compatible choices of
$\mu$ and $\nu$ cyclically permute
the three numbers $m_0,m_1,m_2$.
Hence the finite dimensionality
criterion and the dimension formulas
are independent of these choices.
\end{remark}

\begin{remark}
The intrinsic parameters
are recovered from the ordinary highest
weights by the inverse Fourier transformation
\[
a=\sum_{r=0}^2m_r,\qquad
\mu=\sum_{r=0}^2\xi^r m_r,\qquad
\nu=\sum_{r=0}^2\xi^{-r}m_r,
\]
together with
$
d=\xi^{-1}\mu\nu,
$
$b=\mu^3$ 
and
$c=\nu^3.$
These expressions for the intrinsic
parameters are invariant under cyclic
permutation of the ordinary highest
weight coordinates.
\end{remark}

\begin{proof}[Proof of Theorem \ref{thm:fd}]
The proof  is a detailed verification of Corollary \ref{cor:fd-colour-simples} 
in the present case.  

We first determine the ordinary highest
weights associated with the simple graded
Cartan module $\ol W_P$.

Suppose that $P$ is nonsingular, so that
$(b,c)\ne(0,0)$ and $\ol W_P=W_P$ is
three dimensional.

Put $u=\ol H^{11}$ and $w=\ol H^{22}$,
and denote by $U$ and $T$ the operators
representing $\wh H^{11}$ and
$\wh H^{22}$, respectively.
On homogeneous elements
$q_\gamma\in\ol W_P$ of degree
$\gamma=(\gamma_1,\gamma_2)$,
\begin{equation}\label{eq:twisted-Cartan-action}
Uq_\gamma=\xi^{-\gamma_2}u q_\gamma,
\qquad
Tq_\gamma=\xi^{-2\gamma_2}w q_\gamma.
\end{equation}
Using $uw=d$, $u^3=b$ and $w^3=c$,
we obtain
\begin{equation}\label{eq:twisted-Cartan-invariants}
UT=TU=\xi d\,\id,\qquad
U^3=b\,\id,\qquad T^3=c\,\id.
\end{equation}

Suppose first that $b\ne0$.
In the homogeneous basis $1,u,u^2$,
the matrices of $U$ and $T$ are
\[
U=\begin{pmatrix}
0&0&\xi b\\
1&0&0\\
0&\xi^2&0
\end{pmatrix},
\qquad
T=\begin{pmatrix}
0&\xi d&0\\
0&0&\xi^2d\\
d/b&0&0
\end{pmatrix}.
\]
In this case,  $\mu\ne 0$ and $\nu=\xi d/\mu$.
For $j\in\Z_3$, define
\begin{equation}\label{eq:Cartan-eigenvectors}
v_j=1+\xi^{-j}\mu^{-1}u
+\xi^{2-2j}\mu^{-2}u^2.
\end{equation}

If $b=0$, then $c\ne0$ and $d=0$, thus $\nu\ne 0$ and $\mu=0$.
In the homogeneous basis $1,w,w^2$,
we have 
\[
U=0, \qquad 
T=\begin{pmatrix}
0&0&\xi c\\
1&0&0\\
0&\xi^2&0
\end{pmatrix}.
\]
In this case, we set
\beq\label{eq:Cartan-eigenvectors-1}
v_j=1+\xi^j\nu^{-1}w
+\xi^{2+2j}\nu^{-2}w^2. 
\eeq

In both cases, the three vectors $v_j$ form a basis
of $\ol W_P$ as an ordinary vector space, 
but are not homogeneous for
the $\Gamma$-grading. They satisfy the relations
\begin{equation}\label{eq:twisted-eigenvalues}
Uv_j=\xi^j\mu v_j,\qquad
Tv_j=\xi^{-j}\nu v_j.
\end{equation}
By \eqref{eq:fourier-sl2}, the Fourier
Cartan operators act by
$
h_r=\frac13(a\,\id+\xi^{-r}U+\xi^rT).
$
Consequently,
\begin{equation}\label{eq:Cartan-wts}
h_rv_j=m_{r-j}v_j,\qquad r,j\in\Z_3.
\end{equation}
Thus the ordinary highest weights of $v_j$ are 
\[
\lambda_j=(m_{-j},m_{1-j},m_{2-j}).
\]

Since $\fn_+^{\rm dec}$ annihilates
$\ol W_P$, restriction to
$\U(\fb^{\rm dec})$ gives the ordinary
module decomposition
\begin{equation}\label{eq:Borel-decomposition}
\ol W_P=\bigoplus_{j=0}^2\C v_j
\end{equation}
into one dimensional
$\fb^{\rm dec}$-modules of highest weights $\lambda_j$. 
Moreover, the grading character action
is given by
\begin{equation}\label{eq:v-cycl}
K_{s t}v_j=v_{j-s},
\qquad s,t,j\in\Z_3.
\end{equation}

Since $P$ is nonsingular, at least
one of $\mu,\nu$ is nonzero.
By the inverse Fourier transformation,
the three numbers $m_0,m_1,m_2$ cannot
all be equal.
Hence the three cyclically permuted
weights $\lambda_j$ are distinct and,
by \eqref{eq:v-cycl}, form a single
$H$-orbit.

By Corollary~\ref{cor:colour-highest weight-realisations},
the ordinary realisations of $V(P)$
and $L(P)$ are therefore
\[
\mathscr F V(P)
\cong\bigoplus_{j=0}^2 M(\lambda_j),
\qquad
\mathscr F L(P)
\cong\bigoplus_{j=0}^2
L^{\rm dec}(\lambda_j), 
\]
where $M(\lambda_j)$  and 
$L^{\rm dec}(\lambda_j)$ are respectively the Verma module  
for $\fsl_2^{\oplus 3}$ and its simple quotient. 
It follows from
Corollary~\ref{cor:fd-colour-simples}
that $L(P)$ is finite dimensional
if and only if
\[
m_0,m_1,m_2\in\Z_{\geq0}.
\]
When this condition holds, the ordinary
simple modules $L^{\rm dec}(\lambda_j)$
are external tensor products of the
three finite dimensional simple
$\fsl_2$-modules of the corresponding
highest weights. Hence
\[
\dim L(P)=3(m_0+1)(m_1+1)(m_2+1).
\]

Now suppose that $P=(a,0,0,0)$ is
singular. The simple graded inducing
module $\ol W_P$ is one dimensional,
and the Fourier Cartan operators $h_r$
all act on it by $a/3$.
The corresponding ordinary highest
weight is therefore
\[
\lambda=(a/3,a/3,a/3),
\]
which is $H$-invariant.
By Corollary~\ref{cor:colour-highest weight-realisations},
we have
\[
\mathscr F V(P)\cong M(\lambda),
\qquad
\mathscr F L(P)\cong L^{\rm dec}(\lambda).
\]
It follows from
Corollary~\ref{cor:fd-colour-simples}
that $L(P)$ is finite dimensional if
and only if $a=3m$ for some
$m\in\Z_{\geq0}$.
In this case,
\[
\dim L(P)=(m+1)^3.
\]
This completes the proof.
\end{proof}

\begin{remark}
In accordance with the colour Weyl dimension
formula \eqref{eq:colour-Weyl-dimension},
the dimension formulas in Theorem~\ref{thm:fd}
can be expressed uniformly as
\[
\frac{\dim L(P)}{\dim\ol W_P}
=
\prod_{r=0}^2(m_r+1).
\]
\end{remark}

\begin{remark}
The orbit--stabiliser parameters of $L(P)$
are $(H\lambda,\mathbf{1})$, where
 $\mathbf{1}$ is the trivial character of $H_\lambda$
and $\lambda=(m_0,m_1,m_2)$.
Explicitly,
\[
H_\lambda=
\begin{cases}
\{K_{0t}\mid t\in\Z_3\},&P\notin Z,\\
H,&P\in Z.
\end{cases}
\]
The shifted module $L(P)\langle\gamma\rangle$,
where $\gamma=(\gamma_1,\gamma_2)$,
corresponds to
$(H\lambda,\chi_\gamma|_{H_\lambda})$,
with
\[
\chi_\gamma(K_{st})
=
\xi^{s\gamma_1+t(\gamma_2-\gamma_1)}.
\]
In particular, for $P\notin Z$,
the stabiliser character depends only on
$\gamma_2-\gamma_1\in\Z_3$, in agreement
with the intrinsic parametrisation by
$\Gamma/D$.
\end{remark}

\section{Submodules of colour Verma modules}
\label{subsec:colour-Verma-submodules}

We study the graded $\U(\fg)$-submodules of
\[
V(P)=\U(\fg)\ot_{\U(\fb)}\ol W_P
\]
for $P=(a,d,b,c)\in \operatorname{MaxSpec}(R_0)$, where $d^3=bc.$

By the colour correspondence, $V(P)$
is naturally a module for the common
smash product algebra $\CA$.
We use the Fourier generators
$h_r,e_r,f_r$ of \eqref{eq:fourier-sl2}
and the grading character action
\eqref{eq:sl2-cycl}.

We write $\operatorname{Sub}_\Gamma V(P)$
for the lattice of graded
$\U(\fg)$-submodules. We also write
$\operatorname{Sub}_{\U(\fg^{\rm dec})}(V(P))$
for the lattice of ordinary decoloured
submodules, and denote by
$\operatorname{Sub}_{\U(\fg^{\rm dec})}(V(P))^H$
its sublattice of $H$-stable submodules.

\begin{lemma}\label{lem:graded-character-invariance}
A $\U(\fg^{\rm dec})$-submodule $N\subseteq V(P)$ is a graded
$\U(\fg)$-submodule if and only if
\[
 K_\chi N=N\qquad(\chi\in\wh\Gamma).
\]
Consequently,
$
 \operatorname{Sub}_\Gamma V(P)
 =\operatorname{Sub}_{\U(\fg^{\rm dec})}(V(P))^{\wh\Gamma}.
$
\end{lemma}
\begin{proof}
By the colour correspondence, the original and decoloured actions
are restrictions of one $\mathcal A$-action.  Hence a subspace is
stable under $\U(\fg)$ and every $K_\chi$ precisely when it is
stable under $\U(\fg^{\rm dec})$ and every $K_\chi$.
Since $\Gamma$ is finite abelian, invariance under all $K_\chi$
is equivalent to being a direct sum of homogeneous components.
\end{proof}

\subsection{The singular inducing module case}
In this case, we shall need information on ordinary Verma modules for the Lie algebra
$\mathfrak{sl}_2^{\oplus3}$. 

\subsubsection{Ordinary Verma submodules}

Let $M(\lambda)$ be the ordinary Verma module for
$\fg^{\rm dec}\cong\mathfrak{sl}_2^{\oplus3}$, with highest weight
$\lambda=(\lambda_0,\lambda_1,\lambda_2)$ and highest weight
vector $v_\lambda$.  Put
\[
 I(\lambda)=\{r\in\Z_3\mid \lambda_r\in\Z_{\geq0}\},\qquad
 q_r=\lambda_r+1\quad(r\in I(\lambda)).
\]
For $S\subseteq I(\lambda)$, set
\begin{equation}\label{eq:ordinary-Verma-submodules}
 M_S=\U(\fg^{\rm dec})\left(\prod_{r\in S}f_r^{q_r}\right)v_\lambda,
 \qquad M_\varnothing=M(\lambda).
\end{equation}
The commuting negative generators give
\begin{equation}\label{eq:Verma-intersections}
 M_S\cap M_T=M_{S\cup T}.
\end{equation}
Every ordinary submodule is a sum of such $M_S$.  More precisely,
submodules correspond to upward-closed subsets of the Boolean
poset $2^{I(\lambda)}$: an upward-closed family $\mathscr S$
corresponds to $\sum_{S\in\mathscr S}M_S$.  Thus the numbers of
ordinary submodules, including zero and the whole module, are
\[
\begin{array}{c|cccc}
 |I(\lambda)|&0&1&2&3\\\hline
 \#\operatorname{Sub}M(\lambda)&2&3&6&20.
\end{array}
\]
Indeed, every weight space of $M(\lambda)$
is one dimensional, spanned by a PBW
monomial
$
v_{\mathbf k}
=\prod_{r=0}^2 f_r^{k_r}v_\lambda.
$
Put
\[
S(\mathbf k)=
\{r\in I(\lambda)\mid k_r\geq q_r\}.
\]
By the ordinary $\fsl_2$ action,
successive applications of the raising
operators reduce $v_{\mathbf k}$ to
a nonzero multiple of
$\prod_{r\in S(\mathbf k)}f_r^{q_r}v_\lambda$.
Conversely, $v_{\mathbf k}$ is obtained
from this vector by applying negative
root operators.
Thus
\[
\U(\fg^{\rm dec})v_{\mathbf k}
=M_{S(\mathbf k)}.
\]
Since every ordinary submodule is a sum
of weight spaces, every submodule is
a sum of distinguished submodules $M_S$.
Moreover, for an upward-closed family
$\mathscr S$, the PBW monomial
$v_{\mathbf k}$ belongs to
$\sum_{S\in\mathscr S}M_S$ if and only if
$S(\mathbf k)\in\mathscr S$.
Thus the family $\mathscr S$ is uniquely
determined by the corresponding submodule,
and the asserted lattice description
follows.

\subsubsection{The singular inducing module}
We now consider submodules of $V(P)$ for singular $P=(a,0,0,0)$. 
Let $v$ be its homogeneous inducing vector
of degree $00$.  Then $e_rv=0$ and $h_rv=(a/3)v$ for all $r$.
Thus, under the action of the Fourier triples on the original
colour Verma module,
\[
 V(P)\cong M(a/3,a/3,a/3)
\]
as an ordinary $\fg^{\rm dec}$-module.
If $a/3\notin\Z_{\geq0}$, it is simple.
If $a=3n$, put $q=n+1$ and, for $S\subseteq\Z_3$, define
\[
 M_S=\U(\fg^{\rm dec})\left(\prod_{r\in S}f_r^q\right)v.
\]
Formula \eqref{eq:sl2-cycl} and
$K_\chi v=v$ imply
\begin{equation}\label{eq:singular-orbit-transport}
K_{s t}M_S=M_{S-s},
\qquad
S-s=\{r-s\mid r\in S\}.
\end{equation}
The $\wh\Gamma$-stable upward-closed families in $2^{\Z_3}$ (the power set of $\Z_3$)
are exactly the five cyclically invariant families.  Set
\[
\begin{aligned}
 R_1&=M_{\{0\}}+M_{\{1\}}+M_{\{2\}},\\
 R_2&=M_{\{0,1\}}+M_{\{1,2\}}+M_{\{2,0\}},\\
 R_3&=M_{\{0,1,2\}}.
\end{aligned}
\]
\begin{proposition}\label{prop:singular-smash-lattice}
If $a/3\notin\Z_{\geq0}$, the module $V(a,0,0,0)$ is graded simple.
If $a=3n$, $n\in\Z_{\geq0}$, its complete graded submodule
lattice is the five-element chain
\begin{equation}\label{eq:singular-Verma-chain}
 0\subsetneq R_3\subsetneq R_2\subsetneq R_1
 \subsetneq V(3n,0,0,0).
\end{equation}
\end{proposition}
\begin{proof}
If $a/3\notin\Z_{\geq0}$, the ordinary
Verma module is simple, and hence
$V(P)$ is graded simple.

Suppose that $a=3n$ with $n\in\Z_{\geq0}$.
By \eqref{eq:singular-orbit-transport}
and Lemma~\ref{lem:graded-character-invariance},
graded submodules correspond precisely
to cyclically invariant upward closed
families in $2^{\Z_3}$.
Since the cyclic group acts transitively
on subsets of each fixed cardinality,
there are exactly five such families,
giving the displayed chain.
\end{proof}

\subsection{The nonsingular inducing module case}
\subsubsection{Orbit transport}

Suppose $(b,c)\ne(0,0)$.
Retain the parameters $\mu,\nu,m_r$
and the simultaneous Cartan eigenvectors
$v_j$ from the proof of
Theorem~\ref{thm:fd}.

By \eqref{eq:Cartan-wts} and
\eqref{eq:v-cycl},
\[
h_rv_j=m_{r-j}v_j,
\qquad
K_{s t}v_j=v_{j-s}.
\]
These formulas are compatible with
the conjugation action
\eqref{eq:sl2-cycl}.
Thus the grading character group
transports the entire ordinary
$\fsl_2^{\oplus3}$ highest weight 
structure.

Put $M_j=\U(\fg^{\rm dec})v_j$ and
$\lambda_j=(m_{-j},m_{1-j},m_{2-j})$.  By induction and PBW,
\begin{equation}\label{eq:three-Verma-decomposition}
 V(P)=M_0\oplus M_1\oplus M_2,
 \qquad M_j\cong M(\lambda_j)
\end{equation}
as ordinary $\fg^{\rm dec}$-modules.  This is not a
decomposition into graded colour submodules.  Rather,
\begin{equation}\label{eq:Mj-character-transport}
 K_\chi M_j=M_{j-s}.
\end{equation}

Let $I_j=I(\lambda_j)$, then $I_j=I_0+j$.
Since $I_{j-s}=I_j-s$, for every
$S\subseteq I_j$ we have
$S-s\subseteq I_{j-s}$.
For $S\subseteq I_j$, define
\begin{equation}\label{eq:MjS-def}
 z_{j,S}=\left(\prod_{r\in S}f_r^{m_{r-j}+1}\right)v_j,
 \qquad M_{j,S}=\U(\fg^{\rm dec})z_{j,S}.
\end{equation}
The grading character action then gives
\begin{equation}\label{eq:MjS-character-transport}
 K_\chi z_{j,S}=c_{\chi,j,S}z_{j-s,S-s},\qquad
 K_\chi M_{j,S}=M_{j-s,S-s},
\end{equation}
where, for $\chi=\chi_{s,t}$,
\[
c_{\chi,j,S}
=\xi^{-t\sum_{r\in S}(m_{r-j}+1)}.
\]
The equality of exponents follows from
$m_{r-j}=m_{(r-s)-(j-s)}$.

The stabiliser of each $\lambda_j$
in $H$ is
\[
K=\{\chi\in H\mid \chi(11)=1\}
=\{\chi_{0,t}\mid t\in\Z_3\}.
\]
Since $K$ fixes $v_j$ and scales each
negative root generator $f_r$,
it preserves every ordinary weight
space of $M_j$.
These weight spaces are one dimensional,
so every ordinary submodule of $M_j$
is $K$-stable.

\begin{lemma}\label{lem:orbit-sums}
For every ordinary $\fg^{\rm dec}$-submodule $N$ of $V(P)$,
\[
 \langle N\rangle_{\wh\Gamma}
 :=\sum_{\chi\in\wh\Gamma}K_\chi N
\]
is a graded colour submodule.  Conversely, every graded colour
submodule is such an orbit sum.  
\end{lemma}
\begin{proof}
The sum is stable under $\U(\fg^{\rm dec})$ by the
intertwining identities and stable under $\wh\Gamma$ by
construction.  Conversely, for a graded submodule $N$ its orbit
sum is $N$ itself.
\end{proof}

\begin{remark}
Lemma \ref{lem:orbit-sums} does not
imply that every graded submodule is an orbit sum of one of the
\emph{distinguished} submodules $M_{j,S}$.
\end{remark}

\subsubsection{Distinct central characters}

The ordinary central character of $M(\lambda)$ is determined by
$((\lambda_0+1)^2,(\lambda_1+1)^2,(\lambda_2+1)^2)$.
Suppose the three $M_j$ have pairwise distinct central characters.
Then every ordinary submodule of $V(P)$ decomposes along the
three central character summands.  In view of
\eqref{eq:Mj-character-transport}, a graded submodule is uniquely
determined by its intersection with $M_0$.

\begin{proposition}\label{prop:distinct-central-lattice}
Under the distinct-central character hypothesis,
\[
 \operatorname{Sub}_\Gamma V(P)
 \cong\operatorname{Sub}M(\lambda_0).
\]
If $I(P)=\{r\mid m_r\in\Z_{\geq0}\}$, the lattice is that of
upward-closed subsets of $2^{I(P)}$ and has, respectively,
$2,3,6,20$ elements as $|I(P)|=0,1,2,3$.
\end{proposition}
\begin{proof}
Since the three ordinary Verma summands
have pairwise distinct central characters,
the Chinese remainder theorem for the
centre of $\U(\fg^{\rm dec})$ gives
central elements acting on $V(P)$ as
the projections onto the summands $M_j$.
These projections preserve every
ordinary submodule $N$, and hence
\[
N=\bigoplus_{j=0}^2(N\cap M_j).
\]

By \eqref{eq:Mj-character-transport},
an $H$-stable submodule $N$ is uniquely
determined by $N\cap M_0$.
Conversely, since every ordinary
submodule $A$ of $M_0$ is $K$-stable,
the direct sum
\[
\bigoplus_{j=0}^2 K_{-j,0}A
\]
is an $H$-stable ordinary submodule,
and hence a graded colour submodule.

These two constructions are mutually
inverse and preserve inclusions.
The asserted lattice isomorphism follows,
and the enumeration follows from the
ordinary Verma submodule lattice.
\end{proof}

In particular, if all three $m_r$ are nonnegative integers and
$P$ is nonsingular, the three central characters are distinct:
equality of the squared positive integers $(m_r+1)^2$ forces
$m_0=m_1=m_2$, which would give $b=c=d=0$.
Thus the twenty-element result in this case has no exceptional
qualification.

\subsubsection{Coincident central characters}
Since the three ordinary central
characters are cyclic permutations
of one another, they are either
pairwise distinct or all equal.

For nonsingular $P$, the three central characters coincide
precisely when
\begin{equation}\label{eq:exceptional-central character}
 (m_0+1)^2=(m_1+1)^2=(m_2+1)^2.
\end{equation}
Up to cyclic permutation, the nonsingular weights then have the
forms $(t,t,-t-2)$ or $(t,-t-2,-t-2)$.
If none of the $m_r$ belongs to $\Z_{\geq0}$, the ordinary
Verma summands are simple and their direct sum is graded simple.
The remaining reducible cases, up to cyclic permutation, are
\begin{equation}\label{eq:exceptional-weights}
 \text{Type A: }(n,n,-n-2),\qquad
 \text{Type B: }(n,-n-2,-n-2),\quad n\in\Z_{\geq0}.
\end{equation}
Here orbit transport \eqref{eq:MjS-character-transport} remains
valid.  What fails is the central character argument forcing
arbitrary ordinary submodules to split among the $M_j$.
Indeed, isomorphic lower Verma submodules can occur in different
$M_j$, allowing diagonal embeddings.

\subsubsection*{Type B}

Let $q=n+1$ and choose the cyclic indexing
\begin{align*}
&\lambda_0=(n,-n-2,-n-2),\\
&\lambda_1=(-n-2,n,-n-2),\\
&\lambda_2=(-n-2,-n-2,n).
\end{align*}
Each ordinary Verma summand $M_j$ contains
a unique nonzero proper ordinary submodule
\[
B_j=\U(\fg^{\rm dec})z_j,
\qquad z_j=f_j^qv_j.
\]
The singular vectors $z_j$ have the common
highest weight
\[
\beta=(-n-2,-n-2,-n-2).
\]
Thus the three $B_j$ are isomorphic to the
simple ordinary Verma module $B=M(\beta)$.

Put
\[
B_{\rm tot}=B_0\oplus B_1\oplus B_2,
\qquad
E_\beta=\bigoplus_{j=0}^2\C z_j.
\]
By \eqref{eq:MjS-character-transport},
the grading character action on the
singular generators is given by
\[
K_{s t}z_j=\xi^{-tq}z_{j-s}.
\]
In particular, the singular-weight space
$E_\beta$ is $H$-stable.
For $r\in\Z_3$, put
\[
d_r=\sum_{j=0}^2\xi^{rj}z_j,
\qquad D_r=\C d_r.
\]
Since
$
K_{s t}d_r=\xi^{rs-tq}d_r,
$
that is, 
$d_r$ is homogeneous of degree
$(r,r-q)\in\Gamma$, and $D_r$ affords the
character $\chi_{(r,r-q)}$ of $H$.
We have the decomposition of $E_\beta$ into three distinct character lines. 
\[
E_\beta=D_0\oplus D_1\oplus D_2
\]

\begin{proposition}\label{prop:typeB-lattice}
The proper graded submodules in Type B
are precisely the eight submodules
\[
N_S=\U(\fg^{\rm dec})
\left(\bigoplus_{r\in S}D_r\right),
\qquad S\subseteq\Z_3.
\]
They form a Boolean lattice, with
$N_\varnothing=0$ and
$N_{\Z_3}=B_{\rm tot}$.
Together with $V(P)$, they form the
complete nine element graded submodule
lattice of $V(P)$.
\end{proposition}

\begin{proof}
The ordinary submodule $B_{\rm tot}$
is $H$-stable and hence graded.
Its quotient has the ordinary decomposition
\[
V(P)/B_{\rm tot}
\cong
\bigoplus_{j=0}^2 L_{\rm ord}(\lambda_j).
\]
Since the three ordinary simple summands
are pairwise nonisomorphic and are
permuted transitively by $H$, the quotient
is graded simple.

By Theorem~\ref{thm:general-colour-Verma-quotient},
$B_{\rm tot}$ is therefore the unique
maximal proper graded submodule of $V(P)$.
Consequently, every proper graded submodule
of $V(P)$ is contained in $B_{\rm tot}$.

Since $B_{\rm tot}$ is a direct sum of
three copies of the ordinary simple Verma
module $B$, its ordinary submodules are
in bijection with the subspaces of its
highest weight space $E_\beta$, via the
mutually inverse inclusion-preserving maps
\[
N\longmapsto N\cap E_\beta,
\qquad
E'\longmapsto\U(\fg^{\rm dec})E'.
\]
These maps are compatible with the
$H$-action. Hence, by
Lemma~\ref{lem:graded-character-invariance},
the graded submodules of $B_{\rm tot}$
correspond precisely to the $H$-stable
subspaces of $E_\beta$.

Since $E_\beta$ is the direct sum of
the three distinct character lines
$D_0,D_1,D_2$, its $H$-stable subspaces
are precisely
\[
\bigoplus_{r\in S}D_r,
\qquad S\subseteq\Z_3.
\]
This gives the eight proper graded
submodules $N_S$, with
\[
N_S\subseteq N_T
\quad\Longleftrightarrow\quad
S\subseteq T.
\]
Together with $V(P)$, they form the
asserted nine-element lattice.
\end{proof}

\subsubsection*{Type A: repeated singular weights}
Let $q=n+1$ and choose the cyclic indexing
\[
 \lambda_0=(n,n,-n-2),\quad
 \lambda_1=(-n-2,n,n),\quad
 \lambda_2=(n,-n-2,n).
\]
The two singular vectors
\begin{equation}\label{eq:typeA-two-singular-vectors}
 z_1=f_1^qv_0,\qquad z_2=f_2^qv_2
\end{equation}
have the same joint $h_r$-weight
$\beta=(n,-n-2,-n-2)$ and lie in different ordinary Verma
summands.  
They span the entire ordinary
$\beta$-weight space
\[
E_\beta=V(P)_\beta
=\C z_1\oplus\C z_2,
\]
which consists of singular vectors.
The Cartan operators cannot separate these vectors.
Moreover, for $\chi\in K$,
\[
 K_\chi z_1=\chi(02)^qz_1,\qquad
 K_\chi z_2=\chi(02)^qz_2.
\]
Thus $K$ acts by a common scalar on $E_\beta$, whereas the
remaining grading operators carry $E_\beta$ to the singular
spaces of the cyclically permuted weights.

For a line $L\subset E_\beta$, define
\begin{equation}\label{eq:typeA-projective-submodule}
 N(L)=\sum_{\chi\in\wh\Gamma}
 \U(\fg^{\rm dec})K_\chi L.
\end{equation}
This is a proper graded submodule: its generators are singular
vectors strictly below the top $H^{00}$-weight, and it is stable
under the common smash product action.

\begin{proposition}\label{prop:typeA-projective-family}
The map
\[
 \mathbb P(E_\beta)\cong\mathbb P^1(\C)
 \longrightarrow\operatorname{Sub}_\Gamma V(P),
 \qquad L\longmapsto N(L)
\]
is injective.  In particular, Type A colour Verma modules have
infinitely many distinct proper graded submodules.
\end{proposition}

\begin{proof}
Let $\beta_0=\beta$, and let
$\beta_1,\beta_2$ be its two cyclic
translates. These three weights are
pairwise incomparable in the
coordinatewise root order of
$\fsl_2^{\oplus3}$.

Since $K$ acts on $E_\beta$ by a
common character, every line
$L\subset E_\beta$ is $K$-stable.
Thus $N(L)$ is generated by the
three cyclic translates of $L$,
which consist of singular vectors
of weights $\beta_0,\beta_1,\beta_2$.

By the graded triangular decomposition and PBW theorem,
the submodule generated by a singular
vector of weight $\beta_i$ has weights
only in $\beta_i-Q_+$.
For $i=1,2$, incomparability implies
that $\beta\notin\beta_i-Q_+$.
Hence these two translated submodules
have zero $\beta$-weight space.

On the other hand, the $\beta$-weight
space of the submodule generated by the line 
$L$ is exactly $L$, since every
nonconstant negative-root monomial
strictly lowers the weight.
Consequently,
$
N(L)_\beta=L
$
and hence
\[
N(L)\cap E_\beta=L.
\]
Distinct lines therefore give
distinct graded submodules, proving
the asserted injectivity.
\end{proof}

\begin{remark}
The new phenomenon here is the multiplicity
$\dim E_\beta=2$, stemming from the fact that 
two different $v_j$ yield the singular vectors  
\eqref{eq:typeA-two-singular-vectors} with 
the same lower ordinary highest weight.  
The grading stabilizer acts
through the same character on both singular vectors, 
so it does not distinguish lines in $E_\beta$.  
This is why orbit sums of singular vectors yield submodules beyond the
orbits of the distinguished coordinate Verma submodules.
\end{remark}

The preceding proposition establishes the
projective family, but the full Type A lattice remains to be determined.  
In particular,
the three ordinary Verma summands contain singular vectors of the
common lowest weight $\beta_*=(-n-2,-n-2,-n-2)$.  One must calculate the
maps from the intermediate singular spaces to this bottom
multiplicity space, determine compatible $\wh\Gamma$-stable
subspaces, and prove that the resulting constructions exhaust all
graded submodules.

Put $c=-n-2$.
The bottom singular weight space is
\[
E_*=V(P)_{\beta_*}
=\C b_0\oplus\C b_1\oplus\C b_2,
\]
where
\[
b_0=f_0^qf_1^qv_0,\qquad
b_1=f_1^qf_2^qv_1,\qquad
b_2=f_2^qf_0^qv_2.
\]
The grading character action is given by
\[
K_{st}b_j=\xi^{-2tq}b_{j-s}.
\]
Consequently,
\beq\label{eq:A-singular-subspaces}
E_*=\bigoplus_{r\in\Z_3}F_r,\qquad
F_r=\C d_r,\qquad
d_r=\sum_{j=0}^2\xi^{rj}b_j,
\eeq
where the $F_r$ afford distinct characters of $H$ with $K_{s t} d_r = \xi^{rs + qt} d_r$. 

Consider the injective map
\[
\iota:E_\beta\longrightarrow E_*,
\qquad
\iota(z)=f_0^qz.
\]
Explicitly,
$
\iota(z_1)=b_0$ and $\iota(z_2)=b_2.
$

\begin{theorem}\label{thm:typeA-complete-lattice}
For $J\subseteq\Z_3$, write
$B_J=\bigoplus_{r\in J}F_r$.
Put $E_{02}=\C b_0\oplus\C b_2$.
The proper graded submodules of the Type A
colour Verma module $V(P)$ are parametrised
by the elements of
\[
\coprod_{J\subseteq\Z_3}
\operatorname{Sub}_{\C}(E_{02}\cap B_J),
\]
where $\operatorname{Sub}_{\C}$ denotes the
lattice of linear subspaces.
Explicitly, to each pair $(A,J)$ with
$J\subseteq\Z_3$ and $A$ a linear subspace
of $E_{02}\cap B_J$, there corresponds
the graded submodule
\[
N(A,J)=
\sum_{s\in\Z_3}
\U(\fg^{\rm dec})K_{s0}\iota^{-1}(A)
+
\U(\fg^{\rm dec})B_J.
\]
The inclusion relation is given by
\[
N(A,J)\subseteq N(A',J')
\quad\Longleftrightarrow\quad
A\subseteq A',\quad J\subseteq J'.
\]
The full graded submodule lattice of $V(P)$
is obtained by adjoining $V(P)$ itself
as the greatest element.
\end{theorem}

\begin{proof}
Recall that $V(P)$ is the direct sum of the
three ordinary Verma modules $M_j$.
For each ordinary weight $\mu$ of $V(P)$,
there is a unique singular weight $\beta'$
of $V(P)$ such that
\[
\mu_r=\beta'_r-2a_r,\qquad
a_r\in\Z_{\geq0},
\]
with $a_r\leq n$ whenever $\beta'_r=n$.
By PBW, the lowering operator
$\prod_r f_r^{a_r}$ maps $V(P)_{\beta'}$
isomorphically onto $V(P)_\mu$.
Furthermore, the ordinary $\fsl_2$ relations
imply that
\[
\left(\prod_r e_r^{a_r}\right)
\left(\prod_r f_r^{a_r}\right)
\]
acts on $V(P)_{\beta'}$ as a nonzero scalar,
since $\beta'_r$ is either $c=-n-2$,
or $n$ with $a_r\leq n$.
Consequently, for any ordinary
$\fg^{\rm dec}$-submodule $N$ of $V(P)$,
we have
\[
N_\mu=
\left(\prod_r f_r^{a_r}\right)N_{\beta'}.
\]
Thus $N$ is determined by its intersections
with the seven singular weight spaces of $V(P)$.

Now suppose that $N$ is a proper graded
submodule of $V(P)$.
It cannot contain any of the original highest
weight vectors $v_j$, since grading character
invariance would then imply that it contains
all three ordinary Verma summands.
Hence its intersections with the three
original highest weight spaces are zero.

Put
\[
A=\iota(N\cap E_\beta)\subseteq E_{02}.
\]
Since the Fourier lines $F_r$ in $E_*$ afford
distinct characters of $H$, grading character
invariance implies that $N\cap E_*=B_J$
for a unique subset $J\subseteq\Z_3$.
Stability under $f_0^q$ gives
\[
A=f_0^q(N\cap E_\beta)
\subseteq N\cap E_*=B_J.
\]
Thus $A\subseteq E_{02}\cap B_J$.

Conversely, let $J\subseteq\Z_3$ and let
$A$ be a linear subspace of $E_{02}\cap B_J$.
Consider the ordinary submodule
\[
N(A,J)=
\sum_{s\in\Z_3}
\U(\fg^{\rm dec})K_{s0}\iota^{-1}(A)
+
\U(\fg^{\rm dec})B_J.
\]
Since $K$ acts on $E_\beta$ by a common
scalar and $B_J$ is $H$-stable,
$N(A,J)$ is invariant under $H$ and hence
is a graded submodule of $V(P)$.

All the generators of $N(A,J)$ are singular
vectors, and none of their weights is greater
than or equal to any of the original highest
weights $\lambda_j$.
Thus $N(A,J)$ is proper.
By PBW and the pairwise incomparability of
the three intermediate singular weights,
\[
N(A,J)\cap E_\beta=\iota^{-1}(A).
\]
The contribution of the intermediate
singular generators to the bottom singular
weight space $E_*$ is
$\sum_{s\in\Z_3}K_{s0}A$.
Since $A\subseteq B_J$ and $B_J$ is
$H$-stable, we obtain
\[
N(A,J)\cap E_*
=
B_J+\sum_{s\in\Z_3}K_{s0}A
=
B_J.
\]

By grading character invariance, the
intersections of a proper graded submodule
with the other two intermediate singular
weight spaces are are
the cyclic translates of $N\cap E_\beta$.
Hence, by the preceding weight space argument,
a proper graded submodule is uniquely
determined by its intersections with
$E_\beta$ and $E_*$.
It follows that the assignments
\[
N\longmapsto
\bigl(\iota(N\cap E_\beta),J\bigr),
\qquad N\cap E_*=B_J,
\]
and $(A,J)\longmapsto N(A,J)$
are mutually inverse.

Finally, the construction of $N(A,J)$
and its intersections with $E_\beta$
and $E_*$ show that
\[
N(A,J)\subseteq N(A',J')
\quad\Longleftrightarrow\quad
A\subseteq A',\quad J\subseteq J'.
\]
This completes the proof.
\end{proof}


\begin{corollary}\label{cor:typeA-geometric-lattice}
The complete graded submodule lattice of a
Type A colour Verma module consists of a
family parametrised by $\mathbb P^1(\C)$
and thirteen additional elements.

More precisely, for $|J|\leq1$, the only
admissible subspace $A$ is zero.
For $J=\{r,s\}$ with $r\ne s$, the
admissible subspaces are zero and the line
\[
L_{rs}=\C(z_1-\xi^{r+s}z_2).
\]
For $J=\Z_3$, every linear subspace
of $E_\beta$ is admissible.
\end{corollary}

\begin{proof}
The incidence condition is equivalent to
\[
\iota(A)\subseteq
(\C b_0\oplus\C b_2)\cap B_J.
\]
Since every Fourier vector $d_r$ has a
nonzero $b_1$-coefficient, the intersection
is zero for $|J|\leq1$.
For $J=\{r,s\}$, the intersection is the
line spanned by
\[
\xi^sd_r-\xi^rd_s
=(\xi^s-\xi^r)
(b_0-\xi^{r+s}b_2).
\]
Its inverse image under $\iota$ is $L_{rs}$.
For $J=\Z_3$, the incidence condition
is automatic.

Counting the resulting submodules and
including $V(P)$ itself gives the assertion.
\end{proof}

\begin{remark}
Among the lines $L=\C(az_1+bz_2)$
in $E_\beta$, precisely three satisfy
\[
N(L)\cap E_*\ne E_*.
\]
They are the exceptional lines
$L_{01},L_{02},L_{12}$, which constitute
the zero locus of the homogeneous cubic
$a^3+b^3$ in $\mathbb P(E_\beta)$.
For these lines,
\[
N(L_{rs})\cap E_*=F_r\oplus F_s.
\]
For every other line $L$, we have
$N(L)\cap E_*=E_*$.
\end{remark}

\subsubsection{Summary}

\begin{theorem}
\label{thm:Scheunert-graded-submodule-lattices}
Let $V(P)$ be a colour Verma module and $m_0,m_1,m_2$ its
ordinary highest weight coordinates, defined as in the preceding
section.
\begin{enumerate}
\item $V(P)$ is graded simple if and only if none of the $m_r$
is a nonnegative integer.

\item If $P=(a,0,0,0)$ with $a=3n$, $n\in\Z_{\geq0}$, the complete
graded submodule lattice is the five-element chain
\eqref{eq:singular-Verma-chain}.

\item For nonsingular $P$ with distinct ordinary central
characters, the graded submodule lattice is the ordinary
submodule lattice of $M(m_0,m_1,m_2)$; its cardinality is
$2,3,6,$ or $20$ according to the number of nonnegative integral
coordinates.

\item For nonsingular parameters with
coincident ordinary central characters
and at least one nonnegative integral
highest weight coordinate, the Type B
graded submodule lattice has nine elements,
as described in
Proposition~\ref{prop:typeB-lattice}.

For Type A, the graded submodule
lattice contains the injective
$\mathbb P^1(\C)$-family constructed
in Proposition~
\ref{prop:typeA-projective-family}.
Its complete classification is given in Corollary \ref{cor:typeA-geometric-lattice}.
\end{enumerate}
\end{theorem}

\begin{proof}
The assertions follow from the ordinary
Verma submodule description and
Propositions~
\ref{prop:singular-smash-lattice},
\ref{prop:distinct-central-lattice},
\ref{prop:typeB-lattice} and
\ref{prop:typeA-projective-family},
together with the graded simplicity
criterion in the coincident central
character case.
\end{proof}

\section{Colour category $\mathcal O$ for Scheunert's algebra}
\label{sec:Scheunert-colour-O}

We now specialise the general highest weight  theory
and BGG reciprocity to Scheunert's $\Z_3^2$-graded
Lie colour algebra. In this example, restricted
contragredient duality may permute the equivariant
simple modules. Nevertheless, we shall show that
the equivariant Verma decomposition multiplicities
are invariant under the simultaneous action of
duality on their labels. Consequently, the familiar
untwisted form of BGG reciprocity holds.

\subsection{Intrinsic and equivariant parametrisations}
\label{subsec:intrinsic-equivariant-Scheunert}

We make explicit the correspondence between
the simple graded Cartan modules constructed
intrinsically and the orbit--stabiliser
parametrisation arising from equivariantisation.

Recall that
$
\Gamma=\Z_3^2$, 
$
H=\wh\Gamma,
$
and $K_{s t}\in H$ is determined by
$
K_{s t}(11)=\xi^s$ and
$
K_{s t}(01)=\xi^t.
$
For
$
\gamma=p(11)+q(01)\in\Gamma,
$
the corresponding character of $H$ is
\[
\chi_\gamma(K_{s t})=\xi^{sp+tq}.
\]
We use the degree-shift convention
given by \eqref{eq:deg-shift}. 
Under the colour--equivariant correspondence,
shifting by $\gamma$ corresponds, up to
equivariant isomorphism, to tensoring
the equivariant structure with
$\chi_\gamma$.

For $P\in \operatorname{MaxSpec}(R_0)$, let $\ol W_P$
be the normalised simple graded
Cartan module constructed above,
with the image of $1$ in degree $00$.

\begin{proposition}
\label{prop:Scheunert-intrinsic-equivariant}
Maintain the notation of Theorem \ref{thm:fd}. 
Fix 
$
P=(a,d,b,c)\in \operatorname{MaxSpec}(R_0)
$
with $d^3=bc$, and let $\gamma=p(11)+q(01)\in\Gamma$.
Under the colour--equivariant
correspondence, the shifted Cartan module
$\ol W_P\langle\gamma\rangle$
has the following equivariant description.

\begin{enumerate}

\item
If $P=(a,0,0,0)$, put
$
\lambda_P=(a/3,a/3,a/3).
$
Then 
$
H_{\lambda_P}=H,
$
and $\ol W_P\langle\gamma\rangle$ corresponds to
$
(\lambda_P,\rho_{p-q,q}),
$
where
$
\rho_{u,v}(K_{s t})
=\xi^{s(u+v)+tv}.
$

\item
If $(b,c)\ne(0,0)$, let
$
\lambda_P=(m_0,m_1,m_2).
$
Then
$
H_{\lambda_P}
=K:=\{K_{0,t}\mid t\in\Z_3\},
$
and $\ol W_P\langle\gamma\rangle$
corresponds to
$
(H\lambda_P,\chi_q)$, 
where
$
\chi_q(K_{0,t})=\xi^{tq}.
$
\end{enumerate}
Consequently, every simple graded
Cartan module is obtained from the
modules $\ol W_P$ by degree shifting.
For a fixed singular point $P$,
the nine shifts give nine distinct
graded isomorphism classes; for a
fixed nonsingular point $P$, they
give three distinct classes.

Moreover, the correspondence is
compatible with Verma induction
and passage to simple quotients.
In particular, the colour Verma module
induced from
$\ol W_P\langle\gamma\rangle$
corresponds to the equivariant Verma
module associated with the label
specified above, and their unique
simple graded quotients correspond.
\end{proposition}

\begin{proof}
We first consider the singular case.
The normalised module $\ol W_P$
is one dimensional and concentrated
in degree $00$. Its decoloured
Cartan weight is
\[
\lambda_P=(a/3,a/3,a/3).
\]
The canonical equivariant structure
on this one dimensional module is
trivial.

After shifting by
$\gamma=p(11)+q(01)$, the action
of $K_{s t}$ is multiplication by
\[
\chi_\gamma(K_{s t})
=\xi^{sp+tq}.
\]
Comparing this with
$
\rho_{u,v}(K_{s t})
=\xi^{s(u+v)+tv}
$
gives
\[
u=p-q,\qquad v=q.
\]
This proves the first assertion.

Now suppose $(b,c)\ne(0,0)$.
By \eqref{eq:Cartan-wts} and
\eqref{eq:v-cycl}, the Fourier
eigenvectors $v_j$ have distinct
ordinary highest weights forming
the orbit $H\lambda_P$, and
$
K_{s t}v_j=v_{j-s}.
$
Thus
\[
H_{\lambda_P}
=K=\{K_{0,t}\mid t\in\Z_3\},
\]
and $K$ acts trivially on the
normalised highest weight  line
$\C v_0$.

Under the equivariant isomorphism
identifying the degree shift with
the character twist by $\chi_\gamma$,
the stabiliser action on the highest
weight line is multiplication by
\[
\chi_\gamma(K_{0,t})
=\xi^{tq}.
\]
Hence the corresponding stabiliser
character is $\chi_q$, proving
the second assertion.

The assertions concerning distinct
degree shifts follow immediately
from the above stabiliser character
formulae and Lemma~\ref{lem:Sch3-Cartan-simples}.

The assertions concerning colour
Verma modules and their simple
quotients follow from
Proposition~
\ref{prop:intrinsic-equivariant-parametrisation},
which establishes compatibility
of the colour--equivariant
correspondence with Verma induction
and passage to simple quotients.
\end{proof}

\begin{remark}
\label{rem:Scheunert-grading-shifts}
The distinction between the intrinsic
and equivariant parametrisations is
particularly transparent in this example.

The point $P\in \operatorname{MaxSpec}(R_0)$ determines
the orbit of an ordinary highest weight,
whereas the degree shift determines
the corresponding stabiliser character.
Thus the equivariant parametrisation
retains the grading-shift information
which is often suppressed when simple
graded modules are classified only
up to degree shift.

In accordance with
Proposition~\ref{prop:intrinsic-equivariant-parametrisation},
the normalised simple graded Cartan modules
$\ol W_P$ correspond to the trivial representations
of their respective stabilisers.
Degree shifts then account for all the remaining
stabiliser characters.
\end{remark}

\subsection{Restricted duality and stabiliser characters}

Retain the notation
$\mathfrak s=\fsl_2^{\oplus3}$,
$H=\wh\Gamma$, and $K_{s t}$
from the preceding subsection.
Recall that the action of $H$
on the Fourier generators
$h_r,e_r,f_r$ is given by
\eqref{eq:sl2-cycl}.

Define a complex-linear anti-involution of the
common smash product algebra by
\begin{equation}
\begin{aligned}
&\tau(h_r)=h_r,\quad 
\tau(e_r)=f_r,\quad 
\tau(f_r)=e_r,\\
&\tau(K_{s t})=K_{-s,t}.
\end{aligned}
\label{eq:Scheunert-Chevalley-antiauto}
\end{equation}

Compatibility with the smash product relations
follows from
\[
\tau\theta_{s,t}
=
\theta_{s,-t}\tau, \quad K_{-s, t}^{-1}=K_{s, -t}.
\]
Thus \eqref{eq:Scheunert-Chevalley-antiauto}
defines an anti-involution of the smash product
algebra and hence a restricted contragredient
duality $D_\tau$ on the equivariant category.

For a highest weight $\lambda$ whose three
coordinates are not all equal, the stabiliser is
\[
K:=H_\lambda
=
\{K_{0,t}:t\in\Z_3\}.
\]
Its irreducible characters are
\[
\chi_v(K_{0,t})=\xi^{tv},
\qquad v\in\Z_3.
\]
Since $\tau(K_{0,t})=K_{0,t}$, these
characters are fixed by the duality.

For an $H$-invariant highest weight 
$
\lambda=(a,a,a),
$
the stabiliser is the full group $H$.
Write its characters as
\[
\rho_{u,v}(K_{s t})
=
\xi^{s(u+v)+tv},
\qquad (u,v)\in\Z_3^2.
\]
Then
\[
\begin{aligned}
\rho_{u,v}^{\tau}(K_{s t})
&=\rho_{u,v}(K_{-s,t})=\xi^{-s(u+v)+tv}.
\end{aligned}
\]
Consequently,
\begin{equation}
\rho_{u,v}^{\tau}
=
\rho_{-u+v,v}.
\label{eq:Scheunert-dual-character}
\end{equation}

In particular, precisely three of the nine
characters of $H$ are fixed by the duality,
namely those satisfying $v=2u$ in $\Z_3$.
Thus the duality fixes the equivariant labels
associated with non-$H$-invariant highest weights,
but may permute the stabiliser characters
associated with $H$-invariant highest weights.

We denote by $\delta$ the resulting involution
on equivariant highest weight  labels. In
particular,
\[
\begin{aligned}
\delta(H\lambda,\chi_v)
&=(H\lambda,\chi_v),
&&\lambda \text{ non-$H$-invariant},\\
\delta(H\lambda,\rho_{u,v})
&=(H\lambda,\rho_{-u+v,v}),
&&\lambda \text{ $H$-invariant}.
\end{aligned}
\]

\subsection{Equivariant Verma composition multiplicities}

We determine the composition multiplicities
needed to study the action of $\delta$.

Recall that, for $\mathfrak{sl}_2$, the Verma
module $M(a)$ is reducible precisely when
$a\in\Z_{\geq0}$. In that case, putting
$b=-a-2$, there is an exact sequence
\[
0\longrightarrow M(b)
\longrightarrow M(a)
\longrightarrow L(a)
\longrightarrow0,
\]
and $M(b)=L(b)$.

The ordinary Verma modules for
$\mathfrak s=\mathfrak{sl}_2^{\oplus3}$
are tensor products of three rank-one
Verma modules. Their composition factors
are therefore determined by the preceding
rank-one calculation.

\subsubsection*{$H$-invariant highest weights}

Let
\[
\begin{aligned}
&\lambda=(m,m,m),
\qquad m\in\Z_{\geq0},\\
&
q=m+1,\qquad b=-m-2.
\end{aligned}
\]
Consider the equivariant Verma module
$
\Delta^H(\lambda,\rho_{u,v}).
$

The ordinary Verma module
\[
M(\lambda)
=
M(m)\otimes M(m)\otimes M(m)
\]
has eight simple composition factors,
indexed by subsets
$S\subseteq\{0,1,2\}$.
For such a subset, write $\lambda_S$
for the weight whose $r$-th coordinate
is $b$ if $r\in S$, and $m$ otherwise.
The corresponding singular vector is
$
z_S=
\prod_{r\in S}f_r^qv_\lambda,
$
where $v_\lambda$ is a highest weight 
vector.

Under cyclic permutation of the three
coordinates, the eight weights form
four orbits, represented by
\[
(m,m,m),\quad
(b,m,m),\quad
(b,b,m),\quad
(b,b,b).
\]

The top composition factor is
$L^H(\lambda,\rho_{u,v})$, with
multiplicity one.

For the bottom composition factor, consider
$
z=f_0^qf_1^qf_2^qv_\lambda.
$
Using the action of $H$, we obtain
\[
\begin{aligned}
K_{s t}z
&=
\xi^{-3tq}
f_{-s}^qf_{1-s}^qf_{2-s}^q
K_{s t}v_\lambda
=
\rho_{u,v}(K_{s t})z.
\end{aligned}
\]
Here we used $\xi^3=1$ and the
commutativity of the lowering operators
belonging to distinct $\mathfrak{sl}_2$
factors.
Thus the bottom composition
factor carries the same $H$-character
as the highest weight  vector.

For the orbit represented by $(b,m,m)$,
the relevant singular vector is
$f_0^qv_\lambda$. Its restriction to
$K$ transforms by the character
$\chi_{v-q}$.

Similarly, the orbit represented by
$(b,b,m)$ is associated with
$f_0^qf_1^qv_\lambda$, whose
$K$-character is $\chi_{v-2q}$.

By Proposition~\ref{prop:singular-smash-lattice},
the filtration obtained by grouping
the distinguished ordinary Verma
submodules according to the number
of reflected coordinates is a graded
composition series.
Under the colour--equivariant
correspondence, and after tensoring
the equivariant structure with
$\rho_{u,v}$, its successive quotients
give the four equivariant composition
factors described above.
Consequently, we have
\begin{equation}
\begin{aligned}
[\Delta^H(\lambda,\rho_{u,v})]
={}&
[L^H(\lambda,\rho_{u,v})]
+
[L^H(H(b,m,m),\chi_{v-q})]\\
&+
[L^H(H(b,b,m),\chi_{v-2q})]
+
[L^H((b,b,b),\rho_{u,v})],
\end{aligned}
\label{eq:Scheunert-diagonal-Verma-factors}
\end{equation}
where the equality is in the Grothendieck
group of the equivariant category and all
character indices are taken modulo $3$.

In particular, each displayed simple
occurs with multiplicity one.

If $a\notin\Z_{\geq0}$, the ordinary
Verma module $M(a,a,a)$ is simple.
Hence
\[
\Delta^H((a,a,a),\rho_{u,v})
=
L^H((a,a,a),\rho_{u,v}).
\]

\subsubsection*{Non-$H$-invariant highest weights.}

We next determine the converse situation,
where an equivariant Verma
module with non-$H$-invariant highest weights 
has a simple composition
factor with $H$-invariant highest weight.

Suppose that $L(c,c,c)$ occurs as a
composition factor of an ordinary Verma
module $M(\lambda)$ with non-$H$-invariant
highest weight $\lambda$.
The rank-one linkage calculation implies
that
\[
c=-m-2
\]
for some $m\in\Z_{\geq0}$, and every
coordinate of $\lambda$ belongs to
$\{m,c\}$.

Up to cyclic permutation, the only
non-$H$-invariant possibilities are
\[
\lambda_1=(m,c,c),
\qquad
\lambda_2=(m,m,c).
\]
These are precisely the exceptional
Type B and Type A configurations,
respectively, considered in the
preceding section.

Put $q=m+1$, so that $c=-m-2$.
Both highest weights have stabiliser $K$.

For $\lambda_1$, the $H$-invariant simple
$L(c,c,c)$ occurs exactly once in the
ordinary Verma module $M(\lambda_1)$.
The corresponding singular vector is
\[
z_1=f_0^qv_{\lambda_1}.
\]
Since
$
K_{0,t}z_1
=
\xi^{-tq}z_1
$
for the canonical stabiliser action,
the $H$-invariant composition factor in
$M(\lambda_1)\otimes\chi_v$ carries
the $K$-character $\chi_{v-q}$.

For $\lambda_2$, the corresponding
singular vector is
\[
z_2=f_0^qf_1^qv_{\lambda_2},
\]
and the $H$-invariant composition factor
in $M(\lambda_2)\otimes\chi_v$
carries the character $\chi_{v-2q}$.

In both cases, the displayed singular
vector generates an ordinary simple
Verma submodule isomorphic to
$M(c,c,c)=L(c,c,c)$.
Since this simple module occurs with
multiplicity one in each of the
relevant ordinary Verma modules,
the above characters determine its
$K$-equivariant composition factor.

Now equivariant induction
\[
\operatorname{Ind}_K^H:
\mathcal C^K\longrightarrow\mathcal C^H
\]
is exact. Therefore it preserves the
corresponding identities in Grothendieck
groups.

Since the simple $L(c,c,c)$
admits a canonical $H$-equivariant
structure, we have
\[
\operatorname{Ind}_K^H
\bigl(L(c,c,c)\otimes\chi_w\bigr)
\cong
L(c,c,c)\otimes
\operatorname{Ind}_K^H\chi_w.
\]
Every character $\chi_w$ of $K$
has precisely three extensions to $H$,
namely $\rho_{u,w}$,
$u\in\Z_3$. Hence
\[
\operatorname{Ind}_K^H\chi_w
\cong
\bigoplus_{u\in\Z_3}\rho_{u,w},
\]
and consequently
\[
\operatorname{Ind}_K^H
\bigl(L(c,c,c)\otimes\chi_w\bigr)
\cong
\bigoplus_{u\in\Z_3}
L^H((c,c,c),\rho_{u,w}).
\]

No other composition factor of the
inducing module contributes an $H$-invariant 
simple factor after equivariant
induction, since the ordinary
restriction of an induced module
is a direct sum of translates, and
a cyclic permutation cannot turn a
non-$H$-invariant  highest weight into an
$H$-invariant one.
It follows that
\begin{equation}
\begin{aligned}
&
[\Delta^H(\lambda_1,\chi_v):
L^H((c,c,c),\rho_{u,w})]
=
\delta_{w,v-q},
\\[3pt]
&
[\Delta^H(\lambda_2,\chi_v):
L^H((c,c,c),\rho_{u,w})]
=
\delta_{w,v-2q},
\end{aligned}
\label{eq:Scheunert-generic-diagonal-multiplicities}
\end{equation}
for every $u\in\Z_3$.
In particular, these multiplicities
are independent of $u$.

The remaining composition factors
of non-$H$-invariant equivariant Verma modules
have $H$-invariant  labels. Since $\delta$
fixes all such labels, no further
calculation is required to establish
duality invariance in those cases.

\subsection{Duality invariance of composition multiplicities}

We can now establish a symmetry of the
equivariant Verma decomposition numbers.

\begin{proposition}
\label{prop:Scheunert-duality-invariance}
Let $x$ and $y$ be equivariant
highest weight  labels for Scheunert's
colour category $\mathcal O$, and let
$\delta$ be the involution induced by
the restricted duality $D_\tau$.
Then
\[
[\Delta^H(y):L^H(x)]
=
[\Delta^H(\delta y):L^H(\delta x)].
\]
\end{proposition}

\begin{proof}
We distinguish cases according to
whether the underlying highest weights
are $H$-invariant.

If both $x$ and $y$ are non-$H$-invariant,
then $\delta x=x$ and $\delta y=y$.
The assertion is immediate.

Suppose next that $y$ is $H$-invariant.
If its highest weight is not a
nonnegative integer triple, the
corresponding equivariant Verma module
is simple, and the assertion follows.

Otherwise, write its highest weight
as $(m,m,m)$ with $m\in\Z_{\geq0}$.
The complete composition-factor
decomposition is given by
\eqref{eq:Scheunert-diagonal-Verma-factors}.
The two $H$-invariant constituents carry
the same stabiliser character
$\rho_{u,v}$ as the highest weight 
vector. The duality transforms this
character into $\rho_{-u+v,v}$.
The non-$H$-invariant constituents depend
only on the parameter $v$, which is
unchanged by the duality.
Thus simultaneous application of
$\delta$ to the labels of the standard
module and its simple composition
factors preserves all multiplicities.

Finally, suppose that $y$ is
non-$H$-invariant and $x$ is $H$-invariant.
The rank one composition factor criterion shows
that, up to cyclic permutation, the
only possible nontrivial cases are
those with highest weights
\[
(m,c,c),\qquad(m,m,c),
\qquad c=-m-2,\quad m\in\Z_{\geq0}.
\]

Their $H$-invariant composition
multiplicities are given by
\eqref{eq:Scheunert-generic-diagonal-multiplicities}.
These multiplicities are independent
of the first character parameter $u$,
whereas $\delta$ acts on diagonal
characters by
$
(u,w)\longmapsto(-u+w,w).
$
Hence they are invariant under
$\delta$.

These cases exhaust all pairs of
equivariant highest weight labels,
and the proposition follows.
\end{proof}

\subsection{BGG reciprocity for the colour category}

The preceding proposition has an
immediate consequence for BGG reciprocity.

Recall that the general modified
equivariant BGG reciprocity formula
\eqref{eq:modified-equivariant-BGG}
takes the form
\[
[P^H(x):\Delta^H(y)]
=
[\Delta^H(\delta y):L^H(\delta x)].
\]
In Scheunert's example, the character
twists on the right hand side can
be removed.

\begin{corollary}
\label{cor:Scheunert-untwisted-BGG}
For all equivariant highest weight
labels $x,y$ associated with
Scheunert's algebra,
\[
[P^H(x):\Delta^H(y)]
=
[\Delta^H(y):L^H(x)].
\]
Equivalently, in the intrinsic colour
category $\mathcal O$, we have
\[
[P^{\rm col}(x):\Delta^{\rm col}(y)]
=
[\Delta^{\rm col}(y):L^{\rm col}(x)].
\]
Here projective covers and standard
filtrations are understood in the
usual blockwise sense.
\end{corollary}

\begin{proof}
By the modified equivariant BGG
reciprocity formula,
\[
[P^H(x):\Delta^H(y)]
=
[\Delta^H(\delta y):L^H(\delta x)].
\]
Proposition~\ref{prop:Scheunert-duality-invariance}
identifies the right hand side with
$
[\Delta^H(y):L^H(x)],
$
which proves the assertion.

The intrinsic formula follows by
transport through the exact equivalence
$\Phi$.
\end{proof}

\begin{remark}
\label{rem:Scheunert-reciprocity-duality}
The untwisted reciprocity formula does
not imply that the restricted duality
fixes every equivariant simple module.
Indeed, the transformation
\[
\rho_{u,v}\longmapsto\rho_{-u+v,v}
\]
is generally nontrivial.
Rather, the result reflects an
additional symmetry of the equivariant
Verma decomposition multiplicities.
Thus, although the general equivariant
highest weight  theory naturally gives
a modified BGG reciprocity formula,
the colour category $\mathcal O$ for Scheunert's algebra
satisfies the familiar untwisted formula.
\end{remark}

\part*{Appendices: Connections with geometry and combinatorics}

The representation theoretic results established in this paper have natural 
connections with several areas of geometry and algebraic combinatorics. 
We develop three such connections here: in Appendix~\ref{sec:quotient-stack}, 
we interpret the intrinsic and equivariant highest weight parametrisations in 
terms of quotient stacks; in Appendix~\ref{sec:orbit-polytopes}, we relate the 
enumeration of finite dimensional simple graded modules to the Ehrhart theory 
of rational polytopes; and in Appendix~\ref{sec:quiver-submodule-lattices}, 
we connect the graded submodule lattices of certain colour Verma modules for 
Scheunert's algebra to the representation theory of a Dynkin quiver of type $D_4$. 
Together, these perspectives illuminate the geometry and combinatorics underlying 
intrinsic colour representation theory.

The results of Appendices~\ref{sec:quotient-stack}, \ref{sec:orbit-polytopes}, 
and~\ref{sec:quiver-submodule-lattices} are not needed for the main body of the paper. 
Because these topics lie somewhat outside our central focus, a self contained 
exposition is impractical; we therefore assume basic familiarity with them and 
refer to standard sources for background.

\appendix

\section{Connections with quotient stacks}
\label{sec:quotient-stack}

The intrinsic and equivariant parametrisations
of simple graded Cartan modules admit a unified
interpretation in terms of quotient stacks.
We refer to the foundational work of Deligne
and Mumford \cite{DM} and the monographs
\cite{LMB,Ol} for the theory of algebraic stacks.

Recall from
Proposition~\ref{prop:intrinsic-equivariant-parametrisation}
and its proof that
\[
R_0\cong\C[Y]^H, \quad Y=(\fh^{\rm dec})^*.
\]
Thus we may identify the affine quotient
of $Y$ by $H$ with
\[
X=\Spec(R_0)=Y/H.
\]
Consider the quotient stack
\[
\mathscr X=[Y/H].
\]
Since $H$ is a finite constant group over
$\C$, the natural atlas $Y\to\mathscr X$
is finite \'etale and surjective.
In particular, $\mathscr X$ is a smooth
Deligne--Mumford stack.

While the affine quotient $X$ records the
$H$-orbits of closed points in $Y$, the quotient
stack $\mathscr X$ retains the stabiliser groups
of these points.
The natural morphism
$\pi:\mathscr X\to X$ exhibits $X$ as
the coarse moduli space of $\mathscr X$
(see \cite[Tags 03BE, 04A1]{Stacks}).

Let $\fm_\lambda\in X$ be the maximal ideal
of $R_0$ corresponding to the orbit $H\lambda$,
as in the proof of
Proposition~\ref{prop:intrinsic-equivariant-parametrisation}.
Regarded as a reduced closed subscheme of $Y$,
the orbit $H\lambda$ is isomorphic as an
$H$-scheme to $H/H_\lambda$.
Consequently, we have an equivalence of stacks
\[
[H\lambda/H]
\simeq [(H/H_\lambda)/H]
\simeq BH_\lambda,
\]
where $BH_\lambda$ denotes the classifying
stack of $H_\lambda$.
This is the residual gerbe of $\mathscr X$
over $\fm_\lambda$, namely the reduced
closed substack supported over this point
(see \cite[Tag 0H27]{Stacks}).
It need not coincide with the entire
scheme theoretic fibre of $\pi$.

\begin{proposition}
\label{prop:quotient-stack-Cartan}
There is an equivalence of abelian categories
\[
\operatorname{GrMod}^{\rm fd}_\Gamma(R)
\simeq
\operatorname{Coh}_{\rm fs}(\mathscr X),
\]
where the category on the left consists of
finite dimensional graded $R$-modules with
degree-preserving morphisms, and that on the
right consists of coherent sheaves on
$\mathscr X$ whose pullbacks to $Y$ are
supported on finitely many closed points.

Under this equivalence, the simple graded
Cartan modules with central character
$\fm_\lambda\in\operatorname{MaxSpec}(R_0)$
correspond to the simple coherent sheaves
on the residual gerbe $BH_\lambda$ over
$\fm_\lambda$, regarded as sheaves on
$\mathscr X$ via pushforward along the
closed immersion of the residual gerbe.
\end{proposition}

\begin{proof}
By the colour correspondence, we have
\[
R\rtimes\C[H]
=
\U(\fh^{\rm dec})\rtimes\C[H]
=
\C[Y]\rtimes\C[H].
\]
Thus finite dimensional graded $R$-modules
are equivalent to finite dimensional
$H$-equivariant $\C[Y]$-modules.
Since $Y$ is affine, the latter category
is equivalent to the category of
$H$-equivariant coherent sheaves on $Y$
with finite support.
By the equivalence between coherent
sheaves on a quotient stack and equivariant
coherent sheaves on its presentation
(see \cite[Tag 06WS]{Stacks}),
this category is equivalent to
$\operatorname{Coh}_{\rm fs}(\mathscr X)$.

The support of a simple equivariant coherent
sheaf $\mathcal F$ with finite support must
consist of a single $H$-orbit, since otherwise
the decomposition according to the orbits
in its support would yield a nontrivial
equivariant direct sum decomposition.
Let $I$ be the vanishing ideal sheaf of
this orbit.
The equivariant subsheaf $I\mathcal F$
is proper by Nakayama's lemma, and hence
vanishes by simplicity.
Thus $\mathcal F$ is the pushforward of
an equivariant coherent sheaf on the
reduced orbit.

Suppose that the orbit is $H\lambda$.
Every invariant polynomial $f\in\C[Y]^H$
is constant on this orbit, with value
$f(\lambda)$.
It therefore acts on the corresponding
graded $R$-module by this scalar.
Hence the central character of the
module is precisely $\fm_\lambda$.

The equivalence of stacks
\[
[H\lambda/H]\simeq BH_\lambda
\]
identifies the category of equivariant
coherent sheaves on $H\lambda$ with the
category of finite dimensional representations
of $H_\lambda$.
The assertion concerning simple objects
now follows.
\end{proof}

The proposition gives a geometric interpretation
of Proposition~\ref{prop:intrinsic-equivariant-parametrisation}
in the setting of quotient stacks.
The affine quotient $X$ parametrises the
central characters of simple graded Cartan
modules, whereas the residual gerbes of
$\mathscr X$ account for the stabiliser
representations that distinguish the
simple graded modules with a given
central character.

There is a natural stratification of $X$
according to stabiliser subgroups.
Since $H$ is abelian, for each subgroup
$K\leq H$, the locally closed subset
\[
Y_K=\{\lambda\in Y\mid H_\lambda=K\}
=Y^K\setminus
\bigcup_{K\subsetneq L\leq H}Y^L
\]
is $H$-stable, where $Y^L$ denotes the
fixed-point subspace of $L$.
Since $Y_K$ is an open subset of the
linear subspace $Y^K$, it is smooth.
The action of $H$ on $Y_K$ factors through
a free action of $H/K$.
Consequently, whenever $Y_K$ is nonempty,
the corresponding stratum
\[
X_K=Y_K/H \cong Y_K/(H/K)
\]
is smooth (see \cite[Tag 0727]{Stacks}).

\begin{corollary}
\label{cor:Cartan-stabiliser-strata}
For every closed point $\fm\in X_K$,
there are precisely $|K|$ degree-preserving
isomorphism classes of simple graded
Cartan modules with central character
$\fm$, each of dimension $[H:K]$.
In particular, both the number and the
dimension of these modules are constant
along each stabiliser stratum.
\end{corollary}

\begin{proof}
The simple coherent sheaves on the
residual gerbe $BK$ are parametrised by
the characters of $K$.
There are $|K|$ such characters, since
$K$ is finite abelian.
The corresponding equivariant sheaves
on the orbit have one-dimensional fibres
at each of its $[H:K]$ points.
Their spaces of global sections on the
orbit, and hence the corresponding simple
graded Cartan modules, have dimension
$[H:K]$.
\end{proof}

Thus the variation of the dimensions
of simple graded Cartan modules over
the affine quotient is governed by its
stabiliser stratification.
At points with larger stabilisers,
the simple graded Cartan modules have
smaller dimensions, but there are more
isomorphism classes with the same
central character.
The product of these two quantities
is always $|H|=|\Gamma|$.

Through colour Verma induction and passage
to the unique simple graded quotients,
this geometric description also parametrises
the standard and simple objects of the
intrinsic colour category $\mathcal O$.
Thus the highest weight parameters of the
intrinsic colour category are encoded by
the isomorphism classes of complex points
of the quotient stack $\mathscr X$ together
with the irreducible representations of
their stabiliser groups.

\medskip
\noindent
{\bf Example: Scheunert's algebra.}
For Scheunert's algebra $\mathfrak{sch}_3$,
we have
\[
Y=(\fh^{\rm dec})^*\cong\mathbb A^3,
\qquad H\cong\Z_3^2.
\]
The kernel $K$ of the action of $H$ on $Y$
is cyclic of order $3$, and the quotient
$H/K$ acts by cyclic permutations of the
three ordinary Cartan coordinates.
By Fourier transformation, we may choose
coordinates $x,u,v$ on $Y$ such that
a generator of $H/K$ acts by
\[
(x,u,v)\mapsto(x,\xi u,\xi^{-1}v).
\]
The invariant ring is generated by
$x$, $y=uv$, $z=u^3$ and $w=v^3$,
subject to the relation $y^3=zw$.
Thus the affine quotient is 
\[
X\cong\mathbb A^1\times
\Spec\bigl(\C[y,z,w]/(y^3-zw)\bigr)
\]
as already discussed in Section \ref{sec:simple-Cartan-modules}.
The effective action on the affine plane
with coordinates $u,v$ is through the
cyclic subgroup of $\operatorname{SL}_2(\C)$
generated by the matrix
$
\begin{pmatrix}
\xi&0\\
0&\xi^{-1}
\end{pmatrix}.
$
Hence $X$ is the product of an affine line
and the Kleinian surface singularity of
type $A_2$ (see \cite{Slodowy}).

Since the exact sequence
\[
1\longrightarrow K\longrightarrow H
\longrightarrow H/K\longrightarrow1
\]
splits, we may choose a complementary
subgroup $L$ of $K$ in $H$, so that
$H=K\times L$ and $L\cong H/K$.
As $K$ acts trivially on $Y$, we have
\[
[Y/H]\simeq[Y/L]\times BK.
\]
Moreover, $L$ acts trivially on the affine
line with coordinate $x$.
Consequently, we obtain an equivalence
of stacks
\[
\mathscr X\simeq
\mathbb A^1\times
[\mathbb A^2/\Z_3]\times B\Z_3,
\]
where the action of $\Z_3$ on $\mathbb A^2$
is given by $(u,v)\mapsto(\xi u,\xi^{-1}v)$,
and the last factor arises from the kernel
$K$ of the grading character action on $Y$.

There are precisely two stabiliser strata
of $X$, namely its smooth locus
$X_{\rm reg}=X\setminus Z$ and its singular
locus
\[
Z=\{(x,0,0,0)\mid x\in\C\}.
\]
The stabiliser groups over these strata
are $K$ and $H$, respectively, and the
corresponding residual gerbes at closed
points are $BK$ and $BH$.

More explicitly, we have equivalences
of stacks
\[
\pi^{-1}(X_{\rm reg})
\simeq X_{\rm reg}\times BK,
\qquad
\bigl(\pi^{-1}(Z)\bigr)_{\rm red}
\simeq Z\times BH.
\]
The first equivalence follows from the
above product decomposition and the
freeness of the effective action away
from the fixed-point locus.
The second follows from the fact that
$H$ acts trivially on the reduced
inverse image of $Z$ in $Y$.

Note that the scheme theoretic inverse
image of $Z$ in $Y$ is defined by the
ideal $(uv,u^3,v^3)$, and is therefore
nonreduced.
Its reduced subscheme is the affine line
defined by $u=v=0$.
This illustrates the distinction between
the residual gerbes and the
scheme theoretic fibres of $\pi$.

By Corollary~\ref{cor:Cartan-stabiliser-strata},
over each closed point of the smooth locus
there are three isomorphism classes of
simple graded Cartan modules, each of
dimension three, whereas over each closed
point of the singular locus there are nine
isomorphism classes, each of dimension one.

This recovers geometrically the distinction
between singular and nonsingular Cartan
parameters in Section \ref{sec:simple-Cartan-modules}.
Notice that $\mathscr X$ is smooth,
although its coarse moduli space $X$
is singular.
Moreover, even over the smooth locus of $X$,
the quotient stack retains nontrivial
stabiliser information, which is essential
to the classification of simple graded
Cartan modules.

\section{Connections with lattice polytopes}
\label{sec:orbit-polytopes}

The classification of finite dimensional
simple graded $\fg$-modules established
in Section~\ref{sec:finite-dimensional}
admits a geometric formulation in terms
of orbit polytopes in the dominant Weyl
chamber of the decolouration.
We develop this formulation below and
relate the enumeration of finite dimensional
simple graded modules to the Ehrhart theory
of rational polytopes \cite{BR, Ehr}.

Let $P$ be the weight lattice of $\fg^{\rm dec}$,
and let $P^+$ be the set of dominant integral weights.
Set
\[
V=P\otimes_{\mathbb Z}\mathbb R,
\qquad
C^+=\mathbb R_{\geq 0}P^+.
\]
Denote by $\mathfrak P_H^+$ the set of
nonempty lattice polytopes in $C^+$
which are $H$-invariant and on whose
vertices $H$ acts transitively.

As a consequence of Tgeorem \ref{thm:intrinsic-colour-highest weight} 
and Corollary \ref{cor:fd-colour-simples}, we have the following result. 

\begin{corollary}\label{cor:colour-orbit-polytopes}
Retain notation above. 
There is a canonical bijection
\[
P^+/H \longrightarrow \mathfrak P_H^+,
\qquad
H\lambda\longmapsto
\operatorname{conv}(H\lambda).
\]
For $Q\in\mathfrak P_H^+$, let $H_Q$
be the pointwise stabiliser of $Q$ in $H$.
Then the isomorphism classes of finite dimensional
simple graded modules are parametrised by
the pairs
\[
(Q,\rho),\quad
Q\in\mathfrak P_H^+,\quad
\rho\in\widehat{H_Q}.
\]
In particular, the number of isomorphism
classes associated with $Q$ is
\[
|\widehat{H_Q}|
=
\frac{|H|}{|\operatorname{Vert}(Q)|}.
\]
\end{corollary}

\begin{proof}
For $\lambda\in P^+$, set
$
Q_\lambda=\operatorname{conv}(H\lambda).
$
Choose an $H$-invariant positive definite
inner product on
$P\otimes_{\mathbb Z}\mathbb R$.
Since all the points of $H\lambda$
have the same norm, each is a vertex
of $Q_\lambda$.
Thus
$
\operatorname{Vert}(Q_\lambda)=H\lambda.
$
In particular,
$Q_\lambda=Q_\mu$ if and only if
$H\lambda=H\mu$.

Conversely, for any $Q\in\mathfrak P_H^+$
and any vertex $\lambda$ of $Q$,
the transitivity of the $H$-action gives
$
Q=\operatorname{conv}(H\lambda).
$
This establishes the first assertion.

Since $H$ is abelian, the stabilisers
of all the vertices of $Q_\lambda$
coincide, and hence
$
H_{Q_\lambda}=H_\lambda.
$
The parametrisation now follows from
the classification of finite dimensional
simple graded modules.

Finally, the number of isomorphism
classes of finite dimensional simple graded 
$\fg$-modules associated with $Q$ is
$
|\widehat{H_Q}| 
$.
By the orbit--stabiliser theorem,
$
|\operatorname{Vert}(Q_\lambda)|
=[H:H_\lambda],
$
which gives the last assertion.
\end{proof}

Let $\varpi_1,\ldots,\varpi_r$ be the fundamental
weights of $\fg^{\rm dec}$, where $r$ denotes the rank ${\rm rk}(\fg^{\rm dec})$
of $\fg^{\rm dec}$.
The simplex
\[
\mathscr S=\operatorname{conv}
(\varpi_1,\ldots,\varpi_r)
\]
is $H$-invariant, since $H$ permutes the
fundamental weights.
For each nonnegative integer $N$, put
\[
P_N=N{\mathscr S}\cap P,
\]
with $P_0=\{0\}$.
We call $N$ the level of a dominant integral
weight belonging to $P_N$.
We have 
\[
P^+=\{0\}\sqcup
\bigsqcup_{N\geq 1}P_N, \quad 
P^+/H=\{H0\}\sqcup
\bigsqcup_{N\geq 1}P_N/H.
\]
Thus every highest weight orbit polytope
other than $\{0\}$ is contained in a unique
integral dilation of $\mathscr S$.

By Corollary~\ref{cor:colour-orbit-polytopes},
the finite dimensional simple graded modules
are parametrised by the $H$-orbit polytopes
with integral vertices in these dilations,
together with characters of their pointwise
stabilisers, including the degenerate polytope
$\{0\}$ with stabiliser $H$.
This description also suggests a connection
between the enumeration of finite dimensional
simple graded modules and the Ehrhart theory
of rational polytopes.

We now consider the enumeration of finite
dimensional simple graded $\fg$-modules
using the preceding geometric parametrisation.

\begin{definition}
Denote by $a_N$ the number of isomorphism
classes of finite dimensional simple graded
$\fg$-modules whose ordinary highest weight
orbits are contained in $P_N$.
\end{definition}
By the orbit--stabiliser parametrisation,
\beq
a_N=\sum_{H\lambda\in P_N/H}|H_\lambda|.
\eeq
For $h,k\in H$, let $\mathscr C(h,k)$
denote the set of orbits of the subgroup
$\langle h,k\rangle$ on the set of
fundamental weights, and let $P_N^{\langle h,k\rangle}$ 
be the subset of $P_N$ fixed by
$\langle h,k\rangle$.

\begin{theorem}
\label{thm:Ehrhart-enumeration}
Retain notation above. 
The numbers $a_N$ satisfy
\[
a_N=\frac{1}{|H|}
\sum_{h,k\in H}
\left|P_N^{\langle h,k\rangle}\right|.
\]
Their generating function is given by
\[
\sum_{N\geq0}a_Nt^N
=
\frac{1}{|H|}
\sum_{h,k\in H}
\prod_{C\in\mathscr C(h,k)}
\frac{1}{1-t^{|C|}}.
\]
In particular, $a_N$ is a quasipolynomial
in $N$ of degree ${\rm rk}(\fg^{\rm dec})-1$, whose period
divides the least common multiple of
the cardinalities $|C|$ occurring in
the above formula.
\end{theorem}

\begin{proof}
Since the stabilisers of weights belonging
to the same $H$-orbit have the same order,
the orbit--stabiliser theorem gives
\[
a_N
=
\frac{1}{|H|}
\sum_{\lambda\in P_N}|H_\lambda|^2.
\]
On the other hand,
\[
|H_\lambda|^2
=
\bigl|\{(h,k)\in H\times H
\mid h\lambda=k\lambda=\lambda\}\bigr|.
\]
Interchanging the order of summation
gives the first assertion.

Every weight in $P_N$ has a unique
expression
\beq\label{eq:lambda}
\lambda=\sum_{i=1}^r m_i\varpi_i,
\qquad
m_i\in\Z_{\geq0},\qquad
\sum_{i=1}^r m_i=N.
\eeq
Since $H$ permutes the fundamental weights,
such a weight is fixed by $\langle h,k\rangle$
if and only if its coefficients are constant
on each orbit $C\in\mathscr C(h,k)$.
Thus $\left|P_N^{\langle h,k\rangle}\right|$
is the number of solutions in nonnegative
integers $m_C$ of the equation
\[
\sum_{C\in\mathscr C(h,k)}|C|m_C=N.
\]
Summing over all $N\geq0$ allows the
coefficients $m_C$ to vary independently.
Thus
\begin{align*}
\sum_{N\geq0}
\left|P_N^{\langle h,k\rangle}\right|t^N
&=
\sum_{(m_C)\in
\Z_{\geq0}^{\mathscr C(h,k)}}
t^{\sum_{C\in\mathscr C(h,k)}|C|m_C}\\
&=
\prod_{C\in\mathscr C(h,k)}
\left(\sum_{m_C\geq0}t^{|C|m_C}\right)\\
&=
\prod_{C\in\mathscr C(h,k)}
\frac{1}{1-t^{|C|}}.
\end{align*}
Substituting this identity into the
first assertion of the theorem and
summing over $h,k\in H$ gives
\[
\sum_{N\geq0}a_Nt^N
=
\frac{1}{|H|}
\sum_{h,k\in H}
\prod_{C\in\mathscr C(h,k)}
\frac{1}{1-t^{|C|}},
\]
as required.

For each pair $(h,k)$, put $L=\langle h,k\rangle$
and consider the fixed-point set $\mathscr S^L$ of $L$
in the fundamental simplex $\mathscr S$. 

Assume that a $\lambda$ given by \eqref{eq:lambda} is in $\mathscr S^L$.
Then its coefficients are constant
on each orbit $C\in\mathscr C(h,k)$, 
as we have already observed.

For each such orbit, let
\[
b_C=\frac{1}{|C|}
\sum_{\varpi_i\in C}\varpi_i
\]
be its barycentre.
Writing $a_C$ for the common coefficient
on $C$, we have
\[
\lambda=\sum_{C\in\mathscr C(h,k)}|C|a_Cb_C,
\qquad
\sum_{C\in\mathscr C(h,k)}|C|a_C=1.
\]
Thus every point of $\mathscr S^L$ is a convex
combination of the barycentres $b_C$.
Conversely, each such convex combination
is fixed by $L$.
Consequently,
\[
\mathscr S^L=\operatorname{conv}
\{b_C\mid C\in\mathscr C(h,k)\}.
\]
Since the barycentres have disjoint supports
in the basis of fundamental weights,
they are affinely independent.
Hence $\mathscr  S^L$ is a rational simplex of
dimension $|\mathscr C(h,k)|-1$.

As $L$ acts linearly, taking fixed points
commutes with dilation.
It follows that
\[
P_N^L=(N\mathscr S\cap P)^L
=N(\mathscr S^L)\cap P.
\]
Thus the fixed-point count $|P_N^L|$
is precisely the Ehrhart counting function
of the rational simplex $\mathscr S^L$ relative
to the weight lattice $P$.

Let $D_L$ be the least common multiple
of the cardinalities $|C|$ for
$C\in\mathscr C(h,k)$.
Since $D_Lb_C\in P$ for every $C$,
the simplex $D_L\mathscr S^L$ is a lattice simplex.
By Ehrhart's theorem \cite{Ehr,BR},
the counting function $|P_N^L|$
is a quasipolynomial of degree
$|\mathscr C(h,k)|-1$ whose period
divides $D_L$.

Taking the sum over all pairs $(h,k)$
establishes the asserted quasipolynomiality
and period bound.
The degree is precisely $r-1$, since
the contribution from $(h,k)=(1,1)$
has degree $r-1$, and all fixed-point
counts are nonnegative.
\end{proof}

Let $K$ denote the kernel of the action
of $H$ on the fundamental weights of
$\fg^{\rm dec}$.
Equivalently, $K$ is the kernel of the
action of $H$ on $(\fh^{\rm dec})^*$.

\begin{corollary}
\label{cor:Ehrhart-asymptotics}
Suppose that $r={\rm rk}(\fg^{\rm dec})\geq2$.
Then
\[
a_N=
\frac{|K|^2}{|H|(r-1)!}N^{r-1}
+O(N^{r-2})
\]
as $N\to\infty$.
In particular, the leading coefficient
of the counting quasipolynomial is
independent of the residue class of $N$.
\end{corollary}

\begin{proof}
For $h,k\in K$, the subgroup
$\langle h,k\rangle$ fixes every
fundamental weight, and hence
\[
\left|P_N^{\langle h,k\rangle}\right|
=
\binom{N+r-1}{r-1}.
\]
There are precisely $|K|^2$ such pairs.

For every other pair $(h,k)$,
the subgroup $\langle h,k\rangle$
has at most $r-1$ orbits on the
fundamental weights.
The corresponding fixed-point simplex
therefore has dimension at most $r-2$,
and its Ehrhart counting function is
$O(N^{r-2})$.

The result now follows from
Theorem~\ref{thm:Ehrhart-enumeration}
and the asymptotic formula
\[
\binom{N+r-1}{r-1}
=
\frac{N^{r-1}}{(r-1)!}+O(N^{r-2}).
\]
\end{proof}

The leading coefficient has a natural
interpretation in terms of the quotient
stack considered in
Section~\ref{sec:quotient-stack}.
Indeed, $K$ is the stabiliser of a generic
point of $(\fh^{\rm dec})^*$.
A generic $H$-orbit has cardinality $[H:K]$,
and gives rise to $|K|$ distinct simple
graded highest weight modules.
Thus the factor
\[
\frac{|K|^2}{|H|}
=
\frac{|K|}{[H:K]}
\]
in the leading coefficient reflects both
the cardinality of a generic orbit and
the number of irreducible representations
of its stabiliser.
The contributions from weights with larger
stabilisers are encoded by the fixed-point
counts associated with pairs outside
$K\times K$.

\begin{remark}
There is also an interpretation of
Theorem~\ref{thm:Ehrhart-enumeration}
in terms of orbifold Euler characteristics.
Recall that for a finite group $G$ acting
on a compact manifold $T$, the orbifold
Euler characteristic, originally introduced
in string theory, is given by
\cite[p.~255]{HH}
\[
\chi_{\rm orb}([T/G])
=
\frac{1}{|G|}
\sum_{\substack{g,h\in G\\gh=hg}}
\chi(T^{\langle g,h\rangle}),
\]
where $[T/G]$ denotes the quotient stack,
$\chi$ is the ordinary topological Euler
characteristic, and $T^{\langle g,h\rangle}$
is the common fixed-point locus of $g$ and $h$.

Regard $P_N$ as a finite reduced scheme
with the induced action of $H$.
Since $H$ is abelian and the Euler
characteristic of a finite set is its
cardinality, the above formula gives
\[
\chi_{\rm orb}([P_N/H])
=
\frac{1}{|H|}
\sum_{h,k\in H}
\left|P_N^{\langle h,k\rangle}\right|
=a_N.
\]
Thus the number of isomorphism classes
of finite dimensional simple graded
modules at level $N$ is the orbifold
Euler characteristic, in the commuting-pair
sense, of the finite quotient stack
$[P_N/H]$.

This identity can also be understood
directly in terms of the residual gerbes
considered in Section~\ref{sec:quotient-stack}.
Indeed, we have a decomposition of stacks
\[
[P_N/H]\simeq
\coprod_{H\lambda\in P_N/H}BH_\lambda.
\]
For any finite abelian group $K$, the
commuting-pair formula gives
\[
\chi_{\rm orb}(BK)
=
\frac{1}{|K|}\sum_{g,h\in K}1
=
|K|
=
|\operatorname{Irr}(K)|.
\]
By additivity of the orbifold Euler
characteristic, we obtain
\[
\chi_{\rm orb}([P_N/H])
=
\sum_{H\lambda\in P_N/H}
\chi_{\rm orb}(BH_\lambda)
=
\sum_{H\lambda\in P_N/H}
|\operatorname{Irr}(H_\lambda)|
=a_N.
\]
Thus each residual gerbe contributes
precisely the number of irreducible
representations of its stabiliser.
This provides a direct connection between
the geometric interpretation of the
highest weight parameters and their
enumeration.
\end{remark}

\medskip
\noindent
{\bf Example: Scheunert's algebra.}
For Scheunert's algebra $\mathfrak{sch}_3$,
the decolouration is $\fsl_2^{\oplus3}$,
and the grading character group
$H\cong\Z_3^2$ acts on the three
fundamental weights through the cyclic
permutation group $H/K\cong\Z_3$.

For the nine pairs $(h,k)\in K\times K$,
the orbits of $\langle h,k\rangle$ on
the fundamental weights are singletons.
For each of the remaining seventy-two
pairs, there is a single orbit of
cardinality three.
Thus Theorem~\ref{thm:Ehrhart-enumeration}
gives
\[
\sum_{N\geq0}a_Nt^N
=
\frac{1}{(1-t)^3}
+\frac{8}{1-t^3}.
\]
Equivalently,
\[
a_N=
\binom{N+2}{2}
+
\begin{cases}
8,&N\equiv0\pmod3,\\
0,&N\not\equiv0\pmod3.
\end{cases}
\]
In particular, the counting quasipolynomial
has degree two and minimal period three.

The periodic correction arises from
the $H$-invariant dominant integral weights
\[
\lambda=m(\varpi_1+\varpi_2+\varpi_3),
\qquad m\in\Z_{\geq0},
\]
which occur precisely at levels divisible
by three.
These weights correspond to points on
the singular locus of the affine Cartan
quotient considered in
Section~\ref{sec:quotient-stack},
and have stabiliser $H$ rather than $K$.

Thus the periodicity of the counting
quasipolynomial reflects the stabiliser
stratification of the Cartan quotient.

\section{Connections with quiver representations}
\label{sec:quiver-submodule-lattices}

The graded submodule lattice of a Type A
colour Verma module admits an interpretation
in terms of representations of a Dynkin
quiver of type $D_4$.
We refer to \cite{DW} for the general theory
of quiver representations.

Retain the notation of
Theorem~\ref{thm:typeA-complete-lattice}.
In particular, we have
\[
E_{02}=\C b_0\oplus\C b_2\subseteq E_*,
\qquad
E_*=\bigoplus_{r\in\Z_3}F_r,
\]
where
$
F_r=\C d_r$ and $d_r=\sum_{j=0}^2\xi^{rj}b_j 
$ (see \eqref{eq:A-singular-subspaces}).
Let $p_r:E_*\to F_r$ denote the projection
associated with this Fourier decomposition.
Then for any $ab_0+bb_2\in E_{02}$, 
\beq\label{eq:varphi} 
p_r(ab_0+bb_2)
=\frac13(a+\xi^rb)d_r
\eeq
by Fourier inversion.

Consider the quiver $Q$ of Dynkin type $D_4$,
with central vertex $v$, outer vertices
$v_r$ ($r\in\Z_3$), and arrows $v\to v_r$.
Define a representation $\mathsf M$ of $Q$
with vertex spaces
\[
\mathsf M_v=E_{02},\qquad
\mathsf M_{v_r}=F_r,
\]
and arrow maps
$\varphi_r=p_r|_{E_{02}}$.
It follows from equation \eqref{eq:varphi} that the maps $\varphi_r$ are surjective
and their kernels
\[
\ker\varphi_r=\C(b_0-\xi^{-r}b_2)
\]
are pairwise distinct.

\begin{proposition}
\label{prop:typeA-D4-quiver}
The lattice of proper graded submodules
of a Type A colour Verma module $V(P)$
is isomorphic to the subrepresentation
lattice of $\mathsf M$.
Moreover, $\mathsf M$ is the unique
indecomposable representation of $Q$,
up to isomorphism, associated with the
highest root of $D_4$.
\end{proposition}

\begin{proof}
A subrepresentation of $\mathsf M$
consists of subspaces
$A\subseteq E_{02}$ and $C_r\subseteq F_r$
satisfying
\[
\varphi_r(A)\subseteq C_r,
\qquad r\in\Z_3.
\]
Since each $F_r$ is one dimensional,
there is a unique subset $J\subseteq\Z_3$
such that $C_r=F_r$ for $r\in J$
and $C_r=0$ otherwise.
The arrow compatibility conditions are
then equivalent to
\[
A\subseteq E_{02}\cap B_J.
\]
The first assertion follows immediately
from Theorem~\ref{thm:typeA-complete-lattice},
including the compatibility with the
inclusion relations.

The second assertion is a well known fact. Indeed, 
an endomorphism of $\mathsf M$ consists
of an endomorphism $T$ of $E_{02}$
and scalars $t_r\in \End_\C(F_r)$ satisfying
\[
\varphi_r T=t_r\varphi_r,
\qquad r\in\Z_3.
\]
Thus $T$ preserves the three distinct
lines $\ker\varphi_r$ in $E_{02}$,
and hence is scalar.
Since the maps $\varphi_r$ are surjective,
all the $t_r$ equal the same scalar. 
Consequently,
\[
\operatorname{End}_Q(\mathsf M)\cong\C,
\]
and in particular $\mathsf M$ is
indecomposable.
Its dimension vector $(2,1,1,1)$ is
the highest root of $D_4$, with the
central vertex listed first.
The second assertion follows from
Gabriel's theorem \cite[Chapter 4]{DW}.
\end{proof}

\begin{remark}
The Euler form of $Q$ satisfies
\[
\dim\operatorname{End}_Q(\mathsf M)
-\dim\operatorname{Ext}^1_Q(\mathsf M,\mathsf M)
=
\langle\underline{\dim}\mathsf M,
\underline{\dim}\mathsf M\rangle_Q.
\]
Since $\dim\operatorname{End}_Q(\mathsf M)=1$ and 
\[
\langle\underline{\dim}\mathsf M,
\underline{\dim}\mathsf M\rangle_Q
=2^2+3-3\cdot2=1, 
\]
we have
$\operatorname{Ext}^1_Q(\mathsf M,\mathsf M)=0$.
Thus $\mathsf M$ is rigid.
\end{remark}

The preceding proposition also provides
a geometric interpretation of the graded
submodule lattice in terms of quiver
Grassmannians \cite{CR}.
Let $\operatorname{Gr}_{\mathbf e}(\mathsf M)$
denote the projective variety of
subrepresentations of $\mathsf M$
with dimension vector $\mathbf e$.
There are $24$ allowed dimension vectors
\beq\label{eq:dim-vect}
\mathbf e=(a,\epsilon_0,\epsilon_1,\epsilon_2)\in \Z_{\ge 0}^4,\quad 
0\leq a\leq2, \quad 
\epsilon_r\in\{0,1\}. 
\eeq

\begin{corollary}
\label{cor:typeA-quiver-Grassmannians}
Given a dimension vector $\mathbf e$ as in \eqref{eq:dim-vect}, 
we put $J=\{r\mid\epsilon_r=1\}$.
Then there is an isomorphism of varieties
\[
\operatorname{Gr}_{\mathbf e}(\mathsf M)
\cong
\operatorname{Gr}_a(E_{02}\cap B_J).
\]
The nonempty quiver Grassmannians of
$\mathsf M$ are twelve points and one
projective line.
\end{corollary}

\begin{proof}
For a fixed dimension vector $\mathbf e$,
the subspaces at the outer vertices
are uniquely determined.
The arrow compatibility conditions
require precisely that the subspace at
the central vertex be contained in
$E_{02}\cap B_J$.
These are the defining incidence
conditions for
$\operatorname{Gr}_a(E_{02}\cap B_J)$,
giving the asserted isomorphism.
The second assertion follows from
\[
\dim(E_{02}\cap B_J)=\max\{0,|J|-1\}.
\]
\end{proof}

In particular,
$\operatorname{Gr}_{(1,1,1,1)}(\mathsf M)
\cong\mathbb P(E_{02})$.
The three exceptional points in this
projective line arise from the quiver
Grassmannians
\[
\operatorname{Gr}_{(1,0,1,1)}(\mathsf M),
\quad
\operatorname{Gr}_{(1,1,0,1)}(\mathsf M),
\quad
\operatorname{Gr}_{(1,1,1,0)}(\mathsf M)
\]
under the natural projection to
$\operatorname{Gr}_1(E_{02})$.

Thus the representation theory of a
Dynkin quiver of type $D_4$ emerges
from the graded submodule theory of
a Lie colour algebra whose decolouration
is of type $A_1^{\oplus3}$.
In particular, the lattice of proper
graded submodules in the Type A case
is independent of the highest weight
parameter $n$ (cf. \eqref{eq:exceptional-weights}).

\begin{remark}
There is also a connection with cluster
algebras through the Euler characteristics
of quiver Grassmannians \cite{CR}.
Consider the $F$-polynomial
\[
F_{\mathsf M}(u,\mathbf y)
=
\sum_{\mathbf e}
\chi\bigl(\operatorname{Gr}_{\mathbf e}(\mathsf M)\bigr)
u^a\prod_{r=0}^2y_r^{\epsilon_r},
\]
where $\mathbf e=(a,\epsilon_0,\epsilon_1,\epsilon_2)$
and $\chi$ denotes the topological Euler
characteristic.
By Corollary~\ref{cor:typeA-quiver-Grassmannians}
and the formula
$\chi(\operatorname{Gr}_a(\C^d))=\binom da$,
we obtain
\[
F_{\mathsf M}(u,\mathbf y)
=
\sum_{J\subseteq\Z_3}
(1+u)^{\max\{0,|J|-1\}}
\prod_{r\in J}y_r.
\]
Explicitly,
\begin{align*}
F_{\mathsf M}(u,\mathbf y)
={}&(1+y_0)(1+y_1)(1+y_2)\\
&+u(y_0y_1+y_0y_2+y_1y_2)\\
&+2uy_0y_1y_2+u^2y_0y_1y_2.
\end{align*}
The coefficient $2$ of $uy_0y_1y_2$
reflects the projective line of graded
submodules in the Type A lattice.
\end{remark}

\bigskip

\noindent{\bf Acknowledgements}. 
I thank Naruhiko Aizawa, Francesco Toppan  and Joris Van der Jeugt for comments 
and for sharing their insights on Lie colour algebras and their physical applications.

\bigskip
\noindent
{\bf Declaration of AI assistance.}
ChatGPT Edu (OpenAI) was used as an interactive tool 
in assisting with the research and refining the exposition,
particularly in the appendices.
The author takes full responsibility for the mathematical
content and presentation.

\medskip




\end{document}